\documentclass[a4paper,11pt]{amsart}
\pdfoutput=1

\usepackage{mathmode}
\usepackage{tikz,tikz-cd}
\usepackage[margin=1.5in]{geometry}
\usepackage{graphicx,array,subfigure}
\usepackage{stackengine,scalerel}
\usepackage{amsthm}
\usepackage{enumitem}
\usepackage{mathtools}
 \usepackage{multirow}
\usepackage[T2A]{fontenc}
\usepackage[utf8]{inputenc}
\usepackage{caption}
\usepackage{textcomp}
\usepackage{nccmath}
\usepackage{pgffor}
\usepackage{float}
\floatstyle{plain} % 
\newfloat{diagram}{tbp}{lod} % 
\floatname{diagram}{Diagram} % 

\edef\strudelccode{\the\catcode`\@}
\catcode`\@=11

\ifx\@gobble\undefined
    \long\def\@gobble#1{}
\fi

\def\m@strip{\expandafter\@gobble\string}

\ifx\@ifnextchar\undefined
    \def\@@ifnextchar{%
        \ifx\@reg@D\@reg@A %
            \expandafter\@reg@B%
        \else%
            \expandafter\@reg@C%
        \fi%
    }

    \long\def\@ifnextchar#1#2#3{%
        \let\@reg@A=#1\relax\def\@reg@B{#2}\def\@reg@C{#3}%
        \futurelet\@reg@D\@@ifnextchar%
    }
\fi

\ifx\@firstoftwo\undefined
    \long\def\@firstoftwo#1#2{#1}
    \long\def\@secondoftwo#1#2{#2}
\fi

\long\def\pdfmsym@afterfi#1#2\fi{\fi#1}

\def\pdfmsym@repeated#1#2{%
    \ifnum#1>0 %
        \pdfmsym@afterfi{#2\expandafter\pdfmsym@repeated\expandafter{\the\numexpr #1-1\relax}{#2}}%
    \fi%
}

\begingroup\lccode`\?=`\p \lccode`\!=`\t %
\lowercase{\endgroup
\def\@ignorept#1.#2?!{\ifnum#2=0 #1\else \ifnum#1=0 \expandafter\@remzero\fi#1.#2\fi}}
\def\@remzero#10{#1}
\def\@nopt#1{\expandafter\@ignorept\the\dimexpr #1\relax}

\def\pdf@literal#1{}

\unless\ifx\saveboxresource\undefined
    \let\pdfxform=\saveboxresource
    \let\pdfrefxform=\useboxresource
    \let\pdflastxform=\lastsavedboxresourceindex
\fi

\def\@normtrans/{0.996264 0 0 0.996264 0 0 cm}
\def\pdfmsymsettransforms{%
    \edef\@pdfmsym@ytrans/{0.996264 0 0 \@nopt{0.996264pt * \@font@scale} 0 0 cm}%
    \edef\@pdfmsym@trans/{\@nopt{0.996264pt * \@font@scale} 0 0 \@nopt{0.996264pt * \@font@scale} 0 0 cm}%
}

\def\pdfmsymsetscalefactor#1{%
    \edef\@font@scale{#1 / 10}%
    \pdfmsymsettransforms%
    \math@sym@defs%
}

\def\@@linehead@type#1#2#3#4[#5][#6]{\hbox to \dimexpr #4pt * #5 * \@font@scale\relax{%
    \pdf@literal{%
        q \@pdfmsym@trans/
        0 #6 0 0 #6 0 0 cm
        0 1 0 0 1 0 #2 cm
        1 j 1 J #1 w
        #3 Q%
    }\hss}%
}
\def\@linehead@type#1#2#3#4{%
    \@ifnextchar[ {\@@linehead@type{#3}{#4}{#1}{#2}}%
                  {\@@linehead@type{#3}{#4}{#1}{#2}[1][1]}%
}

\def\@emptylinehead{\@linehead@type{}{0}}

\def\@rarrow {\@linehead@type{0 0 m 2 0 l 1 .2 0 1.2 0 1.5 c 2 0 m 1 -.2 0 -1.2 0 -1.5 c S}{2}}
\def\@larrow {\@linehead@type{2 0 m 0 0 l 1 .2 2 1.2 2 1.5 c 0 0 m 1 -.2 2 -1.2 2 -1.5 c S}{2}}
\def\@rharp  {\@linehead@type{0 0 m 2 0 l 1 .2 0 1.2 0 1.5 c S}{2}}
\def\@lharp  {\@linehead@type{2 0 m 0 0 l 1 .2 2 1.2 2 1.5 c S}{2}}
\def\@rdharp {\@linehead@type{0 0 m 2 0 l 1 -.2 0 -1.2 0 -1.5 c S}{2}}
\def\@ldharp {\@linehead@type{2 0 m 0 0 l 1 -.2 2 -1.2 2 -1.5 c S}{2}}
\def\@linecap{\@linehead@type{0 0 m 1 0 l S}{1}}
\def\@mapcap {\@linehead@type{0 1.5 m 0 -1.5 l 0 0 m 1 0 l S}{1}}
\def\@mapsfromcap {\@linehead@type{1 1.5 m 1 -1.5 l 1 0 m 0 0 l S}{1}}
\def\@rsarrow{\@linehead@type{0 0 m 2 0 l 0 1 l 2 0 m 0 -1 l S}{2}}
\def\@lsarrow{\@linehead@type{2 0 m 0 0 l 2 1 l 0 0 m 2 -1 l S}{2}}
\def\@backuphook{\@linehead@type{1 2 m .5 2 0 1.5 0 1 c 0 .5 .5 0 1 0 c S}{1}}
\def\@frontuphook{\@linehead@type{0 2 m .5 2 1 1.5 1 1 c 1 .5 .5 0 0 0 c S}{1}}
\def\@backdownhook{\@linehead@type{1 0 m .5 0 0 -.5 0 -1 c 0 -1.5 .5 -2 1 -2 c S}{1}}
\def\@frontdownhook{\@linehead@type{0 0 m .5 0 1 -.5 1 -1 c 1 -1.5 .5 -2 0 -2 c S}{1}}
\def\@doublerarrow{\@linehead@type{0 0 m 2 0 l 1 .2 0 1.2 0 1.5 c 2 0 m 1 -.2 0 -1.2 0 -1.5 c 2 0 m 4 0 l 3 .2 2 1.2 2 1.5 c 4 0 m 3 -.2 2 -1.2 2 -1.5 c S}{4}}
\def\@doublelarrow{\@linehead@type{4 0 m 2 0 l 3 .2 4 1.2 4 1.5 c 2 0 m 3 -.2 4 -1.2 4 -1.5 c 2 0 m 0 0 l 1 .2 2 1.2 2 1.5 c 0 0 m 1 -.2 2 -1.2 2 -1.5 c S}{4}}
\def\@circlecap{\@linehead@type{0 0 m 0 .5 .5 1 1 1 c 1.5 1 2 .5 2 0 c 2 -.5 1.5 -1 1 -1 c .5 -1 0 -.5 0 0 c S}{2}}

\def\@Rarrow    {\@linehead@type{0 -1 m 1 -1 l 0 1 m 1 1 l 3 0 m 1.5 .3 0 2 0 2.5 c 3 0 m 1.5 -.3 0 -2 0 -2.5 c S}{3}}
\def\@Larrow    {\@linehead@type{3 -1 m 2 -1 l 3 1 m 2 1 l 0 0 m 1.5 .3 3 2 3 2.5 c 0 0 m 1.5 -.3 3 -2 3 -2.5 c S}{3}}
\def\@Linecap   {\@linehead@type{0 -1 m 1 -1 l 0 1 m 1 1 l S}{1}}
\def\@Rightcirclecap{\@linehead@type{0 1 m .5 1 1 .5 1 0 c 1 -.5 .5 -1 0 -1 c S}{1}}
\def\@Leftcirclecap{\@linehead@type{1 1 m .5 1 0 .5 0 0 c 0 -.5 .5 -1 1 -1 c S}{1}}
\def\@Rightsquarecap{\@linehead@type{0 1 m 1 1 l 1 -1 l 0 -1 l S}{1}}
\def\@Leftsquarecap{\@linehead@type{1 1 m 0 1 l 0 -1 l 1 -1 l S}{1}}
\def\@Rightribboncap{\@linehead@type{0 1 m 2 1 l 0 0 l 2 -1 l 0 -1 l S}{2}}
\def\@Leftribboncap{\@linehead@type{1.5 1 m 0 1 l 1.5 0 l 0 -1 l 1.5 -1 l S}{1.5}}
\def\@BigLinecap{\@linehead@type{0 -1.5 m 1 -1.5 l 0 1.5 m 1 1.5 l S}{1}}
\def\@Rightarrows{\@linehead@type{0 -1.5 m 2 -1.5 l 1 -1.3 0 -.5 0 0 c 2 -1.5 m 1 -1.7 0 -2.5 0 -3 c 0 1.5 m 2 1.5 l 1 1.7 0 2.5 0 3 c 2 1.5 m 1 1.3 0 .5 0 0 c S}{2}}
\def\@Leftarrows {\@linehead@type{2 -1.5 m 0 -1.5 l 1 -1.3 2 -.5 2 0 c 0 -1.5 m 1 -1.7 2 -2.5 2 -3 c 2 1.5 m 0 1.5 l 1 1.7 2 2.5 2 3 c 0 1.5 m 1 1.3 2 .5 2 0 c S}{2}}
\def\@Rightunderarrow{\@linehead@type{0 -1.5 m 2 -1.5 l 1 -1.3 0 -.5 0 0 c 2 -1.5 m 1 -1.7 0 -2.5 0 -3 c 0 1.5 m 2 1.5 l S}{2}}
\def\@Leftunderarrow{\@linehead@type{2 -1.5 m 0 -1.5 l 1 -1.3 2 -.5 2 0 c 0 -1.5 m 1 -1.7 2 -2.5 2 -3 c 2 1.5 m 0 1.5 l S}{2}}
\def\@Rightoverarrow{\@linehead@type{0 1.5 m 2 1.5 l 1 1.7 0 2.5 0 3 c 2 1.5 m 1 1.3 0 .5 0 0 c 0 -1.5 m 2 -1.5 l S}{2}}
\def\@Leftoverarrow{\@linehead@type{2 1.5 m 0 1.5 l 1 1.7 2 2.5 2 3 c 0 1.5 m 1 1.3 2 .5 2 0 c 2 -1.5 m 0 -1.5 l S}{2}}
\def\@Circlescap{\@linehead@type{0 -1 m 0 -.5 .5 0 1 0 c 1.5 0 2 -.5 2 -1 c 2 -1.5 1.5 -2 1 -2 c .5 -2 0 -1.5 0 -1 c
    0 1 m 0 1.5 .5 2 1 2 c 1.5 2 2 1.5 2 1 c 2 .5 1.5 0 1 0 c .5 0 0 .5 0 1 c S}{2}}

\def\@TripleLinecap{\@linehead@type{0 -2 m 1 -2 l 0 0 m 1 0 l 0 2 m 1 2 l S}{1}}
\def\@TripleRarrow {\@linehead@type{0 -2 m .7 -2 l 0 0 m 3.5 0 l 0 2 m .7 2 l 3.5 0 m 2 .5 .5 2 .2 3.2 c 3.5 0 m 2 -.5 .5 -2 .2 -3.2 c S}{3.5}}
\def\@TripleLarrow {\@linehead@type{3.5 -2 m 2.8 -2 l 3.5 0 m 0 0 l 3.5 2 m 2.8 2 l 0 0 m 1.5 .5 3 2 3.3 3.2 c 0 0 m 1.5 -.5 3 -2 3.3 -3.2 c S}{3.5}}

\def\vecc@w{.4} \def\vecc@hw{.2}  \def\vecc@skew{2.5}
\def\vecc@displaystyle@s{1}       \def\vecc@displaystyle@sf{1}
\def\vecc@textstyle@s{1}          \def\vecc@textstyle@sf{1}
\def\vecc@scriptstyle@s{.8}       \def\vecc@scriptstyle@sf{8 / 10}
\def\vecc@scriptscriptstyle@s{.6} \def\vecc@scriptscriptstyle@sf{6 / 10}
\def\vecc@skip{.4}

\def\@@@vecc@type#1#2#3#4#5#6{%
    \vbox{\offinterlineskip%
        \ialign{##\cr
            $\m@th\mkern\vecc@skew mu%
            #2{\vecc@w}{\vecc@hw}[#4][#5]%
            \cleaders\hrule height \dimexpr \vecc@w pt * #4 * \@font@scale\relax\hfill%
            #3{\vecc@w}{\vecc@hw}[#4][#5]%
            \mkern\vecc@skew mu$\cr\noalign{\kern\dimexpr\vecc@skip ex * #4\relax}%%
            $\m@th#6#1$\cr%
       }%
    }%
}

\def\@@vecc@type#1#2{\@@@vecc@type#2{\csname vecc@\m@strip#1@sf\endcsname}{\csname vecc@\m@strip#1@s\endcsname}{#1}}
\def\@vecc@type#1#2#3{\mathpalette\@@vecc@type{{#1}{#2}{#3}}}

\def\@@@undervecc@type#1#2#3#4#5#6{%
    \vtop{\offinterlineskip%
        \ialign{##\cr
            $\m@th#6#1$\cr\noalign{\kern\dimexpr\vecc@skip ex * #4\relax}%
            $\m@th\mkern\vecc@skew mu%
            #2{\vecc@w}{\vecc@hw}[#4][#5]%
            \cleaders\hrule height \dimexpr \vecc@w pt * #4 * \@font@scale\relax\hfill%
            #3{\vecc@w}{\vecc@hw}[#4][#5]%
            \mkern\vecc@skew mu$\cr%
       }%
    }%
}

\def\@@undervecc@type#1#2{\@@@undervecc@type#2{\csname vecc@\m@strip#1@sf\endcsname}{\csname vecc@\m@strip#1@s\endcsname}{#1}}
\def\@undervecc@type#1#2#3{\mathpalette\@@undervecc@type{{#1}{#2}{#3}}}

\def\@vecc@def#1#2#3{%
    \expandafter\def\csname #1\endcsname##1{\@vecc@type{##1}{#2}{#3}}%
    \expandafter\def\csname short#1\endcsname##1{{\def\vecc@skew{0}\csname #1\endcsname{##1}}}%
}

\def\@undervecc@def#1#2#3{%
    \expandafter\def\csname #1\endcsname##1{\@undervecc@type{##1}{#2}{#3}}%
    \expandafter\def\csname short#1\endcsname##1{{\def\vecc@skew{0}\csname #1\endcsname{##1}}}%
}

\def\@overunder@def#1#2#3{\@vecc@def{over#1}{#2}{#3}\@undervecc@def{under#1}{#2}{#3}}

\@vecc@def{vecc}\@linecap\@rarrow
\@vecc@def{lvecc}\@larrow\@linecap
\@vecc@def{straightvecc}\@linecap\@rsarrow
\@vecc@def{straightlvecc}\@lsarrow\@linecap
\@undervecc@def{undervecc}\@linecap\@rarrow
\@undervecc@def{underlvecc}\@larrow\@linecap
\@undervecc@def{understraightvecc}\@linecap\@rsarrow
\@undervecc@def{understraightlvecc}\@lsarrow\@linecap

\@overunder@def{rightharp}\@linecap\@rharp
\@overunder@def{leftharp}\@lharp\@linecap
\@overunder@def{leftrightvecc}\@larrow\@rarrow
\@overunder@def{leftrightharp}\@lharp\@rdharp
\@overunder@def{rightleftharp}\@ldharp\@rharp

\unless\ifx\pdfxform\undefined 
    \def\@@constvec#1#2#3{{%
        \setbox1=\hbox{$\m@th#1#3$}%
        \setbox0=\hbox{$\m@th#1\smash{#3}\vrule height1.3ex width0pt depth\dimexpr\dp1+1pt\relax$}%
        \pdfxform0%
        #2{\smash{\pdfrefxform\pdflastxform}\vphantom{x}}%
    }}
    \def\@constvec#1#2{\@@constvec#1#2}
    \def\constvec#1#2{\mathpalette\@constvec{{#1}{#2}}}
\fi

\def\arrow@skip{\mkern1mu}
\def\xarrow@buffer{1}
\def\@@@xarrow@type#1#2#3#4#5#6#7{\mathrel{\arrow@skip%
    \vcenter{\hbox{$\m@th#7%
        #1{\vecc@w}{\vecc@hw}[#5][#6]%
        \vrule width\dimexpr \xarrow@buffer pt * \@font@scale\relax height \dimexpr \vecc@w pt * #5 * \@font@scale\relax depth0pt%
        \smash{\mathord{\mathop{\kern\z@\leaders\hrule height \dimexpr \vecc@w pt * #5 * \@font@scale\relax\hfill}\limits^{#3}_{#4}}}%
        \vrule width\dimexpr \xarrow@buffer pt * \@font@scale\relax height \dimexpr \vecc@w pt * #5 * \@font@scale\relax depth0pt%
        #2{\vecc@w}{\vecc@hw}[#5][#6]%
    $}}%
    \vphantom{\mathop{-}^{#3}_{#4}}% Fix vertical spacing
    \arrow@skip%
}}

\def\@@xarrow@type#1#2{\@@@xarrow@type#2{\csname vecc@\m@strip#1@sf\endcsname}{\csname vecc@\m@strip#1@s\endcsname}{#1}}
\def\@xarrow@type#1#2#3#4{\mathpalette\@@xarrow@type{{#1}{#2}{#3}{#4}}}

\def\@@@arrow@type#1#2#3#4#5#6{\mathrel{\arrow@skip%
    \vcenter{\hbox{$\m@th#6%
        #1{\vecc@w}{\vecc@hw}[#4][#5]%
        \vrule width \dimexpr #3pt * #4 * \@font@scale\relax height \dimexpr \vecc@w pt * #4 * \@font@scale\relax depth 0pt%
        #2{\vecc@w}{\vecc@hw}[#4][#5]%
    $}}\arrow@skip%
}}

\def\@@arrow@type#1#2{\@@@arrow@type#2{\csname vecc@\m@strip#1@sf\endcsname}{\csname vecc@\m@strip#1@s\endcsname}{#1}}

\def\@arrow@type#1#2#3{\mathpalette\@@arrow@type{{#1}{#2}{#3}}}

\def\arrow@len{6}
\def\long@arrow@len{12}
\def\@arrow@def#1#2#3{%
    \expandafter\def\csname #1\endcsname{\@arrow@type{#2}{#3}{\arrow@len}}%
    \expandafter\def\csname long#1\endcsname{\@arrow@type{#2}{#3}{\long@arrow@len}}%
    \expandafter\def\csname @x#1\endcsname##1[##2]{\@xarrow@type{#2}{#3}{##1}{##2}}%
    \expandafter\def\csname x#1\endcsname##1{%
        \@ifnextchar[ {\csname @x#1\endcsname{##1}}%
                      {\csname @x#1\endcsname{##1}[]}%
    }%
}

\@arrow@def{varrightarrow}\@linecap\@rarrow
\@arrow@def{varleftarrow}\@larrow\@linecap
\@arrow@def{varrightharp}\@linecap\@rharp
\@arrow@def{varleftharp}\@lharp\@linecap
\@arrow@def{varleftrightarrow}\@larrow\@rarrow
\@arrow@def{varleftrightharp}\@lharp\@rdharp
\@arrow@def{varrightleftharp}\@ldharp\@rharp
\@arrow@def{varmapsto}\@mapcap\@rarrow
\@arrow@def{varmapsfrom}\@larrow\@mapsfromcap
\@arrow@def{varuphookrightarrow}\@backuphook\@rarrow
\@arrow@def{varuphookleftarrow}\@larrow\@frontuphook
\@arrow@def{vardownhookrightarrow}\@backdownhook\@rarrow
\@arrow@def{vardownhookleftarrow}\@larrow\@frontdownhook
\@arrow@def{vardoublerightarrow}\@linecap\@doublerarrow
\@arrow@def{vardoubleleftarrow}\@doublelarrow\@linecap
\@arrow@def{varcirclerightarrow}\@circlecap\@rarrow
\@arrow@def{varcircleleftarrow}\@larrow\@circlecap

\def\@subscriptconvdef#1#2{\expandafter\let\csname \m@strip#1@subconv\endcsname=#2}
\def\@subscriptconv#1{\csname \m@strip#1@subconv\endcsname}
\@subscriptconvdef\displaystyle\scriptstyle
\@subscriptconvdef\textstyle\scriptstyle
\@subscriptconvdef\scriptstyle\scriptscriptstyle
\@subscriptconvdef\scriptscriptstyle\scriptscriptstyle

\def\@@Arrow@rule#1#2#3{%
    \lower\dimexpr #2 * #3 * \@font@scale\relax
    \vbox{%
        \hrule width #1 height \dimexpr \vecc@w pt * #3 * \@font@scale\relax depth 0pt%
        \kern\dimexpr #2 * #3 * \@font@scale * 2 - \vecc@w pt * #3 * \@font@scale\relax%
        \hrule width #1 height \dimexpr \vecc@w pt * #3 * \@font@scale\relax depth 0pt%
    }%
}

\def\@Arrow@rule#1#2#3{%
    \@@Arrow@rule{\dimexpr #1pt * #3 * \@font@scale\relax}{#2}{#3}%
}

\def\@@@xArrow@type#1#2#3#4#5#6#7#8{\mathrel{\arrow@skip%
    {\setbox0=\hbox{$\m@th#8-$}\raise.5\dimexpr\ht0-\dp0-(\vecc@w pt * #6 * \@font@scale)\relax\hbox{$\m@th#8%
        \setbox0=\hbox{$\m@th\@subscriptconv#8#5$}%
        #1{\vecc@w}{\vecc@hw}[#6][#7]%
        \@Arrow@rule{\xarrow@buffer}{#3 pt}{#6}%
        \lower\dimexpr (#3 pt + \vecc@skip ex) * #6 * \@font@scale+\ht0\relax
        \vbox{\offinterlineskip%
            \ialign{\hfil##\hfil\cr
                $\m@th\@subscriptconv#8#4$\cr\noalign{\kern\dimexpr\vecc@skip ex * #6 * \@font@scale\relax}%
                \leaders\hrule height \dimexpr \vecc@w pt * #6 * \@font@scale\relax\hfill\cr%
                \noalign{\kern\dimexpr #3 pt * #6 * \@font@scale * 2 - \vecc@w pt * #6 * \@font@scale\relax}%
                \leaders\hrule height \dimexpr \vecc@w pt * #6 * \@font@scale\relax\hfill\cr\noalign{\kern\dimexpr\vecc@skip ex * #6 * \@font@scale\relax}%
                $\m@th\@subscriptconv#8#5$\cr%
            }%
        }%
        \@Arrow@rule{\xarrow@buffer}{#3 pt}{#6}%
        #2{\vecc@w}{\vecc@hw}[#6][#7]%
    $}}%
    \arrow@skip%
}}

\def\@@xArrow@type#1#2{\@@@xArrow@type#2{\csname vecc@\m@strip#1@sf\endcsname}{\csname vecc@\m@strip#1@s\endcsname}{#1}}
\def\@xArrow@type#1#2#3#4#5{\mathpalette\@@xArrow@type{{#1}{#2}{#3}{#4}{#5}}}

\def\@@@Arrow@type#1#2#3#4#5#6#7{\mathrel{\arrow@skip%
    \vcenter{\hbox{$\m@th#7%
        #1{\vecc@w}{\vecc@hw}[#5][#6]%
        \@Arrow@rule{#3}{#4pt}{#5}%
        #2{\vecc@w}{\vecc@hw}[#5][#6]%
    $}}\arrow@skip%
}}

\def\@@Arrow@type#1#2{\@@@Arrow@type#2{\csname vecc@\m@strip#1@sf\endcsname}{\csname vecc@\m@strip#1@s\endcsname}{#1}}
\def\@Arrow@type#1#2#3#4{\mathpalette\@@Arrow@type{{#1}{#2}{#3}{#4}}}

\def\Arrow@len{5}
\def\long@Arrow@len{9}
\def\@Arrow@def#1#2#3#4{%
    \expandafter\def\csname #1\endcsname{\@Arrow@type{#2}{#3}{\Arrow@len}{#4}}%
    \expandafter\def\csname long#1\endcsname{\@Arrow@type{#2}{#3}{\long@Arrow@len}{#4}}%
    \expandafter\def\csname @x#1\endcsname##1[##2]{\@xArrow@type{#2}{#3}{#4}{##1}{##2}}%
    \expandafter\def\csname x#1\endcsname##1{%
        \@ifnextchar[ {\csname @x#1\endcsname{##1}}%
                      {\csname @x#1\endcsname{##1}[]}%
    }%
}

\@Arrow@def{varRightarrow}\@Linecap\@Rarrow{1}
\@Arrow@def{varLeftarrow}\@Larrow\@Linecap{1}
\@Arrow@def{varCirclerightarrow}\@Leftcirclecap\@Rarrow{1}
\@Arrow@def{varCircleleftarrow}\@Larrow\@Rightcirclecap{1}
\@Arrow@def{varSquarerightarrow}\@Leftsquarecap\@Rarrow{1}
\@Arrow@def{varSquareleftarrow}\@Larrow\@Rightsquarecap{1}
\@Arrow@def{varRibbonrightarrow}\@Leftribboncap\@Rarrow{1}
\@Arrow@def{varRibbonleftarrow}\@Larrow\@Rightribboncap{1}
\@Arrow@def{roundedarrow}\@Leftcirclecap\@Rightcirclecap{1}
\@Arrow@def{squaredarrow}\@Leftsquarecap\@Rightsquarecap{1}
\@Arrow@def{varrightarrows}\@BigLinecap\@Rightarrows{1.5}
\@Arrow@def{varleftarrows}\@Leftarrows\@BigLinecap{1.5}
\@Arrow@def{varrightleftarrows}\@Leftunderarrow\@Rightoverarrow{1.5}
\@Arrow@def{varleftrightarrows}\@Leftoverarrow\@Rightunderarrow{1.5}
\@Arrow@def{rightPP}\@Circlescap\@Rightcirclecap{1}
\@Arrow@def{leftPP}\@Leftcirclecap\@Circlescap{1}

\def\@multi@Arrow@rule#1#2#3#4{%
    \lower\dimexpr #3 * #4 * \@font@scale * (#1 - 1)\relax
    \vbox{%
        \pdfmsym@repeated{\numexpr #1 - 1\relax}{%
            \hrule width \dimexpr #2pt * #4 * \@font@scale\relax height \dimexpr \vecc@w pt * #4 * \@font@scale\relax depth\z@%
            \kern\dimexpr #3 * #4 * \@font@scale * 2 - \vecc@w pt * #4 * \@font@scale\relax%
        }%
        \hrule width \dimexpr #2pt * #4 * \@font@scale\relax height \dimexpr \vecc@w pt * #4 * \@font@scale\relax depth\z@%
    }%
}

\def\@@@multi@xArrow@type#1#2#3#4#5#6#7#8#9{\mathrel{\arrow@skip%
    {\setbox0=\hbox{$\m@th#9-$}\raise.5\dimexpr\ht0-\dp0-(\vecc@w pt * #7 * \@font@scale)\relax%
    \hbox{$\m@th#9%
        \setbox0=\hbox{$\m@th\@subscriptconv#9#6$}%
        #2{\vecc@w}{\vecc@hw}[#7][#8]%
        \@multi@Arrow@rule{#1}{\xarrow@buffer}{#4pt}{#7}%
        \lower\dimexpr (#4pt * (#1 - 1) + \vecc@skip ex) * #7 * \@font@scale +\ht0\relax
        \vbox{\offinterlineskip%
            \ialign{\hfil##\hfil\cr%
                $\m@th\@subscriptconv#9#5$\cr%
                \noalign{\kern\dimexpr\vecc@skip ex * #7 * \@font@scale\relax}%
                \pdfmsym@repeated{\numexpr #1-1\relax}{%
                    \leaders\hrule height \dimexpr \vecc@w pt * #7 * \@font@scale\relax\hfill\cr%
                    \noalign{\kern\dimexpr #4pt * #7 * \@font@scale * 2 - \vecc@w pt * #7 * \@font@scale\relax}%
                }%
                \leaders\hrule height \dimexpr \vecc@w pt * #7 * \@font@scale\relax\hfill\cr
                \noalign{\kern\dimexpr\vecc@skip ex * #7 * \@font@scale\relax}%
                $\m@th\@subscriptconv#9#6$\cr%
            }%
        }%
        \@multi@Arrow@rule{#1}{\xarrow@buffer}{#4pt}{#7}%
        #3{\vecc@w}{\vecc@hw}[#7][#8]%
    $}}%
    \arrow@skip%
}}

\def\@@multi@xArrow@type#1#2{\@@@multi@xArrow@type#2{\csname vecc@\m@strip#1@sf\endcsname}{\csname vecc@\m@strip#1@s\endcsname}{#1}}
\def\@multi@xArrow@type#1#2#3#4#5#6{\mathpalette\@@multi@xArrow@type{{#1}{#2}{#3}{#4}{#5}{#6}}}

\def\@@@multi@Arrow@type#1#2#3#4#5#6#7#8{\mathrel{\arrow@skip%
    \vcenter{\hbox{$\m@th#8%
        #2{\vecc@w}{\vecc@hw}[#6][#7]%
        \@multi@Arrow@rule{#1}{#4}{#5pt}{#6}%
        #3{\vecc@w}{\vecc@hw}[#6][#7]%
    $}}\arrow@skip%
}}

\def\@@multi@Arrow@type#1#2{\@@@multi@Arrow@type#2{\csname vecc@\m@strip#1@sf\endcsname}{\csname vecc@\m@strip#1@s\endcsname}{#1}}
\def\@multi@Arrow@type#1#2#3#4#5{\mathpalette\@@multi@Arrow@type{{#1}{#2}{#3}{#4}{#5}}}

\def\@multi@Arrow@def#1#2#3#4#5{%
    \expandafter\def\csname #1\endcsname{\@multi@Arrow@type{#2}{#3}{#4}{\Arrow@len}{#5}}%
    \expandafter\def\csname long#1\endcsname{\@multi@Arrow@type{#2}{#3}{#4}{\long@Arrow@len}{#5}}%
    \expandafter\def\csname @x#1\endcsname##1[##2]{\@multi@xArrow@type{#2}{#3}{#4}{#5}{##1}{##2}}%
    \expandafter\def\csname x#1\endcsname##1{%
        \@ifnextchar[ {\csname @x#1\endcsname{##1}}%
                      {\csname @x#1\endcsname{##1}[]}%
    }%
}

\@multi@Arrow@def{varRrightarrow}{3}\@TripleLinecap\@TripleRarrow{1}
\@multi@Arrow@def{varLleftarrow}{3}\@TripleLarrow\@TripleLinecap{1}
\@multi@Arrow@def{varLleftRrightarrow}{3}\@TripleLarrow\@TripleRarrow{1}

\def\accent@skew{.4}
\def\accent@raise{.25}
\def\@@@wide@accent#1#2#3{{%
    \setbox0=\hbox{$\m@th#3#1$}%
    \vbox{\offinterlineskip%
        \ialign{##\cr
            \hbox to \wd0{\hskip\dimexpr \accent@skew ex * \@font@scale\relax%
                \pdf@literal{%
                    q \@pdfmsym@ytrans/
                    \@nopt{\wd0 - \accent@skew ex * \@font@scale} 0 0 1 0 -.5 cm
                    #2
                Q}%
                \hss%
            }\cr\noalign{\kern\accent@raise ex\relax}%
            \box0\cr%
        }%
    }%
}}

\def\@@wide@accent#1#2{\@@@wide@accent#2#1}
\def\@wide@accent#1#2{\mathpalette\@@wide@accent{{#2}{#1}}}

\def\varwidecheck{\@wide@accent{0 1.3 m .5 -.4 l 1 1.3 l 1 1.6 l .5 .3 l 0 1.6 l f}}
\def\varwidehat{\@wide@accent{0 0 m .5 .9 l 1 0 l 1 .3 l .5 1.6 l 0 .3 l f}}
\def\varwidetilde{\@wide@accent{0 0 m .25 1.5 .45 1.1 .5 1 c .55 .9 .75 0 1 1.5 c 1 1.75 l .75 .5 .55 1.4 .5 1.5 c .45 1.6 .25 2 0 .25 c f}}

\def\@skewedlim@op@done#1#2#3#4#5{#1^{\mkern-#2mu#4}_{\mkern-#3mu#5}}
\def\@skewedlim@op@supsub#1#2#3#4_#5{\@skewedlim@op@done{#1}{#2}{#3}{#4}{#5}}
\def\@skewedlim@op@subsup#1#2#3#4^#5{\@skewedlim@op@done{#1}{#2}{#3}{#5}{#4}}
\def\@skewedlim@op@sub#1#2#3#4#5{%
    \@ifnextchar^ {\@skewedlim@op@subsup{#1}{#2}{#3}{#5}}%
                  {\@skewedlim@op@done{#1}{#2}{#3}{}{#5}}%
}
\def\@skewedlim@op@sup#1#2#3#4#5{%
    \@ifnextchar_ {\@skewedlim@op@supsub{#1}{#2}{#3}{#5}}%
                  {\@skewedlim@op@done{#1}{#2}{#3}{#5}{}}%
}
\def\@skewedlim@op@nsup#1#2#3{%
    \@ifnextchar_ {\@skewedlim@op@sub{#1}{#2}{#3}}%
                  {\@skewedlim@op@done{#1}{#2}{#3}{}{}}%
}
\def\@@skewedlim@op#1#2#3{%
    \@ifnextchar^ {\@skewedlim@op@sup{#1}{#2}{#3}}%
                  {\@skewedlim@op@nsup{#1}{#2}{#3}}%
}

\def\@skewedlim@op@limits{%
    \ifx\@skewedlim@char\nolimits%
        \pdfmsym@afterfi{\@@skewedlim@op{\@skewedlim@atom\nolimits}{\@skewedlim@nolim@supskew}{\@skewedlim@nolim@subskew}}%
    \else%
        \pdfmsym@afterfi{\ifx\@skewedlim@char\limits%
            \pdfmsym@afterfi{\@@skewedlim@op{\@skewedlim@atom\limits}{\@skewedlim@lim@supskew}{\@skewedlim@lim@subskew}}%
        \else%
            \pdfmsym@afterfi{\@@skewedlim@op{\@skewedlim@atom\@skewedlim@preflim}{\@skewedlim@preflim@supskew}{\@skewedlim@preflim@subskew}\@skewedlim@char}%
        \fi}%
    \fi%
}

\def\@skewedlim@op#1#2#3#4#5#6#7#8{%
    \def\@skewedlim@atom{#1}%
    \def\@skewedlim@nolim@supskew{#2}\def\@skewedlim@nolim@subskew{#3}%
    \def\@skewedlim@lim@supskew{#4}\def\@skewedlim@lim@subskew{#5}%
    \def\@skewedlim@preflim@supskew{#6}\def\@skewedlim@preflim@subskew{#7}%
    \def\@skewedlim@preflim{#8}%
    \afterassignment\@skewedlim@op@limits%
    \let\@skewedlim@char=%
}

\def\exsym@displaystyle@s{1}                \def\exsym@displaystyle@sf{1}
\def\exsym@textstyle@s{.7}                  \def\exsym@textstyle@sf{7 / 10}
\def\exsym@scriptstyle@s{.7}                \def\exsym@scriptstyle@sf{7 / 10}
\def\exsym@scriptscriptstyle@s{.6}          \def\exsym@scriptscriptstyle@sf{6 / 10}
\def\@@putexsym#1#2#3#4#5#6#7#8{{%
    \setbox0=\hbox{$\m@th#8#1$}%
    \setbox1=\hbox{$\m@th#2{\vecc@w}{\vecc@hw}[#6][#7]$}%
    \kern\dimexpr\wd1 - #5 pt * #6 * \@font@scale\relax\rlap{$\m@th#8#1$}\kern-\dimexpr\wd1 - #5pt * #6 * \@font@scale\relax%
    \raise.5\dimexpr\ht0-\dp0\relax
    \vbox{\hbox{$\m@th#8#2{\vecc@w}{\vecc@hw}[#6][#7]\@@Arrow@rule{\dimexpr\wd0- #5 pt * #6 * \@font@scale * 2\relax}{#4 pt}{#6}#3{\vecc@w}{\vecc@hw}[#6][#7]$}}%
}}

\def\@putexsym#1#2{\@@putexsym#2{\csname exsym@\m@strip#1@sf\endcsname}{\csname exsym@\m@strip#1@s\endcsname}{#1}}
\def\putexsym#1#2#3#4#5{\mathpalette\@putexsym{{#1}{#2}{#3}{#4}{#5}}}

\def\@BigRightcirclecap{\@linehead@type{0 2.5 m 1 2.5 2 1.25 2 0 c 2 -1.25 1 -2.5 0 -2.5 c S}{2}}
\def\@BigLeftcirclecap{\@linehead@type {2 2.5 m 1 2.5 0 1.25 0 0 c 0 -1.25 1 -2.5 2 -2.5 c S}{2}}
\def\@BigRightsquarecap{\@linehead@type {0 2.5 m 1 2.5 l 1 -2.5 l 0 -2.5 l S}{1}}
\def\@BigLeftsquarecap{\@linehead@type{1 2.5 m 0 2.5 l 0 -2.5 l 1 -2.5 l S}{1}}
\def\@BigCirclescap{\@linehead@type{0 -2 m 0 -1 1 0 2 0 c 3 0 4 -1 4 -2 c 4 -3 3 -4 2 -4 c 1 -4 0 -3 0 -2 c
    0 2 m 0 3 1 4 2 4 c 3 4 4 3 4 2 c 4 1 3 0 2 0 c 1 0 0 1 0 2 c S}{4}}

\def\iNint@kern@{\mkern-10mu\mathchoice{\mkern-5mu}{}{}{}}
\def\@iNint#1{\pdfmsym@repeated{\numexpr #1-1\relax}{\int\iNint@kern@}\int}
\def\@oiNint#1{\putexsym{\@iNint{#1}}\@BigLeftcirclecap\@BigRightcirclecap{2.5}{4}}
\def\@biNint#1{\putexsym{\@iNint{#1}}\@BigLeftsquarecap\@BigRightsquarecap{2.5}{4}}

\def\oiNint#1{\@skewedlim@op{\mathop{\@oiNint{#1}}}{-4}{6}{-20}{20}{-4}{6}\nolimits}
\def\biNint#1{\@skewedlim@op{\mathop{\@biNint{#1}}}{-6}{6}{-20}{20}{-6}{6}\nolimits}
\def\iNint#1{\@skewedlim@op{\mathop{\@iNint{#1}}}{0}{0}{-20}{20}{0}{13}\nolimits}

\def\@@putsym#1#2#3{{\setbox0=\hbox{$\m@th#1#2$}\rlap{\hbox to \wd0{\hss$\m@th#1#3$\hss}}}}
\def\@putsym#1#2{\@@putsym#1#2}
\def\putsym#1#2{\mathpalette\@putsym{{#1}{#2}}\mathopen{}#1}

\long\def\@pdf@drawing@macro@def#1#2#3#4#5#6{%
    \hbox to \dimexpr#3 * \@font@scale\relax{\hskip\dimexpr#6 * \@font@scale\relax%
    \vrule width0pt height0pt depth\dimexpr#5 * \@font@scale\relax%
    \vbox to \dimexpr#4 * \@font@scale\relax{\vss\pdf@literal{q \@pdfmsym@trans/ #2 Q}}\hss}%
}

\unless\ifx\pdfxform\undefined 
    \long\def\pdf@drawing@macro@def#1#2#3#4#5#6{{%
        \setbox0=\@pdf@drawing@macro@def{#1}{#2}{#3}{#4}{#5}{#6}%
        \pdfxform0%
        \expandafter\xdef\csname @#1@xformno\endcsname{\the\pdflastxform}%
    }}

    \long\def\pdf@drawing@macro#1#2#3#4#5#6{%
        \pdf@drawing@macro@def{#1}{#2}{#3}{#4}{#5}{#6}%
        \expandafter\edef\csname #1\endcsname{\noexpand\leavevmode\noexpand\pdfrefxform\csname @#1@xformno\endcsname}%
    }

    \def\math@drawing@get#1#2{\expandafter\pdfrefxform\csname @#1@\m@strip#2@xformno\endcsname}
\else
    \long\def\pdf@drawing@macro#1#2#3#4#5#6{%
        \expandafter\def\csname #1\endcsname{\@pdf@drawing@macro@def{#1}{#2}{#3}{#4}{#5}{#6}}%
    }
    \let\pdf@drawing@macro@def=\pdf@drawing@macro

    \def\math@drawing@get#1#2{\csname #1@\m@strip#2\endcsname}
\fi

\long\def\pdf@drawing@math@macro#1#2#3#4#5#6#7#8#9{%
    \pdf@drawing@macro@def{#1@displaystyle}{#2}{#3}{#4}{#5}{#6}%
    \pdf@drawing@macro@def{#1@textstyle}
        {\@secondoftwo#7 0 0 \@secondoftwo#7 0 0 cm #2}
        {#3 * \@firstoftwo#7}
        {#4 * \@firstoftwo#7}
        {#5 * \@firstoftwo#7}
        {#6 * \@firstoftwo#7}%
    \pdf@drawing@macro@def{#1@scriptstyle}
        {\@secondoftwo#8 0 0 \@secondoftwo#8 0 0 cm #2}
        {#3 * \@firstoftwo#8}
        {#4 * \@firstoftwo#8}
        {#5 * \@firstoftwo#8}
        {#6 * \@firstoftwo#8}%
    \pdf@drawing@macro@def{#1@scriptscriptstyle}
        {\@secondoftwo#9 0 0 \@secondoftwo#9 0 0 cm #2}
        {#3 * \@firstoftwo#9}
        {#4 * \@firstoftwo#9}
        {#5 * \@firstoftwo#9}
        {#6 * \@firstoftwo#9}%
    \expandafter\def\csname @#1@\endcsname##1##2{\math@drawing@get{#1}{##1}}%
    \expandafter\def\csname #1\endcsname{\expandafter\mathpalette\csname @#1@\endcsname{}}%
    \expandafter\def\csname @center@#1@\endcsname##1##2{\vcenter{\hbox{\math@drawing@get{#1}{##1}}}}%
    \expandafter\def\csname center@#1\endcsname{\expandafter\mathpalette\csname @center@#1@\endcsname{}}%
}

\def\math@sym@defs{%
    \pdf@drawing@macro{lightning}
        {.86603 -.5 .5 .86603 0 0 cm
        1 J 1 j .6 w
        -3 10 m -3 4.133975 l 0 5.866025 l 0 0 l -1.125 1.5 l 0 0 l 1.125 1.5 l S}
        {4.2pt}{10.5pt}{.5pt}{.9pt}
    \pdf@drawing@macro{(m<3y)}
{.2 w 0 0 0 RG q 1 .75 0 rg 1 J 1 j 12.5 18 m  16 22 l  16.35 22.3 17 19
 17.5 13 c  7.5 18 m  4 22 l  3.65 22.3 3 19 2.5 13 c  B Q q 1 .5 .5 rg 1 J 1 j
 12.2 16.7 m  15.7 20.7 l  16.05 21 16.7 17.7 17.2 11.7 c  7.8 16.7 m  4.3 20.7
 l  3.95 21 3.3 17.7 2.8 11.7 c  f Q q 19.0 10 m 19.0 14.97063 14.97063 19.0 10
 19.0 c 5.02937 19.0 1.0 14.97063 1.0 10 c 1.0 5.02937 5.02937 1.0 10 1.0 c 14.97063 
1.0 19.0 5.02937 19.0 10 c  W n q 1 .75 0 rg 19.0 10 m 19.0 14.97063 14.97063 
19.0 10 19.0 c 5.02937 19.0 1.0 14.97063 1.0 10 c 1.0 5.02937 5.02937 1.0 
10 1.0 c 14.97063 1.0 19.0 5.02937 19.0 10 c  f Q q 1 1 1 rg 7.75 12 m 7.75 12.82843 
6.9665 13.5 6 13.5 c 5.0335 13.5 4.25 12.82843 4.25 12 c 4.25 11.17157 5.0335 
10.5 6 10.5 c 6.9665 10.5 7.75 11.17157 7.75 12 c  15.75 12 m 15.75 12.82843 
14.9665 13.5 14 13.5 c 13.0335 13.5 12.25 12.82843 12.25 12 c 12.25 11.17157
 13.0335 10.5 14 10.5 c 14.9665 10.5 15.75 11.17157 15.75 12 c  B Q q .3 .1 0 rg
7.4 12 m 7.4 12.7732 6.7732 13.4 6 13.4 c 5.2268 13.4 4.6 12.7732 4.6 12 c 4.6
11.2268 5.2268 10.6 6 10.6 c 6.7732 10.6 7.4 11.2268 7.4 12 c  15.4 12 m 15.4
 12.7732 14.7732 13.4 14 13.4 c 13.2268 13.4 12.6 12.7732 12.6 12 c 12.6 11.2268 
13.2268 10.6 14 10.6 c 14.7732 10.6 15.4 11.2268 15.4 12 c  B Q q 0 0 0 rg 7.2 
12 m 7.2 12.66273 6.66273 13.2 6 13.2 c 5.33727 13.2 4.8 12.66273 4.8 12 c 4.8 
11.33727 5.33727 10.8 6 10.8 c 6.66273 10.8 7.2 11.33727 7.2 12 c  15.2 12 m 
15.2 12.66273 14.66273 13.2 14 13.2 c 13.33727 13.2 12.8 12.66273 12.8 12 c 12.8 
11.33727 13.33727 10.8 14 10.8 c 14.66273 10.8 15.2 11.33727 15.2 12 c  f Q q
 1 1 1 rg 1 j 8 21 m 9.5 15 9.5 10 v  9.5 9 8 6.5 v  7 3.5 10 3.75 v  13 
3.5 12 6.5 v  10.5 9 10.5 10 v  10.5 15 12 21 v  B Q q 0 0 0 rg 12.3 6.5 m 12.3
 7.32843 11.27026 8.0 10 8.0 c 8.72974 8.0 7.7 7.32843 7.7 6.5 c 7.7 5.67157 8.72974 
5.0 10 5.0 c 11.27026 5.0 12.3 5.67157 12.3 6.5 c  B Q q 1 j 1 J 10 6.5 m
  10 4.5 l  9.5 4 9 4 8.3 4.2 c  10 4.5 m  10.5 4 11 4 11.7 4.2 c  S Q 8.5 10 m
  8 7 l  11.5 10 m  12 7 l  S Q 19.0 10 m 19.0 14.97063 14.97063 19.0 10 19.0 c
 5.02937 19.0 1.0 14.97063 1.0 10 c 1.0 5.02937 5.02937 1.0 10 1.0 c 14.97063 1.0 
19.0 5.02937 19.0 10 c  S q 1 1 1 rg 1 j 1 J 7 1.5 m  8 0 10 -2 v  11 0 13 1.5
v  11.5 1.2 10.5 1.2 10 1.2 c  7 1.5 m  8.5 1.2 9.5 1.2 10 1.2 c  B* Q}
        {20pt}{22.4pt}{2.30pt}{0pt}
    \pdf@drawing@math@macro{@ndivs}
        {0.4 w 1 j
        0 3 m 5 7 l s
        1.3 w
        2.5 1 0 .1 re
        2.5 5 0 .1 re
        2.5 9 0 .1 re B}
        {5.4pt}{10pt}{0pt}{.2pt}
        {{1}{1}}{{7 / 10}{.7}}{{11 / 20}{.55}}
    \def\ndivs{\mathrel{\@ndivs}}
    \pdf@drawing@math@macro{@divs}
        {1.3 w 1 j
        2.5 1 0 .1 re
        2.5 5 0 .1 re
        2.5 9 0 .1 re B}
        {5.4pt}{10pt}{0pt}{.2pt}
        {{1}{1}}{{7 / 10}{.7}}{{11 / 20}{.55}}
    \def\divs{\mathrel{\@divs}}

    \pdf@drawing@math@macro{@bigforall}
        {.8 w 1 J 1 j
        0 9.5 m 6 -4 l 12 9.5 l
        2.8 4 m 9.2 4 l S}
        {14pt}{10.8pt}{4.8pt}{1pt}
        {{7 / 10}{.7}}{{5 / 10}{.5}}{{35 / 100}{.35}}
    \def\bigforall{\mathop{\@bigforall}}

    \pdf@drawing@math@macro{@bigexists}
        {.8 w 1 J 1 j
        0 9.5 m 8 9.5 l 8 -4.5 l 0 -4.5 l
        1 2.5 m 7.9 2.5 l S}
        {10pt}{10.8pt}{4.8pt}{1pt}
        {{7 / 10}{.7}}{{5 / 10}{.5}}{{35 / 100}{.35}}
    \def\bigexists{\mathop{\@bigexists}}

    \pdf@drawing@math@macro{@smallcircle}
        {.3 w 0 .5 m 0 .75 .25 1 .5 1 c .75 1 1 .75 1 .5 c 1 .25 .75 0 .5 0 c .25 0 0 .25 0 .5 c S}
        {1.6pt}{1.6pt}{.3pt}{.3pt}
        {{1}{1}}{{7 / 10}{.7}}{{6 / 10}{.6}}
    \let\smallcircle=\center@@smallcircle
}

\unless\ifx\pdfxform\undefined
    \def\@@slice#1{%
        \pdfxform\csname #1\endcsname%
        \global\setbox\csname #1\endcsname=\hbox{\pdfrefxform\pdflastxform}%
    }

    \def\@inner@newbox{\alloc@ 4\box \chardef \insc@unt} % Non-outer \newbox

    \def\@slice#1#2#3#4{{%
        \setbox0=\hbox{#1}%
        \expandafter\@inner@newbox\csname #2@L\endcsname%
        \expandafter\@inner@newbox\csname #2@C\endcsname%
        \expandafter\@inner@newbox\csname #2@R\endcsname%
        \global\setbox\csname #2@L\endcsname=\hbox{\copy0 \kern\dimexpr #3\wd0 - \wd0\relax}%
        \global\setbox\csname #2@C\endcsname=\hbox{\kern-#3\wd0 \copy0 \kern\dimexpr #4\wd0 - \wd0\relax}%
        \global\setbox\csname #2@R\endcsname=\hbox{\kern-#4\wd0 \copy0}%
        \@@slice{#2@L}\@@slice{#2@C}\@@slice{#2@R}%
    }}

    \def\@show@slices#1{%
        \hbox{\copy\csname #1@L\endcsname\vrule width .1pt
        \copy\csname #1@C\endcsname\vrule width .1pt
        \copy\csname #1@R\endcsname}
    }

    \def\@wide@operator#1#2#3#4{%
        \@slice{$\m@th\displaystyle#2$}{#1}{#3}{#4}%
        \expandafter\def\csname #1\endcsname{%
            \mathop{\copy\csname #1@L\endcsname \xleaders\copy\csname #1@C\endcsname\hfill \copy\csname #1@R\endcsname}\limits%
        }%
    }

    \@wide@operator{suum}\sum{.52}{.6}
    \@wide@operator{prood}\prod{.48}{.52}
\fi

\catcode`\@=\strudelccode

\pdfmsymsetscalefactor{11}

\usepackage[scr=boondox]{mathalpha}
\graphicspath{ {./figures/} }

\makeatletter
\renewcommand{\thediagram}{\Alph{diagram}} %
\renewcommand{\fnum@diagram}{Diagram~\thediagram.}

\makeatother
\graphicspath{ {./figures/} }

\let\originalwidehat\widehat
\makeatletter
\newcommand{\autowidehat}[1]{%
  \settowidth{\@tempdima}{$#1$}%
  \ifdim\@tempdima > 15pt\relax
    \varwidehat{#1}%      
  \else
    \originalwidehat{#1}%   
  \fi
}
\makeatother

\renewcommand{\widehat}[1]{\autowidehat{#1}}

\def\R{\mathbb{R}}

\def\G{\mathcal{G}}

\def\Y{\mathbf{Y}}

\def\Aut{\mathrm{Aut}}
\def\Out{\mathrm{Out}}
\def\Inn{\mathrm{Inn}}
\def\Stab{\mathrm{Stab}}

\def\limi{\varprojlim}

\def\tto{\longrightarrow}

\def\cups{\cup\cdots\cup}

\def\Z{\mathbb{Z}}

\def\Sg{\Sigma_g}
\def\Gg{\pi_1\Sigma_g}
\def\Gs{\pi_1\Sigma}
\def\bfa{\mathbf{a}}

\def\Int{\operatorname{int}}

\def\longhookrightarrow{\lhook\joinrel\longrightarrow}
\def\cut{\backslash\!\backslash}

\tikzset{%
  symbol/.style={
    draw=none,
    every to/.append style={
      edge node={node [sloped, allow upside down, auto=false]{$#1$}}
    },
  },
}
\tikzcdset{
  display/.style={
    cells={
     /tikz/font=\everymath\expandafter{\the\everymath\displaystyle},
    },
  },
}

\stackMath
\newcommand\reallywidehat[1]{%
\savestack{\tmpbox}{\stretchto{%
  \scaleto{%
    \scalerel*[\widthof{\ensuremath{#1}}]{\kern.1pt\mathchar"0362\kern.1pt}%
    {\rule{0ex}{\textheight}}%WIDTH-LIMITED CIRCUMFLEX
  }{\textheight}% 
}{2.4ex}}%
\stackon[-6.9pt]{#1}{\tmpbox}%
}

\def\SS{\mathbb{S}^1}

\def\JSJ{\mathrm{JSJ}}

\def\SLnZ{\mathrm{SL}_n(\mathbb{Z})}
\def\GLnZ{\mathrm{GL}_n(\mathbb{Z})}

\def\Sgt{\widetilde{\scalebox{0.92}{$\Sg$}}}

\date{\today}

\author{Xiaoyu Xu}
\address{Beijing International Center for Mathematical Research, Peking University, Beijing, P.R.China, 100871}
\email{xuxiaoyu@stu.pku.edu.cn}

\title{Distinguishing curves on surfaces via finite images}

\begin{document}

\maketitle
\begin{abstract}
This paper proves an analogue of the word measure conjecture for surface groups. Namely, every automorphism orbit in a surface group $\pi_1\Sigma_g$ is distinguished by its images via epimorphisms from $\pi_1\Sigma_g$ onto finite groups. As a consequence, every automorphism orbit in $\pi_1\Sigma_g$ is closed in its profinite topology.  
\end{abstract}

\section{Introduction}
Desicion problems in a finitely presented group can be interesting in both  logical and   group theoretical aspects. 
The main difficulty of these problems is that the group being considered is generally infinite, so that an algorithm intended to iterate over everything in the group might not terminate in finite steps. 
An effective way to overcome this problem is to turn  to finite images of the group and its elements. %As typical examples in this regard, 
Typically, this viewpoint can be   illustrated by the examples that
a finitely presented group has solvable word problem when it is residually finite, and a finitely presented group has solvable conjugacy problem when it is conjugacy separable, see \cite{Mos66}. 

In this paper, we are interested in whether two elements in a group belong to the same automorphism orbit. For generality, let $\Gamma$ be a finitely generated group. 
For any element $\gamma \in \Gamma$ and any finite group $G$, we consider 
$$
\mathrm{EpiIm}(\Gamma,G \,| \,\gamma) = \{ \varphi(\gamma) \in G \mid \varphi:\Gamma \to G \text{ is a surjective homomorphism}\}.
$$

\begin{definition}\label{def: profinite equivalence}
Two elements $\gamma,\gamma' \in \Gamma$ are said to be {\em profinitely equivalent}  in $\Gamma$ if $\mathrm{EpiIm}(\Gamma, G \,| \, \gamma ) = \mathrm{EpiIm}(\Gamma ,G  \,| \, \gamma')$ holds for every finite group $G$. 
\end{definition}

It is clear that if $\gamma$ and $\gamma'$ are not profinitely equivalent, then they do not belong to the same $\Aut(\Gamma)$-orbit. The converse need not be true. 

\begin{definition}
An element $\gamma\in \Gamma$ is   {\em profinitely rigid  in $\Gamma$} if any element profinitely equivalent to $\gamma$ in $\Gamma$ belongs to the same $\Aut(\Gamma)$-orbit of  $\gamma$. 
\end{definition}

For instance, the identity element $1\in \Gamma$ is profinitely rigid in $\Gamma$ if and only if $\Gamma$ is residually finite. 

\begin{definition}\label{internal profinite rigidity}
A finitely generated group $\Gamma$ is said to have {\em internal profinite rigidity} if every element of $\Gamma$ is profinitely rigid in $\Gamma$. 
\end{definition}

The benefit of \autoref{def: profinite equivalence} is that, assuming $\Gamma$ is finitely presented,  profinite non-equivalence  of two elements in $\Gamma$ can be certified in a finite amount of time. Indeed, it suffices to search over all finite groups and all surjective homomorphisms from $\Gamma$ onto these groups.
%, which form a countable family. 
On the other hand, two elements in a finitely presented group belonging to the same automorphism orbit can also be certified in finite steps, by searching for a concrete automorphism that matches up these two elements. 
Hence, if a finitely presented group $\Gamma$ has internal profinite rigidity, a day-and-night procedure produces an algorithm that given two elements of $\Gamma$, determines in a finite amount of time whether they belong to the same $\Aut (\Gamma)$-orbit. 

%Regarding \autoref{internal profinite rigidity} itself, a 

A simplest example is that finitely generated abelian groups have internal profinite rigidity.  However, internal profinite rigidity is, in  general,   difficult to prove. For example, it is still an open question whether finitely generated (non-abelian) free groups have internal profinite rigidity. In fact, the question for free groups is equivalent to the well-known  {\em word measure conjecture}  raised in \cite[Conjecture 4.2]{Sha13}, \cite[Question 2.2]{AV11}, \cite{LP10}
and by many others. We refer the readers to  \autoref{equivalent definitions} for their equivalence. To the best of the author's knowledge, only a few automorphism orbits in a free group are now proven to be profinitely rigid, including primitive words  \cite{PP15,Wil18,HMP20,GJ23}, simple commutators \cite{HMP20}, surface words \cite{Wil21}, partial surface words \cite{AF25}, and powers of these words \cite{HMP20}.   

In this paper, we focus on surface groups. Intuitively, these could be very similar to free groups. However, the methods in this paper do  not   seem to be applicable to  free groups, as we explain later in \autoref{remark: with boundary}.  

\begin{theorem}\label{mainthm}
Let $\Sg$ be a closed orientable surface of genus $g\ge 2$. Then, the fundamental group $\pi_1\Sg$ has internal profinite rigidity. 
\end{theorem}

The profinite rigidity of elements in $\pi_1\Sg$ representing simple closed curves was  previously studied by Boggi and Zalesskii \cite{BZ}. In fact, their results imply that these elements can be distinguished 
by merely epimorphism images onto all finite $p$-groups  for all prime numbers $p$. 
A new proof for the case of simple closed curves  is also provided in this paper (see  \autoref{prop: simple case}), based on a 3-manifold construction. 
%\com{Maybe say something about my new method}

According to \cite[Claim 2.5]{HMP20}, we also deduce the following corollary from \autoref{mainthm}.

\begin{corollary}\label{cor: closed}
Every automorphism orbit in $\pi_1\Sg$ is closed in its profinite topology. 
\end{corollary}

Although we do not prove the internal profinite rigidity of free groups,   the results of this paper do provide a generalization of \autoref{cor: closed} to the rank $2$ free group $F_2$. 

\begin{proposition}\label{prop: F2 added}
Every automorphism orbit in $F_2$ is closed in its profinite topology. 
\end{proposition}

This was first pointed out to the author by Liam Hanany, and will be explained in \autoref{cor: F2}.  

A necessary condition for a finitely generated group to have internal profinite rigidity is its residual finiteness. However, not all finitely generated residually finite groups have internal profinite rigidity. 
The following example is 
due to a construction of Stebe  \cite{Ste72}.
%a consequence due to Stebe's proof of conjugacy non-separability of the group $\SLnZ$ \cite{Ste72}. 
 
\begin{example}\label{ex: slnz}
For any $n\ge 3$, the group $\SLnZ$ does not have internal profinite rigidity. 
\iffalse
Stebe's example  builds on  
\fi
Consider 
two matrices in $\mathrm{SL}_2(\Z)$: 
$$
A=\begin{bmatrix} 188 & 275 \\ 121 & 177 \end{bmatrix} \quad\text{and}\quad B= \begin{bmatrix} 188 & 11 \\ 3025 & 177 \end{bmatrix}.
$$
%Then,  consider 
Stebe's example builds on 
two block diagonal matrices in $\SLnZ$, namely 
$$
A_n= \begin{bmatrix} I_{n-2} & 0 \\ 0 & A \end{bmatrix} \quad\text{and}\quad B_n= \begin{bmatrix} I_{n-2} & 0 \\ 0 & B \end{bmatrix}.
$$
The matrices $A_n$ and $B_n$ are profinitely equivalent in  the group $\SLnZ$, whenever $n\ge 3$. In fact, \cite[Theorem 3]{Ste72} shows  that the images of $A_n$ and $B_n$ are conjugate in every finite quotient group of $\SLnZ$. %, based on the congruence subgroup property of $\SLnZ$ \cite{BLS64}. 

On the other hand, $A_n$ and $B_n$ do not belong to the same $\Aut(\SLnZ)$ orbit. Indeed, Margulis superrigidity asserts that two matrices $X,Y\in \SLnZ$ belong to the same $\Aut(\SLnZ)$ orbit if and only if $X$ is conjugate to $Y$ or $(Y^{\top})^{-1}$   in $\GLnZ$. In the case here, \cite[Example 2(ii)]{Ste72} proves that $A_n$ is not conjugate to $B_n$ in $\GLnZ$, whereas 
$B_n$ is already conjugate to $(B_n^{\top})^{-1}$ in $\mathrm{GL}_n(\Z)$ --- since $B$ is conjugate to $(B^{\top})^{-1}$ in $\mathrm{SL}_2(\Z)$. Thus,  $A_n$ and $B_n$ do not belong to the same $\Aut(\SLnZ)$ orbit. 
\end{example}

%\autoref{ex: slnz} 
Briefly speaking, this counterexample is based on two properties, that $\SLnZ$ is not conjugacy separable, and that $\Aut(\SLnZ)$ is not complicated. However, it is not straightforward that  
a group with internal profinite rigidity 
should be conjugacy separable. 
\iffalse
Thus, it could be interesting to ask a general question. %: 
\begin{question}
Which finitely generated residually finite groups have internal profinite rigiditiy?  
\end{question}
\fi
Thus, it could be interesting to ask in general. 
\begin{question}
Which finitely generated residually finite groups have internal profinite rigiditiy?   
\end{question}
\subsection{Strategy of the proof}\label{subsec:strategy}

It is a fact (see \autoref{equivalent definitions}) that two elements in a finitely generated group $\Gamma$ are profinitely equivalent if and only if their images in the profinite completion $\widehat{\Gamma}$ belong to the same $\Aut(\widehat{\Gamma})$-orbit. However, despite proving  the internal profinite rigidity of $\pi_1\Sigma_g$, this paper does not claim a complete classification of $\Aut(\widehat{\pi_1\Sigma_g})$, which might be too large for consideration. %In essence, the group  $\Aut(\widehat{\pi_1\Sigma_g})$ might be too large for consideration. 
%In essence, the entire $\Aut(\widehat{\pi_1\Sigma_g})$ could be  too large for consideration
%\com{TBC: absolute Galois group}

Instead, the proof of \autoref{mainthm} utilizes 3-manifold techniques, and relies heavily on the author's recent proof of a profinite version of Mostow rigidity in hyperbolic 3-manifolds. 
\begin{sloppypar}
\begin{theorem}[{\cite{Xu26}}]\label{Mostow-intro}
For any complete finite-volume hyperbolic 3-manifold $N$, the fundamental group $\pi_1N$ is  profinitely rigid among all finitely generated 3-manifold groups. In addition, the profinite completion map $\Out(\pi_1N)\to \Out(\widehat{\pi_1N})$ is an isomorphism. 
\end{theorem} 
\end{sloppypar}

%The connection from curves on surfaces to 3-manifolds is established 
Curves on surfaces are related to 3-manifolds via a drilling construction that also  originates from   \cite{Xu26}. 
%Specifically, from a pair of profinitely equivalent elements in $\pi_1\Sg$, we construct a pair of compact 3-manifolds whose fundamental groups have isomorphic profinite completions.  This proceeds by finding a sufficiently deep finite cover $\widetilde{\Sg} \to \Sg$ that resolves the self-intersections of these curves, and drilling out the elevations of these curves (which are simple closed curves in $\widetilde{\Sg}$) in a 3-manifold $\widetilde{\Sg} \times S^1$. The 3-manifolds so constructed are graph manifolds when the elements are represented by simple closed curves or their powers, and are mixed or hyperbolic manifolds otherwise. 
%Specifically, f
From a pair of profinitely equivalent (non-trivial) elements  $\gamma$ and $\gamma'$ in $\pi_1\Sg$, we construct a pair of compact 3-manifolds $M$ and $M'$  whose fundamental groups have isomorphic profinite completions.  
These manifolds arise as link complements in a finite cover of $\Sg \times S^1$. More precisely, 
%This proceeds by finding
we take a (sufficiently deep) 
 finite cover $\Sgt \to \Sg$ which resolves the self-intersections of the curves $\gamma$ and $\gamma'$, and then %drilling
we drill 
 out     elevations of these curves (which are simple closed curves on $\Sgt$) in the 3-manifold $\Sgt \times S^1$. 

In fact, applying the results in \cite{Xu25A} together with \autoref{Mostow-intro}, one  can deduce that $M$ and $M'$ are homeomorphic. Yet, a mere homeomorphism does not directly imply that $\gamma$ and $\gamma'$ fall into the same $\Aut(\pi_1\Sg)$-orbit before we look carefully into this construction. 

%Yet, a mere homeomorphism does not directly imply that $\gamma$ and $\gamma'$ fall into the same $\Aut(\pi_1\Sg)$-orbit. 
%Yet, one cannot tell that $\gamma$ and $\gamma'$ fall into the same $\Aut(\pi_1\Sg)$-orbit from a mere homeomorphism 

%Yet, a mere homeomorphism does not directly imply that $\gamma$ and $\gamma'$ fall into the same $\Aut(\pi_1\Sg)$-orbit, before one carefully look into this construction. 

% The 3-manifolds so constructed are graph manifolds when the elements are represented by simple closed curves or their powers, and are mixed or hyperbolic manifolds otherwise. 

The 3-manifolds $M$ and $M'$ as constructed are graph manifolds when $\gamma$ and $\gamma'$ are represented by simple closed curves or their powers, and are mixed or hyperbolic manifolds otherwise. In the latter case, the hyperbolic JSJ-pieces of $M$ and $M'$ project to  {extended  neighbourhoods} of $\gamma$ and $\gamma'$ in $\Sg$, %which coincides with the minimal locally convex subsurface of $\Sigma_g$ containing the geodesic representative of $\gamma$ when $\Sg$ is equipped with a hyperbolic structure. 
which are   maximal subsurfaces of $\Sg$ filled respectively by $\gamma$ and $\gamma'$. 
%Likewise, the hyperbolic JSJ-pieces of $M'$ project to an {extended  neighbourhood} of $\gamma'$. 
First, applying the profinite detection of JSJ-decomposition by Wilton and Zalesskii \cite{WZ19}, we 
find a homeomorphism of $\Sigma_g$ sending the extended  neighbourhood of $\gamma$ to that of $\gamma'$, 
%deduce that the extended  neighbourhoods of $\gamma$ and $\gamma'$ are topologically equivalent as subsurfaces in $\Sg$. 
Then,   \autoref{Mostow-intro} is used to find a homeomorphism between the extended  neighbourhoods sending the oriented curve $\gamma$ to the oriented curve $\gamma'$. 
Gluing them back appropriately finally implies that $\gamma$ and $\gamma'$ are topologically equivalent in $\Sg$. 

\iffalse
\com{Strategy in the introduction:

1. Apply the drilling construction (by the author) to obtain a pair of 3-manifolds whose fundamental groups have isomorphic profinite completions. 

2. Simple closed case: graph mfd; self-intersecting (non-power): mixed or hyperbolic 

3. In the general case, Wilton--Zalesskii's detection of JSJ help us find a homeomorphism of the surface sending a tubular nbhd to a tubular nbhd. 

4. Profinite version of Mostow-Prasa d rigidity find a homeomorphism between the tubular nbhds that sends the oriented curve to the oriented curve.  

}
\fi 

%\subsection{Relation to existing works}

\subsection{Organization of the paper}
In \autoref{sec: profinite groups}, we reformulate internal profinite rigidity  using profinite completion, and we reduce \autoref{mainthm} to non-power elements. 
\autoref{sec3} introduces profinite Bass--Serre theory, through which most techniques of this paper are formulated. 
\autoref{sec4} is a slight generalization of \cite[Section 9]{Xu26} which intends to recover splittings of profinite surface groups along multicurves. 
This serves as a key step in the drilling construction, and is again applied to prove the topological equivalence between the extended  neighbourhoods. 
\autoref{sec: drill} focuses on the drilling construction. We study the JSJ-decompositions of the drilled manifolds, and establish the profinite isomorphism between their fundamental groups. We finish the proof of \autoref{mainthm} in \autoref{sec: finish}.  We discuss a variant version  of  \autoref{mainthm}  for punctured surfaces in \autoref{sec: remark added}, and prove \autoref{prop: F2 added}.

\subsection{Acknowledgements}

The author would like to thank Marco Boggi, Zhongzi Wang, and Pavel Zalesskii for communications, with particular gratitude to Boggi and Zalesskii for expaining their paper \cite{BZ}. 
He would also like to thank Liam Hanany for  
many useful comments on an earlier draft of this paper, and  especially for pointing out \autoref{prop: F2 added}. 

%\iffalse
\subsection{Tool use}
No sophisticated tools, including AI, were used in the preparation of this work.
%\fi

\section{Profinite groups and internal profinite rigidity}\label{sec: profinite groups}

\subsection{Profinite completion}
\begin{definition}
 A {\em profinite space} is a topological space that is compact, Hausdorff, and totally disconnected. 
%\end{definition}
%\begin{definition}
A {\em profinite group} is a topological group whose underlying space is a profinite space. The category of profinite groups forms a full subcategory of topological groups. 
\end{definition}
Equivalently speaking, a   profinite group is the inverse limit of an inverse system of finite groups indexed over a directed partially ordered set \cite[Theorem 2.1.3]{RZ10}. Every abstract group is associated with a profinite group via the following construction. 
\begin{definition}
Let $\Gamma$ be a group. The {\em profinite completion} of $\Gamma$ is a profinite group defined by 
$$
\widehat{\Gamma}=\limi_{N\unlhd_f \Gamma} \Gamma/N,
$$
where $N$ ranges over all finite-index normal subgroups of $\Gamma$. 
\end{definition}
There is a canonical homomorphism  $\iota : \Gamma \to \widehat{\Gamma}$ sending every element $\gamma \in \Gamma$ to a tuple $(\gamma N) _{N\unlhd_f \Gamma}$, which has dense image. Clearly, $\iota$ is injective if and only if  $\Gamma$ is residually finite. For brevity, we will always identify $\Gamma$ with its image in $\widehat{\Gamma}$ when it is residually finite. 

For any subset $H \subseteq \Gamma$, we denote by $\overline{H}$ the topological closure of $ \iota(H)$ in $\widehat{\Gamma}$. In particular, when $H$ is a finite-index subgroup of $\Gamma$, $\overline{H}$ can be identified with $\widehat{H}$ \cite[Lemma 3.1.4]{RZ10}. 
The profinite completion of $\Gamma$ encodes its data of finite quotient groups, alongside its structure of finite-index subgroups. 
\begin{proposition}[{\cite[Proposition 3.2.2]{RZ10}}]\label{lattice}
For any group $\Gamma$, there is an isomorphism of lattices
\begin{equation*}
\begin{tikzcd}[row sep=0cm]
{\{ \text{Finite-index subgroups of }\Gamma \}} \arrow[r, leftrightarrow] &  {\{ \text{Open subgroups of } \widehat{\Gamma} \} } \\
H \arrow[r, maps to] & \overline{H} \cong \widehat{H} \\ 
\iota^{-1}(U) & U \arrow[l, maps to]  
\end{tikzcd}
\end{equation*}
in which finite-index normal subgroups correspond to open normal subgroups. 
\end{proposition}

In particular,  if $\Gamma'$ and $\Gamma$ are two groups and $\phi: \widehat{\Gamma'}\to\widehat{ \Gamma}$ is an isomorphism, then $\phi$ induces an isomorphism between the lattices of finite-index subgroups of $\Gamma'$ and $\Gamma$. 
\begin{definition}
%Suppose $\Gamma'$ and $\Gamma$ are two groups, and $\phi: \Gamma'\to \Gamma$ is an isomorphism. 
Given an isomorphism $\phi : \widehat{\Gamma' } \to \widehat{\Gamma}$, we say that two finite-index subgroups $H' \le \Gamma'$ and $H\le \Gamma$ form a {\em $\phi$-corresponding pair} if $\phi(\overline{H'})=\overline{H}$. 
In this case, the {\em restriction} of $\phi$ yields an isomorphism $\phi|: \widehat{H'} \to \widehat{H}$. 
\end{definition}

\subsection{The completion functor}

The profinite completion is functorial \cite[Lemma 3.2.3]{RZ10}. A group  homomorphism  $\varphi:\Gamma' \to \Gamma $  canonically induces a continuous homomorphism $\widehat{\varphi}:\widehat{\Gamma'} \to \widehat{\Gamma}$ defined by
\begin{equation*}\begin{tikzcd}
\widehat{\varphi}:\;\widehat{\Gamma'}= \limi\limits_{N'\unlhd_f \Gamma'} \Gamma'/ N'  \arrow[r] &  \limi\limits_{N\unlhd_f \Gamma} \Gamma' / \varphi^{-1}(N) \arrow[r,"\phi"] & \limi\limits_{N\unlhd_f \Gamma} \Gamma/ N =\widehat{\Gamma}.  
\end{tikzcd}\end{equation*}
In particular, the following diagram commutes. 
\begin{equation*}
\begin{tikzcd}
 \Gamma' \arrow[r,"\varphi"] \arrow[d,"\iota'"'] & \Gamma  \arrow[d,"\iota "] \\ 
\widehat{\Gamma'} \arrow[r, "\widehat{\varphi}"] & \widehat{\Gamma }
\end{tikzcd}
\end{equation*}

\begin{proposition}[{\cite[Proposition 3.2.5]{RZ10}}]\label{prop: right exact}
Given a short exact sequence of groups
\begin{equation*}
\centering
\begin{tikzcd}
1 \arrow[r] & K \arrow[r, "\varphi"] & \Gamma \arrow[r, "\psi"] & Q \arrow[r] & 1,
\end{tikzcd}
\end{equation*}
there is an exact sequence of profinite groups
\begin{equation*}
\centering
\begin{tikzcd}
\widehat K \arrow[r, "\widehat \varphi"] & \widehat \Gamma \arrow[r, "\widehat \psi"] & \widehat Q \arrow[r] & 1.
\end{tikzcd}
\end{equation*}
\end{proposition}

\begin{proposition}[{\cite[Lemma 3.2.6]{RZ10}}]\label{prop: left exact}
Suppose $\varphi:H\to \Gamma$ is an injective group homomorphism. Then, 
$\widehat{\varphi}:\widehat{H}\to \widehat{\Gamma}$ is injective if and only if  the profinite topology on $\Gamma$ induces the full profinite topology on $H$ via $\varphi$. 
In this case, we can identify $\overline{\varphi(H)}$ with $\widehat H$. 
\end{proposition}
 
For a group $ G$ and an element $g\in  G$, we denote by $\Inn_g :  G \to  G$   the {\em inner automorphism} defined by $\Inn_g(h)= ghg^{-1}$. 

\begin{definition}
Let $\G'$ and $\G$ be two profinite groups. Two isomorphisms $\Phi: \G'\to \G$ and $\Psi: \G' \to \G$ are {\em conjugacy equivalent} if they differ by an inner automorphism. 
Namely, there exists $g \in \G$ such that $\Psi= \Inn_g \circ \Phi$. 
%Namely, there exists $g \in \G$ such that $\psi= \Inn_g \circ \phi$, where $\Inn_g : \G \to \G$ is the inner automorphism defined by $\Inn_g(h)= ghg^{-1}$. 
\end{definition}

\begin{definition}\label{def: genuine}
 Let $\Gamma'$ and $\Gamma$ be two residually finite groups. An isomorphism $\Phi: \widehat{\Gamma'} \to \widehat{\Gamma}$ is {\em genuine} if it is conjugacy equivalent to the profinite completion of  an isomorphism $\varphi: \Gamma' \to \Gamma$. In particular, $\Gamma'$ and $\Gamma$ are meant to be isomorphic. 
\end{definition}

Using \autoref{def: genuine}, we may restate \autoref{Mostow-intro} in the introduction  as follows. 
\begin{theorem}[\cite{Xu26}]\label{thm: Mostow}
Let $N'$ and $N $ be complete finite-volume hyperbolic 3-manifolds. Suppose $\Phi:\widehat{\pi_1N'} \to \widehat{\pi_1N}$ is an isomorphism. Then  $\pi_1N' \cong \pi_1N$, and $\Phi$ is genuine. 
\end{theorem}

We include here two simple lemmas related to  genuine isomorphisms. 

\begin{lemma}\label{lem: surjection preserve genuine}
Let  $\Gamma',\Gamma,\Delta',\Delta$ be  residually finite groups. Let $p': \Gamma' \to \Delta' $ and $p: \Gamma \to \Delta$ be surjective homomorphisms, and  let $\Phi: \widehat{\Gamma'} \to \widehat{\Gamma}$ and $\Psi: \widehat{\Delta'} \to \widehat{\Delta}$ be isomorphisms of profinite groups such that the following diagram commutes. 
\begin{equation*}
\begin{tikzcd}
\widehat{\Gamma'} \arrow[r,"\Phi","\cong"'] \arrow[d,"\widehat{p'}"', two heads] &  \widehat{\Gamma} \arrow[d, "\widehat{p}" , two heads] \\ 
\widehat{\Delta' } \arrow[r,"\Psi","\cong"'] & \widehat{\Delta} 
\end{tikzcd}
\end{equation*}
Suppose that $\Phi$ is genuine. Then, $\Psi$ is also genuine. 
\end{lemma}
\begin{proof}
%Suppose $g\in \widehat{\Gamma}$ and 
We can fix an element  $g\in \widehat{\Gamma}$ and   an isomorphism $\varphi: \Gamma' \to \Gamma$  such that $\phi= \Inn_g \circ \widehat{\varphi}$. As we   identify $\Gamma',\Gamma,\Delta',\Delta$ with their images in their profinite completions, we have 
$$
 \Psi(\Delta')= %\Psi(p'(\Gamma'))= %
\Psi(\widehat{p'}(\Gamma')) =
 \widehat{p}(\Phi(\Gamma'))= \widehat{p} ( \Inn_g(\Gamma)) = \Inn_{\widehat{p}(g)}( \widehat{ p}(\Gamma) )= \Inn_{\widehat{p}(g)} (\Delta). 
$$
Denoting $h= \widehat{p}(g) \in \widehat{\Delta}$, the restriction of $\Inn_h^{-1} \circ \Psi$ onto $\Delta'$ yields an isomorphism $\psi: \Delta' \to \Delta$. It follows that $\widehat{\psi} = \Inn_h^{-1} \circ \Psi$, since they coincide on  the  dense group $\Delta'$. In particular, $\Psi= \Inn_h \circ \widehat  \psi$ is genuine. 
\end{proof}

\begin{lemma}[{\cite[Corollary 6.14]{Xu26}}]\label{lem: virtually genuine}
Let  $\Gamma'$ and $\Gamma$ be non-elementary Kleinian groups.  Suppose that    $\phi :\widehat{\Gamma'}   \to \widehat{\Gamma}$ is an isomorphism,  and that $H ' \le \Gamma' $ and $H \le \Gamma$ form a $\phi$-corresponding pair of finite-index subgroups. Let $\phi|: \widehat{H'} \to \widehat{H}$ be the restriction of $\phi$. If $\phi|$ is genuine, then $\phi$ is also genuine.   
\end{lemma}

\subsection{Internal profinite rigidity}

In \cite{HMP20}, several equivalent definitions for profinite equivalence were established. We record two useful versions here. One of them is mainly adopted in the proof of \autoref{mainthm}, and the other one illustrates the equivalence between the  {word measure conjecture} and the  {internal profinite rigidity} of free groups.  

Let us first introduce a notation. Let $\Gamma$ be a finitely generated group,  and let $G$ be a finite group. Then, the set of homomorphisms $\mathrm{Hom}(\Gamma,G)$ is finite. For every element $\gamma \in \Gamma$, we can define a probability measure on $G$ by pushing forward the uniform distribution on $\mathrm{Hom}(\Gamma,G)$ via the evaluation map 
$$
\begin{tikzcd}[row sep=0,column sep=0.76cm]
\mathrm{ev}_\gamma: \hspace{-0.45cm}  & \hspace{-0.45cm}\mathrm{Hom}(\Gamma,G) \arrow[rr] & & G \\
& \varphi \arrow[rr, maps to] & & \varphi(\gamma).  
\end{tikzcd}
$$
We denote this probability measure by $P_{\gamma,G}$. In other words, $P_{\gamma,G}$ measures how a random homomorphism takes value at $\gamma$. 
In the case of free groups, $\mathrm{Hom}(F_n,G)$ can be identified with $G^n$, and $\mathrm{ev}_\gamma:G^n\to G$ can be viewed as a word map. In particular,  $P_{\gamma,G}$ is exactly the word measure on $G$ induced by the word $\gamma$ as defined in \cite{Sha13}.

\begin{proposition}[{\cite[Theorem 2.2]{HMP20}}]\label{equivalent definitions}
Suppose $\Gamma$ is a finitely generated group. Let $\gamma$ and $\gamma'$ be elements in $\Gamma$. Then, the following three statements are equivalent. 
\begin{enumerate}[leftmargin=*,label=(\arabic*)]
\item $\gamma$ and $\gamma'$ are profinitely equivalent. 
\item The images of $\gamma$ and $\gamma'$ in \iffalse the profinite completion\fi  $\widehat{\Gamma}$ belong to the same $\Aut(\widehat{\Gamma})$-orbit. 
\item For every finite group $G$, $P_{\gamma,G}=P_{\gamma',G}$. 
\end{enumerate}
\end{proposition}

\subsection{Centralizer and distinguishing powers}

The first piece of information to be deduced from finite images of an element in a surface group is whether it is a non-trivial power. 
We start with the following criterion due to Minasyan \cite{Min12}. %For a group $G$ and an element $g\in G$, we denote by $C_G(g)$ the centralizer of $g$ in $G$. 
For an element $g$ (\textit{resp.}\  a subgroup $H$) in a group $G$, we denote by $C_{G}(g)$ (\textit{resp.}\   $C_{G}(H)$) the centralizer of $g $ (\textit{resp.}\   of $H$) in $G$.

\begin{proposition}[{\cite[Corollary 12.3]{Min12}}]\label{prop: hereditary conjugacy separability}
Let $\Gamma$ be a residually finite group. Suppose that every finite-index subgroup of $\Gamma$ is conjugacy separable. Then, for any element $\gamma \in \Gamma$, $C_{\widehat{\Gamma}}(\gamma)= \overline{C_{\Gamma}(\gamma)}$. 
\end{proposition}

In particular, \autoref{prop: hereditary conjugacy separability} can be applied to surface groups. 
\iffalse
\begin{proposition}
 For any compact surface $\Sigma$, the fundamental group $\pi_1\Sigma$ is conjugacy separable. 
\end{proposition}

Now, we focus on a closed orientable surface  $\Sg$ with genus $g\ge 2$. 
\fi
Let us focus on a closed orientable surface  $\Sg$ with genus $g\ge 2$. 

\begin{lemma}\label{lem: centralizer}
%Let $\gamma \in \Gg$ be a non-trivial element. There is a unique non-power element $\delta\in \Gg$ and a positive integer $d$ such that $\gamma= \delta^d$. Then, $C_{\widehat{\Gg}}(\gamma)=\overline{\langle \delta \rangle }$. 
Let $\gamma \in \Gg$ be a non-trivial element, and let $\delta \in \Gg$ be the unique non-power element lying under $\gamma$, with $\gamma =\delta^d$ for a positive integer $d$. 
Then, $C_{\widehat{\Gg}}(\gamma)=\overline{\langle \delta \rangle }$. 
In addition, $ C_{\widehat{\Gg}}(\gamma) \cong \widehat{\Z}$, and it contains $\overline{\langle \gamma \rangle }$ as an open subgroup of index $d$. 
\end{lemma}
\begin{proof}
It is clear, from the perspective of hyperbolic geometry, that $C_{\Gg}(\gamma)= \langle \delta \rangle$. 
Note that every finite-index subgroup of $\Gg$ is again the  fundamental group of a closed orientable surface, which  is conjugacy separable according to \cite{Ste72'}. Hence,   \autoref{prop: hereditary conjugacy separability} applies, and $C_{\widehat{\Gg}}(\gamma)=\overline{\langle \delta \rangle }$. In addition, $\Gg$ is LERF \cite{Sco78}, and $\langle \delta \rangle  \cong \Z$ is a  finitely generated subgroup of $\Gg$. Thus, \autoref{prop: left exact} implies that $\overline{ \langle \delta \rangle}$ can be identified with $\widehat{\langle \delta \rangle}$, which is isomorphic to $\widehat{\Z}$.  In particular, $\overline{\langle \gamma \rangle } = \overline{\langle \delta^{d} \rangle }$ is an open subgroup in this $\widehat{\Z}$ subgroup with index $d$. 
\end{proof}

\begin{corollary}\label{lem: non-power}
Suppose $\gamma \in \Gg$ is non-trivial and non-power. If $\gamma'\in \Gg$ is profinitely equivalent with $\gamma$, then $\gamma'$ is also non-trivial and non-power. 
\end{corollary}
\begin{proof}
The non-trivialty of $\gamma'$  follows from the residual finiteness of $\Gg$. In addition, \autoref{equivalent definitions} implies that there exsits  an isomorphism $\phi: \widehat{\Gg} \to \widehat{\Gg}$ sending $\gamma$ to $\gamma'$. Consequently, $$\phi(C_{\widehat{\Gg}}(\gamma))=  C_{\widehat{\Gg}}(\gamma')\quad \text{and}  \quad \phi(\overline{\langle \gamma \rangle }) = \overline{\langle \gamma '\rangle }.$$ According to \autoref{lem: centralizer}, $C_{\widehat{\Gg}}(\gamma) = \overline{\langle \gamma \rangle }$. Hence, $C_{\widehat{\Gg}}(\gamma') = \overline{\langle \gamma' \rangle }$, and  \autoref{lem: centralizer} again implies that $\gamma'$ is non-power. 
\end{proof}

\begin{lemma}\label{lem: reduce to non-power}
The group $\Gg$ has internal profinite rigidity if every non-trivial and non-power element is profinitely rigid in $\Gg$. 
\end{lemma}
\begin{proof}
%Suppose that every non-trivial and non-power element is profinitely rigid in $\Gg$. 
The profinite rigidity of the identity element is a consequence of the residual finiteness of $\Gg$. Let $\gamma \in \Gg$ be a non-trivial element that is a proper power. We prove that $\gamma$ is profinitely rigid in $\Gg$ assuming that every non-trivial and non-power element is profinitely rigid in $\Gg$. 

By assumption, there is an integer $d>1$ and a non-power element $\delta \in \Gg$ such that $\gamma=\delta^d$. According to \autoref{lem: centralizer}, $\overline{\langle \gamma \rangle }$ is an index-$d$ open subgroup in $C_{\widehat{\Gg}} (\gamma)=\overline{\langle \delta \rangle}$. 
Suppose that $\gamma' \in \Gg$ is profinitely equivalent with $\gamma$. According to \autoref{equivalent definitions}, we can find an isomorphism $\phi: \widehat{\Gg} \to \widehat{\Gg}$ sending $\gamma$ to $\gamma'$. Consequently,  %$\phi(C_{\widehat{\Gg}}(\gamma))=  C_{\widehat{\Gg}}(\gamma')$ and $\phi(\overline{\langle \gamma \rangle }) = \overline{\langle \gamma '\rangle }$. In particular, 
$\overline{\langle \gamma' \rangle }$ is also an index-$d$ open subgroup in $C_{\widehat{\Gg}} (\gamma')$.  Hence, \autoref{lem: centralizer} implies that $\gamma'$ is also the $d$-th power  of a non-power element $\delta' \in \Gg$. 

Note that $$\phi(\delta) \in  \phi(C_{\widehat{\Gg}}(\gamma))=  C_{\widehat{\Gg}}(\gamma')= \overline{\langle \delta' \rangle }\cong \widehat{\Z},$$ and that $$\phi(\delta)^d =\phi( \delta^d) =\phi(\gamma)=\gamma' =\delta'^d.$$
Since $\widehat{\Z}$ is torsion-free, the $d$-th root of $\gamma'$ in $\overline{\langle \delta' \rangle }\cong \widehat{\Z} $ is unique. Consequently, $\phi(\delta)=\delta'$, which is  to say that $\delta $ and $\delta'$ are profinitely equivalent in $\Gg$. As we have assumed that $\delta$ is profinitely rigid in $\Gg$, we deduce that there exists an isomorphism $\varphi: \Gg \to \Gg$ sending $\delta$ to $\delta'$. Consequently, $\varphi(\gamma)=\varphi(\delta^d) =\delta'^d= \gamma'$. In other words, $\gamma$ is profinitely rigid in $\Gg$. 
\end{proof}

\section{Profinite Bass--Serre theory}\label{sec3}

The proof in this paper is mainly formulated in the language of profinite Bass--Serre theory, and we explain some related concepts in this section. 

\subsection{Graph of groups}\label{subsec3.1}
\begin{definition}\label{def: finite oriented graph}
A {\em finite oriented  graph} $X$ is a finite set $X=V(X)\sqcup E(X)$, with $V(X)$ and $E(X)$  denoting the set of vertices and edges respectively, together with two maps $d_+,d_-: E(X)\to V(X)$ assigning the positive and negative endpoints of the edges. 
All finite oriented  graphs in this paper are meant to be connected.  
\end{definition}

\begin{definition}
A {\em graph of (abstract) groups} over the finite oriented graph $X$, denoted by $(G,X)$, consists of a group $G_x$ associated to each $x\in X$, and injective homomorphisms $\varphi_{e,+}:G_e\to G_{d_+(e)}$ and $\varphi_{e,-}:G_e\to G_{d_-(e)}$ for each $e\in E(X)$. 
\end{definition}

\begin{definition}\label{DEF: Fundamental group of graph of group}
Let $(G,X)$ be a graph of groups, and let $T$ be a maximal subtree of $X$. Denote by $F_{E}$ the free group over $E(X)$ with generators $t_e$  ($e\in E(X)$). The {\em fundamental group} of $(G,X)$ with respect to $T$ is defined as
$$
\pi_1(G,X,T)=\left ((\ast_{v\in V(\Gamma)}G_v)\ast F_{E}\right )/N,
$$ 
where $N$ is the normal subgroup generated by $$\{t_e\mid e\in E(T)\}\cup \{\varphi_{e,-}(g)^{-1}\cdot t_e\cdot \varphi_{e,+}(g)\cdot  t_e^{-1}\mid e\in E(X),\,g\in G_e\}.$$
\end{definition}

%It follows from \cite[Proposition 20]{Ser80} that up to isomorphism, $\pi_1(G,X,T)$ is independent with the choice of the maximal subtree $T$. 
%We will thus   abbreviate  the notation into $\pi_1(G,X)$  when the specification of $T$ is not important.

The isomorphism type of $\pi_1(G,X,T)$  is independent with the choice of the maximal subtree $T$; see \cite[Proposition 20]{Ser80}.  We will thus   abbreviate  the notation into $\pi_1(G,X)$  when there is no need for a specification of $T$. In context, we usually refer to $(G,X)$ as a {\em splitting} of $\pi_1(G,X)$. It is known, see e.g.\   \cite[Proposition 6.2.1]{Geo07}, that $G_x$ injects into $\pi_1(G,X)$ for every $x\in X$. 

Geometrically, the fundamental group of a graph of group encodes the fundamental group of a graph of spaces. Indeed, suppose that for each $x\in X$, $Y_x$ is a CW-complex such that $\pi_1Y_x=G_x$. For $e\in E$, let $\phi_{e,\pm}:Y_e\to Y_{d_{\pm}(e)}$ be cellular maps  that induce,  up to homotopy, the group homomorphisms $\varphi_{e,\pm}: \pi_1Y_e\to \pi_1Y_{d_{\pm}(e)}$. Then, we can construct a CW-complex $$Y=\left(\bigsqcup_{e\in E(X)} Y_e\times[-1,+1]\right) \bigcup_{\phi_{e,\pm}} \left(\bigsqcup _{v\in V(X)} Y_v\right).$$ It follows  that $\pi_1(Y)\cong \pi_1(G,X)$.%, see  \cite{SW79}. 

This theory also extends to profinite groups.
We provide a brief introduction here, and refer the readers to \cite{Rib17} for more details.  

\begin{definition}
A {\em graph of profinite groups} over the finite oriented graph $X$, denoted by $(\G,X)$, consists of a profinite group $\G_x$ associated to each $x\in X$, and injective continuous homomorphisms $\varphi_{e,+}:\G_e\to \G_{d_+(e)}$ and $\varphi_{e,-}:\G_e\to \G_{d_-(e)}$ for each $e\in E(X)$. 
\end{definition}

For profinite groups $\G_1$ and $\G_2$, let $\G_1\amalg G_2$ denote their free profinite product.

\begin{definition}\label{DEF: Profinite fundamental group of graph of profinite group}
Let $(\G,X)$ be a finite graph of profinite groups, and let $T$ be a maximal subtree of $X$. Denote by $\mathcal F_{E}$ the free profinite group over $E(X)$ with generators $t_e$  ($e\in E(X)$). The {\em profinite fundamental group} of $(\G,X)$ with respect to $T$ is defined as
$$
\Pi_1(\G,X,T)=\left ((\amalg_{v\in V(\Gamma)}\G_v)\amalg \mathcal{F}_{E}\right )/\mathcal N,
$$ 
where $\mathcal N$ is the closed normal subgroup generated by $$\{t_e\mid e\in E(T)\}\cup \{\varphi_{e,-}(g)^{-1}\cdot t_e\cdot \varphi_{e,+}(g)\cdot  t_e^{-1}\mid e\in E(X),\,g\in \G_e\}.$$
\end{definition}

$\Pi_1(\G,X,T)$ is a profinite group. According to \cite[Theorem 6.2.4]{Rib17}, the isomorphism type of $\Pi_1(\G,X,T)$ is also independent  with the choice of the maximal subtree $T$. %We will also omit the specification $T$. 
We will as well abbreviate it into $\Pi_1(\G,X)$ when the specification of $T$ is irrelavent.

\begin{definition}
A finite graph of profinite groups $(\G,X)$ is called \textit{injective} if for every $v\in V(\Gamma)$, the apparent homomorphism $ \G_v\to  \Pi_1(\G,X)$ is injective.
\end{definition}

%Note that there exist non-injective examples in the profinite settings as constructed by \cite{Rib73}, though injectivity always holds in the classical settings, see \cite[Proposition 6.2.1]{Geo07}. 

We remark that although injectivity always holds in the classical setting, there exist non-injective examples in the profinite setting as constructed by \cite{Rib73}. 

We may relate a graph of abstract groups with a graph of profinite groups via profinite completion. 
Let  $(G,X)$ be a graph of groups, and suppose  that  for each $e\in E(X)$, the profinite topology on $G_{d_{\pm}(e)}$ induces the full profinite topology on $G_e$ through $\varphi_{e,\pm}$.  Then, we can  define  a graph of profinite groups $(\widehat{G},X)$ over the same   graph $X$ through   replacing the groups and the homomorphisms between them by their profinite completions.  
%associated to $x\in X$ by  the profinite completion $\widehat{G_x}$, and replacing the homomorphisms by the profinite completions $\originalwidehat{\varphi_{e,\pm}}:\widehat{ G_e}\to \originalwidehat{  G_{d_{\pm}(e)}}$.
 Indeed, the  homomorphisms  $\originalwidehat{\varphi_{e,\pm}}:\widehat{ G_e}\to \widehat{  G_{d_{\pm}(e)}}$  are injective according to \autoref{prop: left exact}.

From \autoref{DEF: Fundamental group of graph of group} and \autoref{DEF: Profinite fundamental group of graph of profinite group}, there is  a group homomorphism $\theta: \pi_1(G,X)\to \Pi_1(\widehat{G},X)$ constructed via  the canonical homomorphisms $G_x\to \widehat{G_x}$. \cite[Lemma 3.2.1]{RZ10}  implies that $\theta$ extends to a unique continuous homomorphism $\Theta: \widehat{\pi_1(G,X)}\to \Pi_1(\widehat{G},X)$  compatible with  $\pi_1(G,X)\to \widehat{\pi_1(G,X)}$. 
%Indeed, $\xi$ has dense image in $\Pi_1(\widehat{G},X)$, and $\Xi$ is hence surjective. 

\begin{definition}
A graph of groups $(G,X)$ is called \textit{adequate} if   $\pi_1(G,X)$ is residually finite, and for each $x\in X$, the profinite topology of $\pi_1(G,X)$ induces the full profinite topology on   $G_x$. 
\end{definition}

\begin{proposition}[{\cite[Theorem 6.5.3]{Rib17}}]\label{THM: Efficient completion}
Let $(G,X)$ be an adequate finite graph of groups. Then  $(\widehat{G},X)$ is injective, and  $\Theta:\widehat{\pi_1(G,X)}\to \Pi_1(\widehat{G},X)$ defined above is an isomorphism. 
\end{proposition}

\subsection{Congruent homomorphism}
In this subsection, we introduce a specific type of maps between graphs of (profinite) groups. These maps can in fact be defined over possibly different graphs. However, the freedom in the choice of maximal subtrees would introduce extra conjugators in subsequent discussions. We therefore restrict, for simplicity, to maps over the same graph.

\begin{definition}
Let $X$ be a finite oriented graph, and let $(\G',X)$, $(\G ,X)$ be two graphs of profinite groups. A {\em congruent homomorphism} $(f_\bullet, h_\bullet)$ from $(\G' ,X)$ to $(\G,X)$ consists of the following data. 
\begin{enumerate}[leftmargin=*, label=(\arabic*)]
\item For every $x\in X$, $f_x: \G'_x\to \G_x$ is a continuous homomorphism. 
\item For every $e\in E(X)$ and $\sigma \in \{+,-\}$, $h_{e,\sigma}$ is an element in $\G_{d_{\sigma}(e)}$ such that the following diagram commutes. 
\begin{equation}\label{diag: def conghom}
\begin{tikzcd}[column sep=large, row sep=huge]
\G'_e \arrow[rr,"\varphi_{e,\sigma}'"] \arrow[d,"f_e"']  & & \G'_{d_{\sigma}(e)} \arrow[d,"f_v"] \\ 
\G _e \arrow[r," \varphi_{e, \sigma} "]  & \G _{d_{\sigma}(e)} \arrow[r,"\Inn_{h_{e,\sigma}}","\cong"'] & \G _{d_{\sigma}(e)} 
\end{tikzcd}
\end{equation}
\end{enumerate}
\end{definition}

It is worth emphasizing that the elements $h_{e,\pm}$  do constitute part of the data of the congruent homomorphism, since the conjugator satisfying diagram (\ref{diag: def conghom}) might not be unique. Although they are less important in most applications, these conjugators do play a role in the following construction. 

\begin{proposition}\label{prop: congruent homomorphism induce homomorphism}
Let $X$ be a finite oriented graph. We fix a maximal subtree $T\subseteq X$ and a basepoint $u \in V( X) $. Suppose $(\G' ,X)$ and $(\G ,X)$ are two graphs of profinite groups, and $(f_\bullet,h_\bullet)$ is a congruent homomorphism from $(\G',X)$ to  $(\G ,X)$. Then, $(f_\bullet, h_\bullet)$ canonically induces a continuous homomorphism $$\Phi_{(f_\bullet, h_\bullet)}: \Pi_1(\G',X,T) \tto \Pi_1(\G ,X,T).$$
\end{proposition}
\begin{proof}
The homomorphism is purely constructive. Following \autoref{DEF: Profinite fundamental group of graph of profinite group}, let $\mathcal{F}_E'$ and $\mathcal{F}_E $ be   free profinite groups over $E(X)$ with generators denoted by $t_e$ and $t_e'$ respectively, and let   $\mathcal{N}' \unlhd (\amalg_{v\in V(\Gamma)} \G_v')\amalg \mathcal{F}_E'$ and $\mathcal{N} \unlhd (\amalg_{v\in V(\Gamma)} \G_v)\amalg \mathcal{F}_E$ be the closed normal subgroups as defined such that $\Pi_1(\G',X,T)=   ((\amalg_{v\in V(\Gamma)} \G_v')\amalg \mathcal{F}_E' ) / \mathcal{N}'$ and $\Pi_1(\G,X,T)=   ((\amalg_{v\in V(\Gamma)} \G_v)\amalg \mathcal{F}_E ) / \mathcal{N}$.

%The homomorphism follows from a direct construction. Following \autoref{DEF: Profinite fundamental group of graph of profinite group}, let $\mathcal{F}_E$ be the free profinite group over $E(X)$ with generators denoted by $t_e$, and let $$\mathcal{N} \unlhd (\amalg_{v\in V(\Gamma)} \G_v)\amalg \mathcal{F}_E \quad\text{and}\quad \mathcal{N}' \unlhd (\amalg_{v\in V(\Gamma)} \G_v')\amalg \mathcal{F}_E$$ be the closed normal subgroups as defined such that $$\Pi_1(\G,X,T)=  \left((\amalg_{v\in V(\Gamma)} \G_v)\amalg \mathcal{F}_E\right) / \mathcal{N} \quad \text{and} \quad \Pi_1(\G,X,T)=  \left((\amalg_{v\in V(\Gamma)} \G_v')\amalg \mathcal{F}_E\right) / \mathcal{N}'.$$

First, we assign an element $g_w \in \amalg_{v\in V(X)} \G_x $ for each $w\in V(X)$.  Let $g_u=1$ be the identity element in $\amalg_{v\in V(X)} \G_x $. For any $w  \in V(X)\setminus \{u\}$,  consider the unique path connecting $u$ and $w$ in $T$, namely a concatenation of distinct vertices $u=v_0, v_1, \cdots, v_{n-1}, v_n= w$ joined by edges $e_1,\cdots, e_n \in E(T)$. Suppose $ \epsilon_i, \sigma_i\in \{+,  -\}$ such that $d_{\epsilon_i}(e_i) =v_{i-1}$ and $d_{\sigma_i}(e_i)= v_i$. Then we define
\begin{equation}\label{equ:gw}
g_w= h_{e_1,\epsilon_1} h_{e_1,\sigma_1}^{-1} h_{e_2,\epsilon_2} h_{e_2,\sigma_2}^{-1} \cdots \cdots h_{e_n,\epsilon_n} h_{e_n,\sigma_n}^{-1} \in \amalg_{v\in V(X)} \G_x .
\end{equation}

Using free profinite products, we can define a homomorphism
$$
\Psi: (\amalg_{v\in V(\Gamma)} \G_v')\amalg \mathcal{F}_E' \tto (\amalg_{v\in V(\Gamma)} \G_v)\amalg \mathcal{F}_E
$$
by setting: 
\begin{enumerate}[label=(\roman*),widest=iii]
\item 
for $v\in V(\Gamma)$, $\Psi|_{\G_v'}= \Inn_{g_v}\circ f_v$;
\item for $e\in E(T)$, $\Psi(t_e')=1$; 
\item for $e\in E(X)\setminus E(T)$, $\Psi(t_e')= g_{d_-(e)}\cdot h_{e,-} \cdot  t_e  \cdot  h^{-1}_{e,+} \cdot g^{-1}_{d_+(e)}$. 
\end{enumerate}
It can be verified that $\Psi(\mathcal{N}') \subseteq \mathcal{N} $.  Indeed, for any $e\in E(T)$ and $g\in \G_e'$, $$\Psi(\varphi_{e,-}'(g)^{-1} t_e' \varphi_{e,+}'(g) t _e^{\prime \, -1})= \Inn_{g_{d_-(e)}h_{e,-}}\left(\varphi_{e,-} (f_e(g))^{-1} \varphi_{e,+}  (f_e(g))\right ) \in \mathcal{N} ;$$ and for any $e\in E(X)\setminus E(T)$ and $g\in \G_e$, 
$$
\Psi(\varphi_{e,-}'(g)^{-1} t_e' \varphi_{e,+}(g) t_e^{\prime \, -1}) =\Inn_{g_{d_-(e)}h_{e,-}}\left( \varphi_{e,-} (f_e(g))^{-1} t_e  \varphi_{e,+}  (f_e(g)) t_e^{-1} \right) \in \mathcal{N}. 
$$

As a consequence, $\Psi$ descends to a homomorphism 
$$
%\Phi_{(f_\bullet, h_\bullet)}: \Pi_1(\G,X,T)  = \left( (\amalg_{v\in V(\Gamma)} \G_v)\amalg \mathcal{F}_E  \right ) / \mathcal {N} \tto \left( (\amalg_{v\in V(\Gamma)} \G_v')\amalg \mathcal{F}_E  \right ) / \mathcal {N}' = \Pi_1(\G',X,T).
\left( (\amalg_{v\in V(\Gamma)} \G_v')\amalg \mathcal{F}_E'  \right ) / \mathcal {N}' \tto \left( (\amalg_{v\in V(\Gamma)} \G_v )\amalg \mathcal{F}_E'  \right ) / \mathcal {N}  
$$
which we define as $\Phi_{(f_\bullet, h_\bullet)} : \Pi_1(\G',X,T) \to \Pi_1(\G , X, T)$. 
\end{proof}

\autoref{prop: congruent homomorphism induce homomorphism} is a profinite analogue of the discrete version discussed in  \cite[Chapter 8, Lemma 20]{Coh89}. We remark that the homomorphism $\Phi_{(f_\bullet, h_\bullet)}$ depends on the choice of the basepoint $u\in V(X)$. In fact, changing the basepoint alters $\Phi_{(f_\bullet, h_\bullet)}$ by an inner automorphism of the target group $\Pi_1(\G ,X,T)$.

%A composition of congruent homomorphisms

A composition of congruent homomorphisms again produces a congruent homomorphism. 
\iffalse
For instance, let $(\G'',X)$, $(\G',X)$ and $(\G,X)$ be graphs of profinite groups over the same finite oriented graph $X$. Suppose $(f'_\bullet, h'_\bullet)$ is a congruent homomorphism from $(\G'',X)$ to $(\G',X)$, and $(f_\bullet ,   h_\bullet )$ is a congruent homomorphism from $(\G',X)$ to $(\G ,X)$. Then, $(\widetilde{f}_\bullet, \widetilde{h}_\bullet) =(f_\bullet ,   h_\bullet )  \circ (f_\bullet', h_\bullet')$ is a congruent homomorphism from $(\G'',X)$ to $(\G,X)$ defined by $\widetilde{f}_x= f_x \circ f'_x$ for every $x\in X$, and $\widetilde{h}_{e, \sigma } = f_{d_{\sigma}(e)}(h'_{e,\sigma}) \cdot  h _{e,\sigma}$ for every $e\in E(X)$ and $\sigma\in \{+,-\}$. 
\fi
\begin{definition}\label{def: composition}
Let $(\G'',X)$, $(\G',X)$ and $(\G,X)$ be graphs of profinite groups over the same finite oriented graph $X$. Suppose $(f'_\bullet, h'_\bullet)$ is a congruent homomorphism from $(\G'',X)$ to $(\G',X)$, and $(f_\bullet ,   h_\bullet )$ is a congruent homomorphism from $(\G',X)$ to $(\G ,X)$. Then, their {\em composition} $(\widetilde{f}_\bullet, \widetilde{h}_\bullet) =(f_\bullet ,   h_\bullet )  \circ (f_\bullet', h_\bullet')$ is a congruent homomorphism from $(\G'',X)$ to $(\G,X)$ defined by $$\widetilde{f}_x= f_x \circ f'_x$$ for every $x\in X$, and $$\widetilde{h}_{e, \sigma } = f_{d_{\sigma}(e)}(h'_{e,\sigma}) \cdot  h _{e,\sigma}$$ for every $e\in E(X)$ and $\sigma\in \{+,-\}$. 
\end{definition}

%This construction is in fact functorial. 

The construction of \autoref{prop: congruent homomorphism induce homomorphism} is natural in the following sense. 
\begin{proposition}\label{prop: composition}
With the maximal subtree $T\subseteq X$ and the basepoint $u\in V(X)$ fixed,  $\Phi_{(f_\bullet, h_\bullet)\circ (f'_\bullet, h'_\bullet)} = \Phi_{(f_\bullet, h_\bullet)} \circ \Phi_{(f'_\bullet, h'_\bullet)}$. 
\end{proposition}
\begin{proof}
This follows directly from the construction of \autoref{prop: congruent homomorphism induce homomorphism}. 
For every  $w\in V(X)$, let $g_w$, $g'_w$, and $\widetilde{g}_w$ be the elements appearing in (\ref{equ:gw}) constructed with respect to the congruent homomorphisms $(f_\bullet,h_\bullet)$, $(f_\bullet',h_\bullet')$, and  $(\widetilde{f}_\bullet, \widetilde{h}_\bullet) =(f_\bullet ,   h_\bullet )  \circ (f_\bullet', h_\bullet')$ respectively. Let $\Psi: (\amalg_{v\in V(\Gamma)} \G_v')\amalg \mathcal{F}_E' \tto (\amalg_{v\in V(\Gamma)} \G_v)\amalg \mathcal{F}_E$ be the homomorphism constructed in \autoref{prop: congruent homomorphism induce homomorphism} for $(f_\bullet,h_\bullet)$. A simple inductive argument shows that $\widetilde{g}_w=\Psi(g'_w) \cdot g_w$ for every $w\in V(X)$. Then, it is direct to verify on each vertex subgroup and on each additional generator $t_e$ that $\Phi_{(f_\bullet, h_\bullet)\circ (f'_\bullet, h'_\bullet)} = \Phi_{(f_\bullet, h_\bullet)} \circ \Phi_{(f'_\bullet, h'_\bullet)}$.
\end{proof}

\begin{definition}
A congruent homomorphism $(f_\bullet,h_\bullet)$ from $(\G',X)$ to $(\G,X)$ is a {\em congruent isomorphism} if $f_x$ is an isomorphism for every $x\in X$. 
\end{definition}

\begin{corollary}\label{cor: congruent isomorphism induce isomorphism}
Let $(f_\bullet,h_\bullet)$  be a congruent isomorphism from $(\G',X)$ to $(\G,X)$. Then, $\Phi_{(f_\bullet, h_\bullet)}: \Pi_1(\G',X, T) \to \Pi_1(\G,X,T)$ is an isomorphism.  
\end{corollary}
\begin{proof}
We can construct an inverse congruent isomorphism $(f'_\bullet, h'_\bullet)$ from $(\G,X)$ to $(\G',X)$ by setting $f'_x =  f_x^{-1}$ for $x\in X$, and $h'_{e,\pm} = f_{d_{\pm}(e)}^{-1}(h_{e,\pm}^{-1})$ for $e\in E(X)$. Then,  $(f_\bullet,h_\bullet)$  and  $(f'_\bullet, h'_\bullet)$ are inverses of each other. Note that the identity congruent homomorphism induces the identity map on the profinite fundamental group by construction of \autoref{prop: congruent homomorphism induce homomorphism}. Hence, $\Phi_{(f_\bullet, h_\bullet)}$ and $\Phi_{(f_\bullet', h_\bullet')}$ are inverses of each other according to \autoref{prop: composition}. In particular, they are isomorphisms. 
\end{proof}

\subsection{Profinite Bass--Serre tree}
\begin{definition}\label{def: profinite tree}
A {\em profinite tree} is a profinite space $\Y$ equipped with a closed subspace $V(\Y)\subseteq \Y$ and two continuous retraction maps $\partial_+,\partial_-: \Y \to V(\Y)$ such that the following sequence is exact: 
\begin{equation*}
\centering
\begin{tikzcd}[column sep=large,row sep=-0.3cm]
0 \arrow[r] & {\widehat{\Z}[\![{(\Y/V(\Y),\ast)}]\!]} \arrow[r,"\partial_+-\partial_-"] & \widehat{\Z}[\![{V(\Y)} ]\!]\arrow[r,"\epsilon"] & \widehat{\Z} \arrow[r] & 0 .
\end{tikzcd}
\end{equation*}
The subset $V(\Y)$ is referred to as the set of {\em vertices}, and the subset $E(\Y)=\Y \setminus V(\Y)$ is referred to as the set of {\em edges}. 
\end{definition}

A profinite tree as described can always be viewed as an oriented combinatorial graph by forgetting its topology, or as an unoriented combinatorial graph by forgetting its orientation simultaneously. A profinite group $\Pi$ {\em acting} on the profinite tree $\Y$ is always meant to be a left action such that the action map $\Pi\times \Y \to \Y$ is continuous. 

Given a finite graph of profinite groups $(\G,X)$, there is a standard profinite tree on which $\Pi_1(\G,X)$ acts. For simplicity, we always assume that $(\G,X)$ is injective, and we choose a maximal subtree $T\subseteq X$. For every vertex $v\in V(X)$, we can identify $\G_v$ with its image in $\Pi_1(\G,X,T)$; and for every edge $e\in E(X)$, we can identify $\G_e$ with the image of 
%$$\G_e \xrightarrow{\varphi_{e,-}} \G_{d_-(e)} \tto \Pi_1(\G,X,T).$$ 
\begin{equation*}
\begin{tikzcd}
\G_e \arrow[r, " \varphi_{e,-}" ]  &  \G_{d_-(e)} \arrow[r] & \Pi_1(\G,X,T). 
\end{tikzcd}
\end{equation*}
As such, $\G_v$ and $\G_e$ represent closed subgroups in $\Pi_1(\G,X,T)$, and their left coset spaces (equipped with the quotient topologies) are profinite spaces. The profinite tree $\Y$ is then defined by 
\begin{equation*}
V(\Y)=\bigsqcup_{v\in V(X)} \Pi_1(\G,X,T)/\G_v,\; \;\; E(\Y)= \bigsqcup_{e\in E(X)} \Pi_1(\G,X,T)/\G_e,\; 
\end{equation*}
and 
$$
\Y=V(\Y)\sqcup E(\Y),  
$$
to which we equip with the disjoint union topology, alongside  the retraction maps $\partial_{\pm}$ defined on $E(\Y)$ by 
\begin{equation*}
\partial_-(h\G_e)=h\G_{d^{-}(e)},\;\partial_+(h\G_e)=ht_e\G_{d^{+}(e)}, \quad e\in E(X),\,h\in \Pi_1(\G,X,T).
\end{equation*}
It follows from \autoref{DEF: Profinite fundamental group of graph of profinite group} that $\partial_{\pm}$ are well-defined  and  continuous, and it is proven in \cite[Corollary 6.3.6]{Rib17}  that $\Y$ is  a profinite tree. The profinite group $\Pi_1(\G,X,T)$ acts on $\Y$ by left multiplication, and the quotient graph $\Y/ \Pi_1(\G,X,T)$ is exactly $X$. 

\begin{definition}
Let $(\G,X)$ be an injective finite graph of profinite groups. The profinite tree $\Y$ so defined is called the {\em profinite Bass--Serre tree} associated to $(\G,X)$. 
\end{definition}

We remark that the construction of the profinite Bass--Serre tree is independent with the choice of the maximal subtree $T\subseteq X$. More precisely, if $T'\subseteq X$ is another maximal subtree and $\Y'$ is the profinite Bass--Serre tree constructed with respect to $T'$, then there exists an isomorphism of profinite trees $\Y\to \Y'$ that is equivariant with the isomorphism of profinite groups $\Pi_1(\G,X,T) \to \Pi_1(\G,X,T')$; see \cite[Theorem 6.3.3]{Rib17}. Hence, we shall not specify the maximal subtree, wherever unambiguous, when referring to the profinite Bass--Serre tree.

%Moreover, we may alter the orientation of some of the edges in $X$ to obtain a 
%In addition, if $X^\star$ is the finite oriented graph obtained from $X$ by reversing the orientations of some of its edges, and $T^\star$ is the same maximal subtree with orientation reoriented, then there is an apparent isomorphism $\xi:\Pi_1(\G,X,T)\to \Pi_1(\G,X^\star,T^\star)$. Let $\Y$ and $\Y^\star$ be the profinite Bass--Serre trees associated to $(\G,X)$ and $(\G,X^\star)$. Then, there exists a $\xi$-equivariant isomorphism $\Xi: \Y\to \Y^\star$ as unoriented combinatorial graphs. Indeed, $\Xi$ reverses the orientation of an edge $e\in E(\Y)$ if and only if the orientation of the image of $e$ in $X$ is reversed in $X^\star$. 

In addition, let $X^\star$ be obtained from $X$ by reorienting some of its edges, and let $T^\star$ be the same maximal subtree reoriented accordingly. Then we have an apparent isomorphism $\xi:\Pi_1(\G,X,T)\to \Pi_1(\G,X^\star,T^\star)$.
Suppose $\Y$ and $\Y^\star$ are respectively the profinite Bass--Serre trees associated to $(\G,X)$ and $(\G,X^\star)$. Then, there exists a $\xi$-equivariant isomorphism $\Xi:\Y\to \Y^\star$ as unoriented combinatorial graphs. Indeed, $\Xi$ reverses the orientation of an edge $e\in E(\Y)$ exactly when the orientation of its image in $X$ is reversed in $X^\star$.

\begin{proposition}[{\cite[Lemma 3.12]{Xu25A}}]\label{prop: induce congruent}
Let $(\G',X')$ and $(\G,X)$ be two injective graphs of profinite groups, and let $\Y'$ and $\Y$ be their profinite Bass--Serre trees. Suppose $\phi: \Pi_1(\G',X')\to \Pi_1(\G,X)$ is an isomorphism of profinite groups, and $\psi: \Y'\to \Y$ is a $\phi$-equivariant isomorphism of unoriented combinatorial graphs.
%and there exists a $\phi$-equivariant isomorphism of unoriented combinatorial graphs $\psi: \Y'\to \Y$. 
Then:  
\begin{enumerate}[label=(\arabic*), leftmargin=*]
\item\label{induce-congruent-1} There is a reorientation $X^\star$ of $X$ such that composing with the isomorphisms $\xi: \Pi_1(\G,X)\to \Pi_1(\G,X^\star)$ and $\Xi:\Y\to \Y^\star$ described above, \begin{equation*} \begin{tikzcd}\psi^\star: \Y' \arrow[r,"\psi"] &  \Y   \arrow[r,"\Xi"]  &  \Y^\star\end{tikzcd}\end{equation*} is an isomorphism of (oriented) profinite trees equivariant with \begin{equation*} \begin{tikzcd} \phi^\star: \Pi_1(\G',X') \arrow[r,"\phi"] &  \Pi_1(\G,X)  \arrow[r,"\xi"] &  \Pi_1(\G,X^\star).\end{tikzcd}\end{equation*}  
\item $\psi^\star$ descends, via the profinite group actions, to an isomorphism of finite oriented graphs  {$\psi^\dagger: X'\to X^\star$}. Under this identification, there exists a congruent isomorphism $(f_\bullet,h_\bullet)$ from $(\G',X')$ to $(\G,X^\star)$. 
\item\label{induce-congruent-3} 
\iffalse
For any $v\in V(X')$, suppose $g\in \Pi_1(\G,X)$ such that $\psi$ sends the vertex $\G'_{v}\in V(\Y')$ to $g\G_{\psi^\dagger(v)}\in V(\Y)$. Then $f_{v}$ can be chosen such that 
%$$f_v=(\Inn_{g}^{-1}\circ \phi)|_{\G'_v}.$$
%\iffalse
the following diagram commutes.
\begin{equation*}
\begin{tikzcd}[row sep=large]
\G'_v \arrow[d,hook] \arrow[rr,"f_v"] & & \G_{\psi^\dagger(v)} \arrow[d,hook] \\
\Pi_1(\G',X') \arrow[r,"\phi"] & \Pi_1(\G,X) \arrow[r,"\Inn_{g}^{-1}"] & \Pi_1(\G,X)
\end{tikzcd}
\end{equation*}
%\fi
\fi
%We also view $\psi^\dagger: X' \to X$ as an isomorphism of unoriented graphs. 
Given any point (vertex or edge) $x\in X'$, suppose $g\in \Pi_1(\G,X^\star)$ such that $\psi$ sends $\G'_{x}\in  \Y' $ to $g\G_{\psi^\dagger(x)}\in  \Y^\star $. Then, the isomorphism $f_{x}$ can be chosen such that 
%$$f_v=(\Inn_{g}^{-1}\circ \phi)|_{\G'_v}.$$
%\iffalse
the following diagram commutes.
\begin{equation*}
\begin{tikzcd}[row sep=large]
\G'_x \arrow[d,hook] \arrow[rr,"f_x"] & & \G_{\psi^\dagger(x)} \arrow[d,hook] \\
\Pi_1(\G',X') \arrow[r,"\phi^\star"] & \Pi_1(\G,X^\star) \arrow[r,"\Inn_{g}^{-1}"] & \Pi_1(\G,X^\star)
\end{tikzcd}
\end{equation*}
%\fi
\end{enumerate}
\end{proposition}

\autoref{prop: induce congruent} is mainly proven in \cite[Lemma 3.12]{Xu25A}. In addition to that, we provide some extra explanations for statement \ref{induce-congruent-1}. 
%Since $\psi$ is $\phi$-equivariant, quotienting $\Y'$ and $\Y$ by the actions of $\Pi_1(\G',X')$ and $\Pi_1(\G,X)$ yields an isomorphism of unoriented finite graphs $\psi^\ddagger: X'\to X$. There is a unique 
Since $\psi$ is $\phi$-equivariant, the set of edges in $\Y$ whose orientations are reversed by $\psi$ from that of $\Y'$ form  a collection of $\Pi_1(\G,X)$-orbits. These edges project to a subset of edges in $X$, and  $X^\star$ is defined by reorienting these edges. By construction, the combinatorial isomorphism $\psi^\star$ from  $\Y'$ to the reoriented profinite Bass--Serre tree $\Y^\star$  is then orientation-preserving on the edges.  It is explained in \cite[Remark 3.13(2)]{Xu25A} that $\psi^\star$ is indeed an isomorphism of profinite trees, i.e.\  additionally a homeomorphism. The remaining parts of \autoref{prop: induce congruent} strictly follow from  \cite[Lemma 3.12]{Xu25A}.

\begin{remark}
By \autoref{cor: congruent isomorphism induce isomorphism}, the congruent isomorphism $(f_\bullet,h_\bullet)$ also re-induces an isomorphism $\Phi_{(f_\bullet,h_\bullet)}: \Pi_1(\G',X')\to \Pi_1(\G,X^\star)\cong \Pi_1(\G,X)$. In fact, if one follows precisely the conjugators $h_{\bullet}$ from the proof of \cite[Lemma 3.12]{Xu25A}, then $\Phi_{(f_\bullet,h_\bullet)}$ is  {conjugacy equivalent} with $\phi$.  
\end{remark}

We also include here a simple lemma regarding the profinite Bass--Serre tree. 
\begin{lemma}\label{lem: fix edge}
Let $(\G,X)$ be an injective graph of profinite groups, and let $\Y$ be the associated profinite Bass--Serre tree. Let $g\in \Pi_1(\G,X)$ be an element acting $\Y$, whose set of fixed points is not a singleton. Suppose $g$ fixes a vertex $v\in V(\Y)$. Then, $g$ also fixes an edge $e\in E(\Y)$ adjoint to $v$, i.e.\ $\partial_+(e)=v$ or $\partial_-(e)=v$. 
\end{lemma}
\begin{proof}
Denote by $\mathrm{Fix}_g(\Y)$ the set of fixed points of $g$. 
According to \cite[Theorem 4.1.5]{Rib17}, $\mathrm{Fix}_g(\Y)$ is a subtree of $\Y$. By construction of the profinite Bass--Serre tree, $E(\Y)$ is closed in $\Y$. Thus, $E( \mathrm{Fix}_g(\Y))=E(\Y)\cap \mathrm{Fix}_g(\Y)$ is also closed in $\mathrm{Fix}_g(\Y)$. Since $\mathrm{Fix}_g(\Y)$ is not a singleton, \cite[Proposition 2.1.6(c)]{Rib17} asserts that every vertex $v\in V(\mathrm{Fix}_g(\Y))$ is adjoined by at least one edge $e\in E(\mathrm{Fix}_g(\Y))$. 
\end{proof}

\section{Splitting along multicurves}\label{sec4}
\iffalse
\begin{definition}
Let $M$ be a compact smooth manifold, and let $W\subseteq M$ be a properly embedded codimension-1 and co-orientable submanifold. We denote the {\em cut} of $M$ along $W$ by $M\cut W$. %Namely, equipping $M$ with an arbitrary Riemannian metric, 
Strictly speaking, if one equips $M$ with a Riemannian metric, then $M\cut W$ is the metric completion of the Riemannian manifold $M-W$. 
\end{definition}

In particular, $M\cut W$ is meant to be compact. Despite that, we usually abuse
\fi

Let $M$ be a compact smooth manifold, and let $W\subseteq M$ be a properly embedded codimension-1 two-sided submanifold. We denote the {\em cut} of $M$ along $W$ by $M\cut W$.  Strictly speaking, if one equips $M$ with a Riemannian metric, then $M\cut W$ is the metric completion of the Riemannian manifold $M-W$.  In particular, $M\cut W$ is meant to be compact. Despite that, we recommend the definition of cutting to be understood in an indulgent way, that usually we do not really distinguish $M\cut W$ from $M-W$ just for brevity in our statements.

Now, let $\Sigma= \Sg$ with $g\ge 2$.
\begin{definition}
 A {\em multicurve} $\bfa$ on $\Sigma$ refers to  a finite collection of  disjoint,  unoriented,  pairwise non-homotopic,  essential simple closed curves on $\Sigma$. We allow a multicurve to be empty. 
\end{definition}

%A {\em multicurve} $\bfa$ on $\Sigma= \Sg$ refers to  a finite collection of  disjoint,  unoriented,  pairwise non-homotopic,  essential simple closed curves $a_1,\cdots, a_n$. We allow a multicurve to be empty. 

\iffalse
Any multicurve $\bfa$ on $\Sigma $ induces a {\em splitting} of $\Gs$ through cutting $\Sigma$ along $\bfa$, and we denote this graph of group structure as $(G({\bfa}), X({\bfa}))$. To be specific, $X({\bfa})$ is the dual graph of $\bfa$ equipped with an arbitrary orientation -- every edge in $X(\bfa)$ corresponds to a simple closed curve in $\bfa$, and every vertex $v\in V(X(\bfa))$ corresponds to a connected component of $\Sigma-\bfa$ denoted by $\Sigma_v$. The vertex group $G(\bfa)_v$ is the fundamental group of $\Sigma_v$, and the edge groups $G({\bfa})_e$ are infinite cyclic groups that are mapped to the peripheral subgroups of the vertex groups. 
%the vertex groups $G({\bfa})_v$ are the fundamental groups of the connected components of $\Sg-\bfa$, and  the edge groups $G({\bfa})_e$ are infinite cyclic groups that are mapped by $\varphi_{e,\pm}$ to the peripheral subgroups of the vertex groups. 
%the edge groups $G^{\bfa}_e$ are infinite cyclic, and the vertex groups $G^{\bfa}_v$ are the fundamental groups of the connected components of $\Sg-\bfa$. 
%Indeed, the vertex groups $G_{\bfa}(v)$ are non-abelian free groups when $\bfa$ is non-empty.  
\com{As we have assumed $g\ge 2$,} the vertex groups are non-abelian free groups when $\bfa$ is non-empty.  
When $\bfa$ is empty, $X(\bfa)$ consists of a unique vertex with the vertex group being $\Gs$. 
\fi

\begin{figure}[ht!]
%\centering
\subfigure[{A multicurve $\bfa$ (red) on $\Sigma$}]{
\includegraphics[width=6cm]{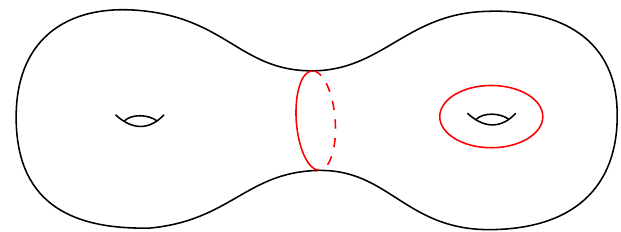}
}
\hspace{5mm}
\subfigure[{The graph of groups $(G(\bfa),X(\bfa))$}]{
\includegraphics[width=6cm]{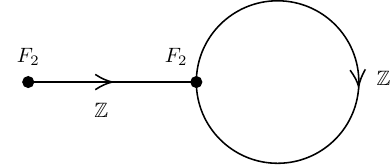}
}
\caption{}
\label{fig: multicurve}
\end{figure}

Cutting $\Sigma$ along $\bfa$ yields a graph-of-space decomposition of $\Sigma$. Following the geometric description in \autoref{subsec3.1}, this yields a splitting of $\pi_1\Sigma$, which we denote by $(G({\bfa}), X({\bfa}))$. To be specific, $X({\bfa})$ is the dual graph of $\bfa$ equipped with an arbitrary orientation -- every edge in $X(\bfa)$ corresponds to a simple closed curve in $\bfa$, and every vertex $v\in V(X(\bfa))$ corresponds to a connected component of $\Sigma \cut \bfa$ denoted by $\Sigma_v$. The vertex group $G(\bfa)_v$ is the fundamental group of $\Sigma_v$, and the edge groups $G({\bfa})_e$ are infinite cyclic groups that are mapped to the peripheral subgroups of the vertex groups. As we have assumed $g\ge 2$, the vertex groups are non-abelian free groups when $\bfa$ is non-empty.  
When $\bfa$ is empty, $X(\bfa)$ consists of a unique vertex with the vertex group being $\Gs$. 
\autoref{fig: multicurve} shows a simple example.

\begin{lemma}
The graph of groups $(G(\bfa),X(\bfa))$ is adequate. 
\end{lemma}
\begin{proof}
This is because $\pi_1(G(\bfa),X(\bfa))\cong \Gs$ is LERF \cite{Sco78}, and the vertex groups and edge groups are finitely generated. 
\end{proof}

Therefore, \autoref{THM: Efficient completion} implies  that $(\widehat{G(\bfa)},X(\bfa))$ is injective, and $$\Pi_1 (\widehat{G(\bfa)},X(\bfa)) \cong \widehat{\pi_1(G(\bfa),X(\bfa))} \cong \widehat{\Gs}.$$
We denote by $\Y(\bfa)$ the profinite Bass--Serre tree associated to  $(\widehat{G(\bfa)},X(\bfa))$, 
%and $\widehat{\Gs}$ acts on $\Y(\bfa)$.  
on which $\widehat{\Gs}$ acts. 

This section focuses, in the profinite case, on recovering the splitting of $\widehat{\Gg}$ along a multicurve from the edge groups alone.

\begin{definition}
%Let $\bfa'=a_1'\cups a_m'$ and $\bfa =a_1 \cups a_n $ be two multicurves on $\Sigma$, and 
Given two multicurves $\bfa'=a_1'\cups a_m'$ and $\bfa =a_1 \cups a_n $  on $\Sigma$,  
let $\alpha_1',\cdots, \alpha_m',\alpha_1 ,\cdots, \alpha_n \in \Gs $ be, respectively, conjugacy representatives for the free homotopy classes of  $a_1',\cdots, a_m' , a_1 ,\cdots, a_n $ equipped with arbitrary orientations. We say that an isomorphism $\phi: \widehat{\Gs} \to \widehat{\Gs}$ {\em weakly matches} $\bfa'$ to $\bfa $ if  there exists a bijection $\varsigma:\{1,\cdots,m \} \to \{1,\cdots, n\}$ such that for every $1\le i \le m$, $\phi(\overline{\langle \alpha_i'\rangle})$ is a conjugate of $\overline{\langle \alpha_{\varsigma(i)} \rangle}$ in $\widehat{\Gs}$. 
\end{definition}

The main result introduced here is  a slightly generalized version of \cite[Theorem 9.2]{Xu26}, which was also noted in \cite[Remark 9.16]{Xu26}. 

\begin{proposition}\label{thm: splitting}
%Assume $g\ge 2$. 
%Suppose $\bfa'$ and $\bfa$ are two multicurves on $\Sigma=\Sg$, and 
Let $\bfa'$ and $\bfa$ be two multicurves on $\Sigma=\Sg$ ($g\ge 2$). Suppose 
$\phi: \widehat{\Gs}\to \widehat{\Gs}$ is an isomorphism that weakly matches $\bfa'$ to $\bfa$. Then, there exists a $\phi$-equivariant isomorphism of unoriented combinatorial graphs $\psi: \Y(\bfa')\to \Y(\bfa)$. 
\end{proposition}

\autoref{thm: splitting} mainly follows from the same proof of \cite[Lemma 9.13]{Xu26}, where each of $\bfa$ and $\bfa'$ is assumed to be a single non-separating simple closed curve. We will thus only emphasize the differences here. The major  distinction lies in \cite[Lemma 9.8]{Xu26}, which in order to be applied to the case of multicurves, requires the full version of the following proposition due to Wilton and Zalesskii. 

We say that a  finite collection of subgroups $ H_1,\cdots, H_n $ in a (discrete or profinite) group $G$ form  a {\em malnormal family} if for $g\in G$, $H_i\cap gH_jg^{-1}=\{1\}$ unless $i=j$ and $g\in H_i$.

\begin{proposition}[{\cite[Theorem 3.3]{WZ17}}]\label{prop: malnormal}
Suppose $G$ is a word-hyperbolic group and is the fundamental group of a compact virtually  special cube complex. Let $ H_1,\cdots, H_n $ be a malnormal family of quasiconvex subgroups in $G$. Then, their closures  $ \overline{H_1},\cdots, \overline{H_n} $ form  a malnormal family in the profinite completion $\widehat{G}$. 
\end{proposition}

The action of a profinite group $\G$ on a profinite tree $\Y$ is {\em $1$-acylindrical} if whenever a non-trivial element $g\in \G$ fixes two distinct vertices $u,v\in V(\Y)$, $u$ and $v$ are joined by an edge in $\Y$.  

\begin{corollary}\label{cor: acylindrical}
The actions of $\widehat{\Gs}$ on $\Y(\bfa')$ and $\Y(\bfa)$ are $1$-acylindrical. 
\end{corollary}
\begin{proof}
%This is a direct consequence of the malnormalty of the edge groups. 
%For simplicity, we only prove the $1$-acylindricity of the action on $\Y(\bfa)$. 
For brevity, we only focus on $\Y(\bfa)$. 
Since $a_1,\cdots, a_n$ are non-homotopic essential simple closed curves, the cyclic subgroups $ \langle \alpha_1\rangle ,\cdots , \langle \alpha_n \rangle  $ form a malnormal family of quasiconvex subgroups in $\Gs$. Note that $\Sigma$ is homeomorphic to a compact virtually  special cube complex. Hence,  \autoref{prop: malnormal} implies that $ \overline{\langle \alpha_1\rangle }, \cdots,  \overline{\langle \alpha_n\rangle }   $ form a malnormal family in $\widehat{\Gs}$. 
These are conjugacy representatives of the edge groups in $(\widehat{G(\bfa)},X(\bfa))$, whose conjugates are exactly the edge stabilizers of $\widehat{\Gs}$ acting on $\Y(\bfa)$. In particular, the malnormalty implies that any non-trivial element in $\widehat{\Gs}$ cannot fix two distinct edges in $\Y(\bfa)$. 
Therefore, according to  \autoref{lem: fix edge}, if a non-trivial element of  $\widehat{\Gs}$ fixes two distinct vertices in $\Y(\bfa)$, then they must be the two endpoints of a single edge. 
\end{proof}

We sketch a  proof for  \autoref{thm: splitting} here, mainly following the proof in \cite[Section 9]{Xu26}, to which  the readers might refer  for more details. 
\begin{proof}[Proof of \autoref{thm: splitting}]
\iffalse
\com{
The proof follows from the same procedure as that of \cite{Xu26}. We sketch the key steps here, and refer the readers  to \cite[Section 9]{Xu26} for more details. 
}

The main argument is to show that for every vertex  group $\widehat{G(\bfa')_v} $ in the graph of groups  $(\widehat{G(\bfa')},X(\bfa'))$, the  subgroup $\phi(\widehat{G(\bfa')_v})\le \widehat{\Gs}$ fixes a vertex in $\Y(\bfa)$.  
Equivalently, we consider the $\phi$-twisted action of $\widehat{G(\bfa')_v}$ on $\Y(\bfa)$, i.e.\  every element $g\in \widehat{G(\bfa')_v}$ acts by the left multiplication of $\phi(g)$, and prove that this action has a globally fixed vertex. 

\iffalse 
Suppose by contrary that it does not. Then, 
% Suppose by contrary that $\phi(\widehat{G(\bfa')_v})$ does fix any vertex. 
\cite[Proposition 8.16]{Xu26} implies the existence of an open normal subgroup $U\le \widehat{G(\bfa')_v}$ that is not topologically generated by vertex stabilizers of the $\phi$-twisted action. According to \com{cite}, $U$ is the closure of a finite-index normal subgroup of $G(\bfa')_v$, which corresponds  to a finite regular cover $\Sigma_v^\sharp$ of $\Sigma_v$. 
\fi
\com{TBC...} %我真的不知道写到什么程度比较好……
\fi
Let us consider the $\phi$-twisted action of $\widehat{\Gs}$ on $\Y(\bfa)$, i.e.\    every element $g \in \widehat{\Gs}$ acts on $\Y(\bfa)$ by the left multiplication of $\phi(g)$.  
For every vertex $w\in V( X(\bfa'))$, we prove that the $\phi$-twisted action by the vertex subgroup $\widehat{G(\bfa')_w}$ on $\Y(\bfa)$ has a unique globally fixed vertex.  Assuming the existence of a fixed vertex, the uniqueness follows from the fact  that  all  edge stabilizers of the $\phi$-twisted action are  abelian, while $\widehat{G(\bfa')_w}$ is non-abelian. Thus, it suffices to prove the existence. 

Suppose by contrary that the $\phi$-twisted action of $\widehat{G(\bfa')_w}$ does not fix any vertex in $\Y(\bfa)$. Then,     \cite[Lemma 1.3]{WZ19} %\cite[Proposition 8.16]{Xu26}
 implies that a certain open normal subgroup of $\widehat{G(\bfa')_w}$ is not topologically generated by vertex stabilizers of the $\phi$-twisted action. According to \autoref{lattice}, this open normal subgroup can be identified as the profinite completion of the fundamental group of a finite cover $\Sigma_w^\ast$ of the surface $\Sigma_w \subseteq \Sigma \cut \bfa' $ corresponding to the vertex $w$.  Let $N$ be the normal subgroup in $\pi_1\Sigma_w^\ast$ generated by its peripheral elements. Then, the closure $\overline{N} \subseteq \widehat{\pi_1\Sigma_w^\ast}$ is topologically  generated by edge stabilizers (hence, vertex stabilizers) of the $\phi$-twisted action, since $\phi$ sends each peripheral element in $\pi_1\Sigma_w^\ast$ into a conjugate of   one of the  subgroups $\overline{\langle \alpha_i\rangle }$ in $\widehat{\pi_1\Sigma}$. Consequently, the quotient of $\Y(\bfa)$ by the $\phi$-twisted action of $\overline{N}$ is a profinite tree, according to  \cite[Proposition 2.5]{ZM89}. We denote this quotient tree by $\mathbf{T}$, on which the quotient group $\widehat{\pi_1\Sigma_w^\ast}/ \overline{N}$ acts. % On the other hand, it follows from the same proof of \cite[Lemma 9.8 and 9.9]{Xu26} that all edge stabilizers of the $\phi$-twisted action by $\widehat{\pi_1\Sigma_v^\ast}$  on $\Y(\bfa)$ belong to $\overline{N}$. Thus, the action by  $\widehat{\pi_1\Sigma_v^\ast}/ \overline{N}$ by $\mathbf{T}$ has trivial edge stabilizers. %Note that $\widehat{\pi_1\Sigma_v^\ast}/ \overline{N} \cong \widehat{\pi_1\Sigma_v^\ast /N} $ 
By \autoref{prop: right exact}, $\widehat{\pi_1\Sigma_w^\ast}/ \overline{N} $ is isomorphic to $\widehat{\pi_1\Sigma_w^\ast /N} $, which is the profinite completion of the fundamental group of the closed orientable surface constructed by filling up the boundary components of $\Sigma_w^\ast $. 
%from $\Sigma_v^\ast $ through  capping off its boundary components by disks.  
\iffalse

On the other hand, it follows from a similar proof as that of \cite[Lemma 9.9 and 9.10]{Xu26} that every edge stabilizer  of the $\phi$-twisted action by $\widehat{\pi_1\Sigma_w^\ast}$  on $\Y(\bfa)$ is contained  in $\overline{N}$, which essentially relies on the $1$-acylindricity of the action by $\widehat{\pi_1\Sigma}$ on $\Y(\bfa')$ (\autoref{cor: acylindrical}).  In fact, the assumption that $\phi$ weakly matches $\bfa'$ to $\bfa$ implies that 
the action of  $\widehat{\pi_1\Sigma}$ on $\Y(\bfa')$ and the $\phi$-twisted action of  $\widehat{\pi_1\Sigma}$ on $\Y(\bfa)$  have precisely the same edge stabilizers. As a result, an edge stabilizer  of the $\phi$-twisted action by $\widehat{\pi_1\Sigma_w^\ast}$  on $\Y(\bfa)$ 

every edge stabilizer of the $\phi$-twisted action by $\widehat{\pi_1\Sigma}$ on $\Y(\bfa)$ is precisely an edge stabilizer of the $\widehat{\pi_1\Sigma}$ on $\Y(
\fi %\com{Proving carefully, acylindricity is in fact unnecessary in this step}
On the other hand, it follows from a similar proof as that of \cite[Lemma 9.9 and 9.10]{Xu26} that all edge stabilizers  of the $\phi$-twisted action by $\widehat{\pi_1\Sigma_w^\ast}$  on $\Y(\bfa)$ are  contained $\overline{N}$, for the reason that the action of  $\widehat{\pi_1\Sigma}$ on $\Y(\bfa')$ and the $\phi$-twisted action of  $\widehat{\pi_1\Sigma}$ on $\Y(\bfa)$  have precisely the same edge stabilizers. 
Consequently, the action of  $\widehat{\pi_1\Sigma_w^\ast}/ \overline{N}$ on  $\mathbf{T}$ has trivial edge stabilizers. %Note that $\widehat{\pi_1\Sigma_v^\ast}/ \overline{N} \cong \widehat{\pi_1\Sigma_v^\ast /N} $ 
Then according to  \cite[Proposition 8.18]{Xu26},  $\widehat{\pi_1\Sigma_w^\ast}/ \overline{N} $ has a globally fixed vertex in $\mathbf{T}$, which we denote by $x^\star$. Let $x$ be a preimage of $x^\star $ in $\Y(\bfa)$. Then, $\widehat{\pi_1\Sigma_w^\ast}$ is generated by $\overline{N}$ and  the stabilizer of $x$ under the $\phi$-twisted action, which is thus topologically  generated by vertex stabilizers of the $\phi$-twisted action. Therefore, we have reached a contradiction.  

As a consequence, for every vertex $u \in V(\Y(\bfa'))$, the subgroup $\phi(\Stab_{\widehat{\pi_1\Sigma}}(u))$ fixes a unique vertex in $\Y(\bfa)$, since $\Stab_{\widehat{\pi_1\Sigma}}(u)$ is 
%a conjugate of some vertex subgroup in $(\widehat{G(\bfa')}, X(\bfa'))$. 
conjugate in $\widehat{\pi_1\Sigma}$ to some vertex subgroup $\widehat{G(\bfa')_w}$. %Denoting this fixed vertex by $
Assigning this fixed vertex to be $\psi (u)$, 
we obtain a (set-theoretic) map $\psi: V(\Y(\bfa')) \to V(\Y(\bfa))$ 
which is obviously $\phi$-equivariant.  
Via the same proof, for every vertex  $v\in V(\Y(\bfa))$, the subgroup $\phi^{-1}(\Stab_{\widehat{\pi_1\Sigma}}(v))$ fixes a unique vertex in $\Y(\bfa')$. Assigning this fixed vertex to be $\rho(v)$, we also obtain a map $\rho: V(\Y(\bfa))\to V(\Y(\bfa'))$, which is $\phi^{-1}$-equivariant. 

We can show  that $\psi$ and $\rho$ are inverse maps of each other. Indeed, for any  $u \in V(\Y(\bfa))$, the subgroup $\Stab_{\widehat{\pi_1 \Sigma}}(u)$ also fixes the vertex $\rho(\psi (u))\in V(\Y(\bfa'))$, since
$$
\Stab_{\widehat{\pi_1 \Sigma}}(u) = \phi^{-1}(\phi(\Stab_{\widehat{\pi_1 \Sigma}}(u) )) \subseteq \phi^{-1}( \Stab _{\widehat{\pi_1\Sigma}} (\psi (u))) \subseteq \Stab_{\widehat{\pi_1\Sigma}}( \rho(\psi (u))). 
$$
Recall that the subgroup $\Stab_{\widehat{\pi_1 \Sigma}}(u)$ fixes a unique vertex in $\Y(\bfa')$,  since the edge stabilizers of $\widehat{\pi_1\Sigma}$ acting on $\Y(\bfa')$ are abelian while $\Stab_{\widehat{\pi_1\Sigma}}(u)$ is non-abelian. Therefore,  $\rho(\psi(u))=u$. By symmetry, we can also show that $\psi(\rho(v))=v$ for every $v\in V(\Y(\bfa))$.  In other words, we have proven  that  $\psi$ is   a $\phi$-equivariant bijection. In particular, $$\phi(\Stab_{\widehat{\pi_1\Sigma}}(u)) = \Stab_{\widehat{\pi_1\Sigma}}(\psi(u))$$ for every $u\in V(\Y(\bfa'))$. 

To see that $\psi$ extends to a $\phi$-equivariant  isomorphism of  unoriented graphs, it suffices to prove that $\psi$ sends neighbouring vertices to neighbouring vertices, since the graphs $\Y(\bfa')$ and $\Y(\bfa)$ do not contain loops or multiple edges. % In fact, the $1$-acylindricity   (\autoref{cor: acylindrical}) together with the non-trivialty of the edge stabilizers of the $
Recall that the $\widehat{\pi_1\Sigma}$ action on $\Y(\bfa')$ is $1$-acylindrical (\autoref{cor: acylindrical}), and that  every edge stabilizer of this action is non-trivial. Thus, two vertices $u_1,u_2 \in V(\Y(\bfa'))$ are connected by an edge if and only if $\Stab_{\widehat{\pi_1\Sigma}}(u_1) \cap \Stab_{\widehat{\pi_1\Sigma}}(u_2)$ is non-trivial. Similarly, two vertices $v_1,v_2 \in V(\Y(\bfa ))$ are connected by an edge if and only if $\Stab_{\widehat{\pi_1\Sigma}}(v_1) \cap \Stab_{\widehat{\pi_1\Sigma}}(v_2)$ is non-trivial. Note that 
\begin{equation*}\begin{aligned}
%\Stab_{\widehat{\pi_1\Sigma}}(\psi(u_1)) \cap \Stab_{\widehat{\pi_1\Sigma}}(\psi(u_2)) = \phi( \Stab_{\widehat{\pi_1\Sigma}} (u_1)) \cap \phi( \Stab_{\widehat{\pi_1\Sigma}} (u_2)) = \phi (\Stab_{\widehat{\pi_1\Sigma}} (u_1) \cap \Stab_{\widehat{\pi_1\Sigma}} (u_2)).
\Stab_{\widehat{\pi_1\Sigma}} \left ( \psi  ( u_1  )  \right )   \cap \Stab_{\widehat{\pi_1\Sigma}}\left ( \psi  ( u_2 )  \right )   = &  \phi\left (  \Stab_{\widehat{\pi_1\Sigma}}  ( u_1  )  \right )   \cap \phi\left (  \Stab_{\widehat{\pi_1\Sigma}}  ( u_2  )  \right )  \\  = & \phi \left ( \Stab_{\widehat{\pi_1\Sigma}}  ( u_1 )   \cap \Stab_{\widehat{\pi_1\Sigma}}   ( u_2 )  \right ).
\end{aligned}\end{equation*}
Thus, $u_1$ and $u_2$ are connected by an edge if and only if $\psi(u_1)$ and $\psi(u_2)$ are connected by an edge. 
%Extending to the edges in the unique way, we finally obtain a $
%Therefore, $\psi$ can be extended, in the unique way on the edges, to a $\phi$-equivariant  isomorphism $\psi: \Y(\bfa') \to \Y(\bfa)$  of  unoriented graphs. 
\end{proof}

\begin{remark}\label{remark: with boundary}
%This  is the    part of the proof that 
%Here is where the proof 
 \autoref{thm: splitting} is the very part of the proof that 
does not  apply  to free groups.  In fact,   \autoref{thm: splitting}  is invalid for a surface  with punctures, unless one further assume that the isomorphism $\phi$ preserves  the peripheral structure of the surface. 
Counterexamples without this assumption can even be seen in the discrete setting, without profinite completions. 

The specific point in the proof relying on the peripheral-preserving assumption is the claim that $\overline{N}$ is topologically generated by vertex stabilizers of the $\phi$-twisted action.  
One might wonder why we would like to quotient out all the peripheral elements in $\widehat{\pi_1\nss{\Sigma}{w}{\ast}}$. Indeed, 
\cite[Proposition 8.18]{Xu26} applied in the proof relies  on   a dimension argument, that a profinite Poincar\'e duality group  of dimension $2$ (at  every prime $p$) acting on a profinite tree with trivial edge stabilizers has a globally fixed vertex, see \cite[Theorem 1.7]{WZ19}. 

\iffalse
In fact, with the peripheral-preserving assumption 
retained throughout the  proof of this paper 
one can obrr
\fi
The punctured version of \autoref{mainthm}  becomes valid as long as  the peripheral-preserving assumption is  retained throughout the proof. We refer the readers to \autoref{sec: remark added} for further explanations. 
\iffalse
With the peripheral-preserving assumption retained throughout the proof, a version of  \autoref{mainthm} in the punctured case becomes valid, as we elaborate in   \autoref{thm: punctured}. 
\fi
\iffalse
\com{
In fact, with the extra assumption retained throughout the  proof of this paper, what one can really prove is the following analogue of \autoref{mainthm}. \textit{Given a compact orientable surface $\Sigma_{g,n}$ and two elements $\gamma ,\gamma' \in \pi_1\Sigma_{g,n}$, if  $\gamma $ and $\gamma'$  differ by an automorphism of $\widehat{\pi_1\Sigma_{g,n}}$ preserving the peripheral structure of $\Sigma_{g,n}$, then they also  differ by an automorphism of $ {\pi_1\Sigma_{g,n}}$ preserving the peripheral structure.}
}
\fi
\end{remark}

An immediate consequence of  \autoref{thm: splitting} is the following. 

\begin{corollary}\label{cor: topological type}
Suppose an isomorphism $\phi: \widehat{\pi_1\Sigma} \to \widehat{\pi_1\Sigma}$ weakly matches  $\bfa'$ to $\bfa$. Then, the (unoriented) multicurves $\bfa'$ and $\bfa$ belong to the same topological type, i.e.\   there exists a homeomorphism $F:\Sigma \to \Sigma$ sending $\bfa'$ to $\bfa$. 
\end{corollary}
\begin{proof}
Combining \autoref{thm: splitting} with \autoref{prop: induce congruent}, we obtain, up to reorientation, an isomorphism $\psi^\dagger: X(\bfa') \to X(\bfa)$ between the dual graphs, so that the graphs of profinite groups $(\widehat{G(\bfa')} , X(\bfa'))$ and  $(\widehat{G(\bfa )} , X(\bfa ))$ are congruently isomorphic up to this identification.

%we deduce that the dual graphs $X(\bfa')$ and $X(\bfa)$ are  isomorphic up to reorientation, and that the graphs of profinite groups $(\widehat{G(\bfa')} , X(\bfa'))$ and  $(\widehat{G(\bfa )} , X(\bfa ))$ are congruently isomorphic up to an identification between the underlying graphs. 

To show that $\bfa'$ and $\bfa$ belong to the same topological type, it suffices to prove that for every vertex $v'\in V(X(\bfa'))$, the corresponding components $\Sigma_{v'} \subseteq \Sigma \cut \bfa'$ and $\Sigma_{\psi^\dagger(v')} \subseteq \Sigma \cut \bfa$ are homeomorphic. Indeed, the congruent isomorphism asserts that $$\widehat{\pi_1\Sigma_{v'}} \cong \widehat{\pi_1\Sigma_{\psi^\dagger(v')}},$$   which implies that $\Sigma_{v'}$ and $\Sigma_{\psi^\dagger(v')}$ have equal first betti numbers (see e.g.\  \cite[Proposition 3.2]{ReidNote}). In addition,  $\Sigma_{v'}$ and $\Sigma_{\psi^\dagger(v')}$ have the same number of boundary components, which 
is equal to the degree of $v'$ in $X(\bfa')$  and to the degree of $\psi^\dagger (v') $ in $X(\bfa )$. Thus,  $\Sigma_{v'}$ and $\Sigma_{\psi^\dagger(v')}$ are  necessarily homeomorphic, and regluing them according to  the dual graphs yields a homeomorphism of $\Sigma$ sending $\bfa'$ to $\bfa$. 
\end{proof}

\section{The drilling construction}\label{sec: drill}

Throughout this section, let $\Sigma = \Sigma_g$ with $g\ge 2$. 
\subsection{Drilled manifolds and profinite isomorphisms}\label{subsec: construct isomorphism}

%This section focuses on the following  setting. Let $\Sigma=\Sg$ with $g\ge 2$. 
Our construction starts as follows. 
Suppose $c_1,\cdots, c_m$ are simple closed curves on $\Sigma$. We consider a 3-manifold 
$$
 M = \Sigma \times S^1 -\bigcup_{i=1}^{m} \nu \left ( c_i \times \left \{ \medmath{\frac{2i-1}{2m} } \right\} \right ) , 
$$
where $S^1$ is identified with $\R/\Z$, and $\nu$ denotes a (sufficiently small) open tubular neighbourhood in the ambient 3-manifold $\Sigma \times S^1$. 

Similarly, let $c'_1,\cdots, c'_m$ be another collection of simple closed curves on $\Sigma$. We also  have a 3-manifold
$$
M'= \Sigma \times S^1 -\bigcup_{i=1}^{m} \nu \left ( c_i' \times \left \{ \medmath{\frac{2i-1}{2m} } \right\} \right )   .
$$

\iffalse
Suppose $c'_1,\cdots, c'_m$ and $c_1 ,\cdots, c_m $ are simple closed curves on $\Sigma$. Following the spirit of  \autoref{sec5}, we consider two 3-manifolds
$$
M'= \Sigma \times S^1 -\bigcup_{i=1}^{m} \nu \left ( c_i' \times \left \{ \medmath{\frac{2i-1}{2m} } \right\} \right )   
$$
and 
$$
 M = \Sigma \times S^1 -\bigcup_{i=1}^{m} \nu \left ( c_i \times \left \{ \medmath{\frac{2i-1}{2m} } \right\} \right ) . 
$$
\fi

Let $${\mathrm{incl}}_{\cdot}' : \Sigma = \Sigma \times \{0\}  \hookrightarrow M' \quad \text{and} \quad {\mathrm{incl}}_{\cdot}  : \Sigma = \Sigma \times \{0\}  \hookrightarrow M $$ be the inclusion maps, and let
$$
{\mathrm{proj}}_{\cdot}': M' \hookrightarrow \Sigma \times S^1 \to \Sigma \quad \text{and} \quad {\mathrm{proj}}_{\cdot} : M  \hookrightarrow \Sigma \times S^1 \to \Sigma
$$ 
be the projection maps. 
We   fix a basepoint $x \in \Sigma$ outside %a neighbourhood of
 $c_1'\cups  c_m'\cup c_1  \cups c_m $. 
%such that $x \notin c_1'\cups  c_m'\cup c_1  \cups c_m $, 
%and we assign    $\overline{x}'=(x,0) \in M'$ and $\overline{x} = (x,0)\in M $ to be the basepoints of $M'$ and $M$.  
We assign $\overline{x}=(x,0)$ to be the basepoint of the ambient manifold $\Sigma \times S^1$, as well as its submanifolds $M'$ and $M$. 
Then, the above maps induce group homomorphisms
$$
\mathrm{incl}'_\ast: \pi_1(\Sigma, x) \to \pi_1(M',\overline{x} ), \quad \mathrm{incl}_\ast  : \pi_1(\Sigma,x) \to \pi_1(M ,\overline{x}  )  
$$
and  
$$
\mathrm{proj}'_\ast: \pi_1(M',\overline{x} )  \to \pi_1(\Sigma, x), \quad \mathrm{proj} _\ast: \pi_1(M ,\overline{x} )  \to \pi_1(\Sigma, x). 
$$

The main result for this subsection is a generalization of  \cite[Theorem 11.1]{Xu26}, also noted in \cite[Remark 11.10]{Xu26}. Although it also works for separating simple closed curves, we focus on non-separating curves for simplicity.

%Let $\alpha_1,\cdots, \alpha_n \in \Gg$ and $\alpha_1',\cdots, \alpha_n'\in \Gg$ be  conjugacy representatives for their free homotopy classes, assigned with  arbitrary orientations.

\begin{proposition}\label{prop: isomorphism drilling}
Assume that $c_1',\cdots, c_m',c_1 ,\cdots, c_m $ are non-separating. Let $\theta_1',\cdots, \theta_m', \theta_1 ,\cdots, \theta_m \in \pi_1(\Sigma ,x)$ be, respectively, conjugacy representatives for their free homotopy classes, assigned with  arbitrary orientations. Suppose $$\phi : \widehat{\pi_1(\Sigma,x)}\to \widehat{\pi_1(\Sigma,x)}$$ is an isomorphism such that $\phi(\overline{\langle \theta_i' \rangle }) $ is    conjugate to $\overline{\langle \theta_i  \rangle }$  for every $1\le i \le m$. Then, there exists an isomorphism $$\Phi: \widehat{\pi_1(M',\overline{x} )} \to \widehat{\pi_1(M ,\overline{x} )}$$ that fits into the following commutative diagram. 
\begin{equation}\label{diag: congruent drilling construction}
\iffalse
\begin{tikzcd}
{\widehat{\pi_1(\Sigma,x)}} \arrow[d, "\phi"] \arrow[r, "\widehat{\mathrm{incl}_\ast}"] & {\widehat{\pi_1(M,\overline{x})}} \arrow[r, "\widehat{\mathrm{proj}_\ast}"] \arrow[d, "\Phi"] & {\widehat{\pi_1(\Sigma,x)}} \arrow[d, "\phi"] \\
{\widehat{\pi_1(\Sigma,x)}} \arrow[r, "\widehat{\mathrm{incl}_\ast'}"]                  & {\widehat{\pi_1(M',\overline{x}')}} \arrow[r, "\widehat{\mathrm{proj}'_\ast}"]                & {\widehat{\pi_1(\Sigma,x)}}                  
\end{tikzcd}
\fi
\begin{tikzcd}
{\widehat{\pi_1(\Sigma,x)}} \arrow[d, "\phi"] \arrow[r, "\widehat{\mathrm{incl}_\ast'}"] & {\widehat{\pi_1(M',\overline{x} )}} \arrow[r, "\widehat{\mathrm{proj}'_\ast}"] \arrow[d, "\Phi"] & {\widehat{\pi_1(\Sigma,x)}} \arrow[d, "\phi"] \\
{\widehat{\pi_1(\Sigma,x)}} \arrow[r, "\widehat{\mathrm{incl}_\ast}"]                    & {\widehat{\pi_1(M,\overline{x})}} \arrow[r, "\widehat{\mathrm{proj}_\ast}"]                      & {\widehat{\pi_1(\Sigma,x)}}                  
\end{tikzcd}
\end{equation}
\end{proposition}

The proof of \autoref{prop: isomorphism drilling} invokes profinite Bass--Serre theory, particularly the construction of a congruent isomorphism,  introduced in \autoref{sec3}. We start from describing a graph-of-group structure of $\pi_1(M,\overline{x})$.  

\begin{figure}[ht!]
\subfigure[{The decomposition of $M$}]{
\includegraphics[width=6cm]{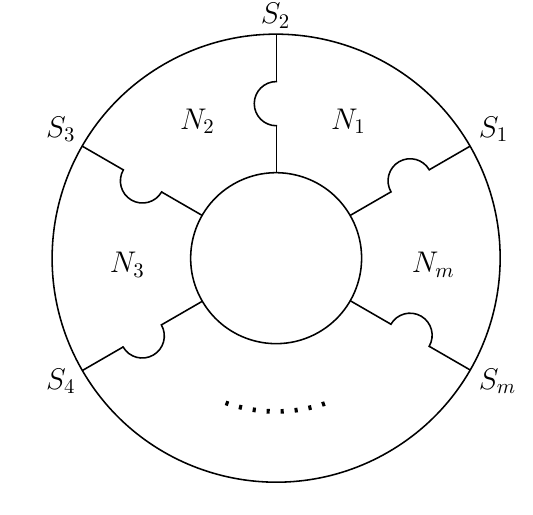}
}
\hspace{5mm}
\subfigure[{The finite oriented graph $X$}]{
\includegraphics[width=6cm]{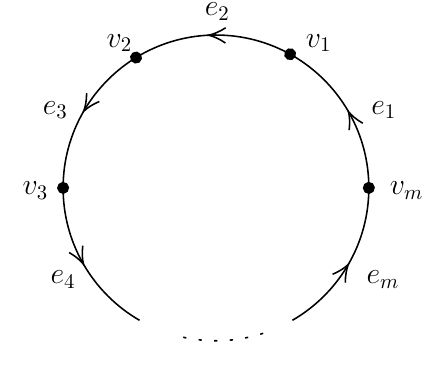}
}
\caption{}
\label{fig: graphX}
\end{figure}

For $1\le i \le m$, let 
$$
S_i = M \cap \left(\Sigma \times \left\{ \medmath{\frac{2i-1}{2m}} \right\}\right ) \cong \Sigma -\nu(c_i)
$$
be a properly embedded subsurface in $M$. 
The cut $M \cut (S_1\cups S_m)$ consists of $m$ connected  components, denoted by $N_1,\cdots, N_m$. Namely, $N_i$ is the compactification of 
$$
M \cap \left( \Sigma \times \left( \medmath{\frac{2i-1}{2m}}, \medmath{\frac{2i+1}{2m}}\right ) \right ) , 
$$
where the parametrization of the $S^1$ factor follows   a mod $\Z$ convention. In fact, each $N_i$ is homeomorphic to $\Sigma \times I$. 
\iffalse

, and let 
$$
N_i = M \cap \left( \Sigma \times \left[ \medmath{\frac{2i-1}{2m}}, \medmath{\frac{2i+1}{2m}}\right ] \right ) 
$$
be a submanifold of $M$, where the parametrization of the $S^1$ factor follows   a mod $\Z$ convention. Indeed, $M$ is obtained from gluing $N_1,\cdots, N_m$ along the surfaces $S_1,\cdots, S_m$, see \com{figure} for a schematic figure. 
\fi
%This can also be described as a graph-of-space structure of $M$ over the finite oriented graph $X$ shown in \com{figure}, where $V(X)=\{v_1,\cdots,v_m\}$, $E(X)=\{e_1,\cdots, e_m\}$, $d_+(e_i)=v_i$, and $d_-(e_i)=v_{i-1}$ with indices mod $m$. 
We thus obtain a graph-of-space structure of $M$ over the finite oriented graph $X$ defined by $V(X)=\{v_1,\cdots,v_m\}$, $E(X)=\{e_1,\cdots, e_m\}$, $d_+(e_i)=v_i$, and $d_-(e_i)=v_{i-1}$ (with indices mod $m$); see \autoref{fig: graphX}. 
%
%Following the geometric description in \autoref{subsec3.1}, t
This yields a splitting $(G,X)$ of $\pi_1(M,\overline{x})$  with vertex groups $\pi_1N_i$ and edge groups $\pi_1S_i$, which we expand as follows.  
For concreteness, let us specify the basepoints. Let $(x, \frac{2i-1}{2m})$   be the basepoint of $S_i$, and let $(x,\frac{i}{m})$ be the basepoint of $N_i$. 
Switching each of these basepoints with the basepoint $\overline{x}$ of the ambient manifold $M$ can be realized 
%Each of these basepoints can be identified to $\overline{x}$ 
through a vertical arc $x\times [0,\ast]$, where the $S^1$ factor of the arc takes value within the interval $[0, \frac{2m-1}{2m}]$. 
We can thus identify the edge  groups
$$
G_{e_i}=\pi_1\left(S_i,\left(x,\medmath{\frac{2i-1}{2m}}\right)\right) $$ and the vertex  groups $$  G_{v_i} = \pi_1\left(N_i,\left(x,\medmath{\frac{i}{m}}\right) \right )
$$
as  subgroups of $\pi_1(M,\overline{x})$. 

\iffalse
We thus have, for $1\le i \le n$, the edge  group
$$
G_{e_i}=\pi_1\left(S_i,\left(x,\medmath{\frac{2i-1}{2m}}\right)\right) $$ and the vertex  group $$  G_{v_i} = \pi_1\left(N_i,\left(x,\medmath{\frac{i}{m}}\right) \right )
$$
 both being subgroups of $\pi_1(M,\overline{x})$. 
\fi

\begin{figure}[ht!]
\centering
\includegraphics[width=9.1cm]{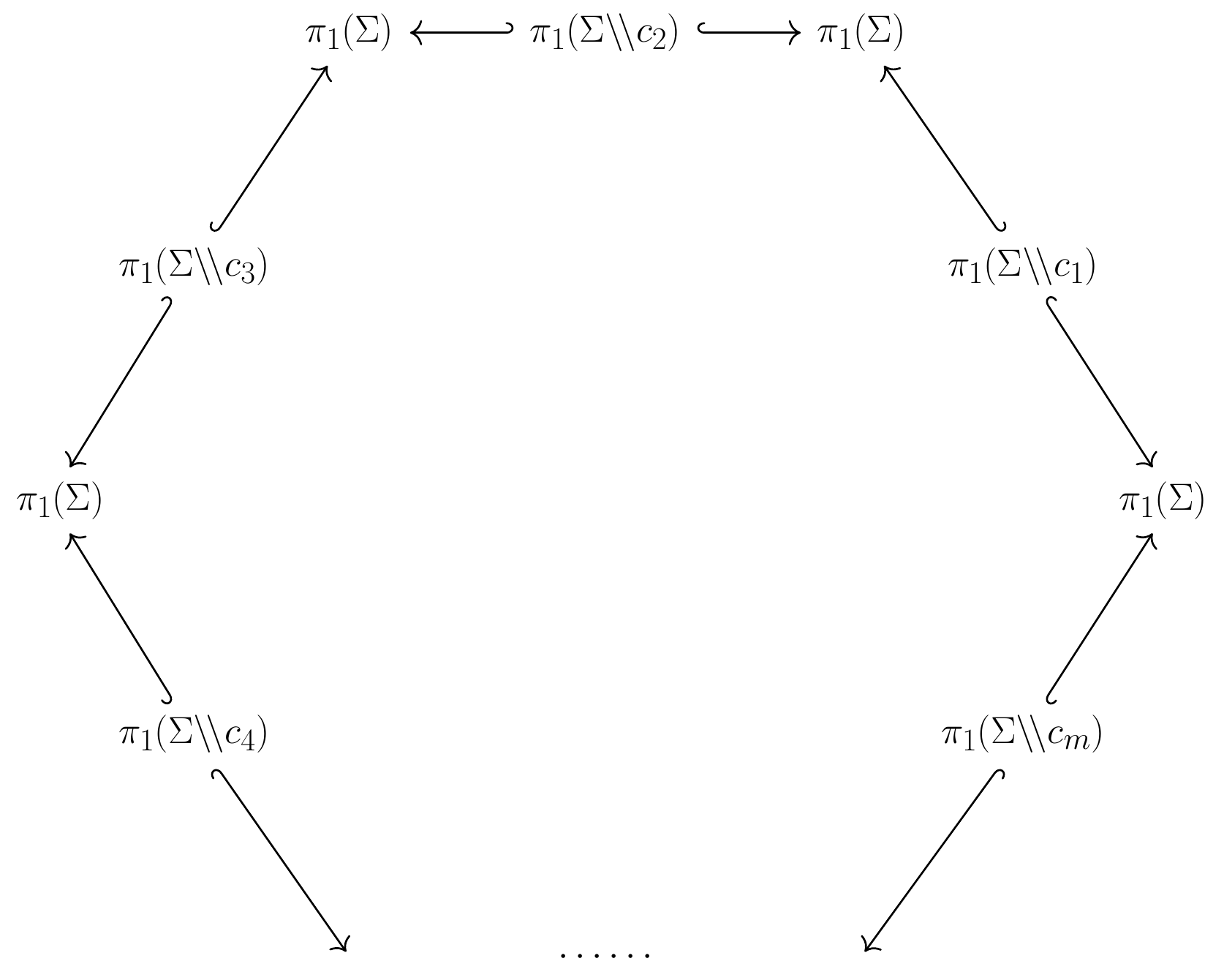}
\caption{The graph of groups $(G,X)$}
\label{fig: GX}
\end{figure}

For convenience, we can identify $G_{e_i}$ with $\pi_1(\Sigma\cut c_i, x)$ in the apparent way. In addition, since $N_i$ is  homeomorphic to $\Sigma \times I$,   we can  identify $G_{v_i}$ with $\pi_1(\Sigma, x)$ through projecting to the $\Sigma$ factor. 
\iffalse

the edge subgroup $G_{e_i}=\pi_1(S_i,(x,\frac{2i-1}{2m})) $ can be identified with $\pi_1(\Sigma - c_i,x)$. The submanifold $N_i$ is  homeomorphic to $\Sigma \times I$, and the vertex group $G_{v_i} = \pi_1(N_i,(x,\frac{i}{m}))$ can be identified with $\pi_1(\Sigma, x)$ via projection to the $\Sigma$ factor.

The fundamental group $\pi_1(S_i,(x,\frac{2i-1}{2m}))$ can be identified with $\pi_1(\Sigma-c_i,x)$. In addition, each $N_i$ is homeomorphic to $\Sigma \times I$, and $\pi_1(N_i,(x,\frac{i}{m}))$ can be identified with $\pi_1(\Sigma, x)$ via projection to the $\Sigma$ factor. 
\fi
In this case, both injective homomorphisms $\varphi_{e_i,+} : G_{e_i} \to G_{v_i}$ and $\varphi_{e_i,-}: G_{e_i} \to G_{v_{i-1}}$ are taken to be   the inclusion maps 
$$
 \pi_1(\Sigma \cut c_i , x) \to \pi_1(\Sigma ,x)
$$
induced by the regluing map   $\Sigma \cut c_i \rightarrow \Sigma$. We illustrate  this convention in  \autoref{fig: GX}. %For brevity, we shall identify $\pi_1(\Sigma-c_i,x)$ as a subgroup of $\pi_1(\Sigma,x)$ henceforth. 

As such, we have completely described the graph of group $(G,X)$. We take $$T=\{v_m,e_1,v_1,e_2,\cdots,e_{m-1},v_{m-1}\}=X-\{e_m\}$$ to be a maximal subtree of $X$. Then, our identification of basepoints yields an isomorphism 
$$
\pi_1(G,X,T) \cong \pi_1(M,\overline{x}). 
$$
Indeed, the additional generator $t_{e_m}$ represents the based loop $x\times [0,1]$ in $M$, oriented from $0$ to $1$.

\begin{lemma}
The graph of group $(G,X)$ is adequate. 
\end{lemma}
\begin{proof}
First of all, $\pi_1(G,X) \cong \pi_1M$ is residually finite according to \cite{Hem16}. Indeed, all finitely generated 3-manifold groups are residually finite.  For each vertex $v_i\in V(X)$, the vertex subgroup $G_{v_i}=\pi_1N_i$ is a retract of $\pi_1(G,X) = \pi_1M$  via the map  
$$
\begin{tikzcd}
M \arrow[r,"\mathrm{proj}_{\cdot}"] & \Sigma = \Sigma\times \left\{ \frac{i}{m} \right \} \arrow[r, hook,"\sim"] & N_i.
\end{tikzcd}
$$
 Thus, the profinite topology on $\pi_1(G,X)$ induces the full profinite topology on $G_{v_i}$. In addition, for each edge $e_i\in E(X)$, the profinite topology of $G_{v_{i-1}}$ induces the full profinite topology on $G_{e_i}$ through the injective homomorphism $\varphi_{e_i,-}$, since $G_{v_{i-1}}\cong \pi_1\Sigma$ is LERF \cite{Sco78}  and $G_{e_i}$ is finitely generated. Consequently, the profinite topology of $\pi_1(G,X)$ also induces the full profinite topology on $G_{e_i}$. 
\end{proof}

Consequently, \autoref{THM: Efficient completion} implies that $(\widehat{G},X)$ is injective, and $$\Pi_1(\widehat{G},X,T)\cong \widehat{\pi_1(M,\overline{x})}.$$ Similarly, $\pi_1(M',\overline{x} )$ admits a graph-of-group structure $(G',X)$ over the same graph $X$. For each $1\le i \le m$, the vertex group $G'_{v_i}$ is identified with $\pi_1(\Sigma,x)$, the edge group $G'_{e_i}$ is identified with $\pi_1(\Sigma \cut c_i' ,x)$, and the injective homomorphisms $\varphi'_{e_i,+}$ and $\varphi'_{e_i,-}$ are induced by the regluing map $\Sigma \cut c_i' \rightarrow \Sigma$.  It follows that $$\pi_1(G',X,T)\cong \pi_1(M',\overline{x} )\quad \text{and} \quad \Pi_1(\widehat{G'}, X ,T) \cong \widehat{\pi_1(M',\overline{x} )}.$$

Before the proof of \autoref{prop: isomorphism drilling}, we separately emphasize one more lemma. Recall that $\pi_1(\Sigma\cut c_i',x)$ and $\pi_1(\Sigma \cut c_i,x)$ can be identified as subgroups of $\pi_1(\Sigma,x)$ via the regluing maps, and that their closures $\overline{\pi_1(\Sigma \cut c_i',x)}$ and $\overline{\pi_1(\Sigma \cut c_i,x)}$ in $\widehat{\pi_1(\Sigma,x)}$ are exactly their profinite completions.  
\begin{lemma}\label{lem: mid conjugate}
Following the assumption of \autoref{prop: isomorphism drilling}, for each $1\le i \le m$, $\phi ( \overline{ \pi_1(\Sigma \cut  c_i ',x)})$ is a conjugate of $\overline{\pi_1(\Sigma  \cut c_i,x)}$ in $\widehat{\pi_1(\Sigma,x)}$. 
\end{lemma}
\begin{proof}
Let $(G(c_i'),X(c_i'))$ and $(G(c_i),X(c_i))$ be the splittings of $\pi_1(\Sigma,x)$ obtained from cutting $\Sigma$ along $c_i'$ and $c_i$, as described in \autoref{sec4}. Indeed, their underlying graphs $X(c_i')$ and  $X(c_i)$ are isomorphic, each  consisting of one vertex and one edge; and their vertex subgroups can be taken as $\pi_1(\Sigma \cut c_i',x)$ and $\pi_1(\Sigma \cut c_i ,x)$ respectively.  
\iffalse
Denote by $\Y(c_i')$ and $\Y(c_i)$ the profinite Bass--Serre trees associated to $(\widehat{G(c_i')}, X(c_i'))$ and $(\widehat{G(c_i)}, X(c_i))$, on which $\widehat{\pi_1(\Sigma,x)}$ acts. According to \autoref{thm: splitting}, there is a $\phi$-equivariant isomorphism $\Psi: \Y(c_i')\to \Y(c_i)$ as unoriented combinatorial graphs. Consequently, $\phi$ sends the vertex subgroup $\overline{ \pi_1(\Sigma \cut c_i ',x)}$, which is the stabilizer of a corresponding vertex $v$ in $\Y(c_i')$, to the stabilizer of $\Psi(v)$ in $\Y(c_i)$. Note that $X(c_i)$ has only one vertex, so the stabilizer of $\Psi(v)$ is indeed a conjugate of the unique vertex subgroup $\overline{\pi_1(\Sigma \cut c_i,x)}$. 
\fi
According to \autoref{thm: splitting}, there is a $\phi$-equivariant isomorphism between the unoriented profinite Bass--Serre trees associated to $(\widehat{G(c_i')}, X(c_i'))$ and $(\widehat{G(c_i)}, X(c_i))$. Thus, \autoref{prop: induce congruent}~\ref{induce-congruent-3} implies that $\phi$ sends the unique vertex subgroup in  $(\widehat{G(c_i')}, X(c_i'))$, which is $\overline{ \pi_1(\Sigma \cut c_i ',x)}$, to a conjugate of the unique vertex subgroup in $(\widehat{G(c_i)}, X(c_i))$, which is $\overline{\pi_1(\Sigma \cut c_i,x)}$. 
\end{proof}

We now present the proof of \autoref{prop: isomorphism drilling}.

\begin{proof}[Proof of \autoref{prop: isomorphism drilling}] 
For each $1\le i \le m$, \autoref{lem: mid conjugate} implies the existence of an element $h_i \in \widehat{\pi_1(\Sigma,x)}$ such that $\phi(\overline{\pi_1(\Sigma \cut c_i',x)})= \Inn_{h_i}(\overline { \pi_1(\Sigma \cut c_i, x)})$. We can construct a congruent isomorphism $(f_\bullet, h_\bullet)$ from $(\widehat{G'},X)$ to $(\widehat{G},X)$ by setting: 
\begin{enumerate}[label=(\roman*), widest=iii] 
\item for every vertex $v_i\in V(X)$, $$f_{v_i}=\phi:   \widehat{\pi_1(\Sigma,x)} \to  \widehat{\pi_1(\Sigma,x)};  $$
\item for every edge $e_i \in E(X)$, $$f_{e_i}= \Inn_{h_i}^{-1} \circ \phi : \widehat{ \pi _1(\Sigma\cut c_i',x)} \to \widehat{\pi_1(\Sigma \cut c_i ,x )};$$
\item for every $1\le i \le m$ and $\sigma \in \{ +, -\}$, $$h_{e_i,\sigma} = h_i \in \widehat{\pi_1(\Sigma ,x)}.$$  
\end{enumerate}
Indeed, the commutative diagram (\ref{diag: def conghom}) follows directly from our construction. 

%We fix the maximal subtree $T\subseteq X$, and fix $v_m \in V(X)$ to be its basepoint. 
Throughout this proof, the maximal subtree of $X$ is always chosen to be $T$, and we fix $v_m \in V(X)$ to be its basepoint.  
From \autoref{prop: congruent homomorphism induce homomorphism} (and \autoref{cor: congruent isomorphism induce isomorphism}), we obtain an isomorphism 
$$
\begin{tikzcd}[column sep=large]
\Phi : \widehat{\pi_1(M',\overline{x} )}\cong  \Pi_1(\widehat{G'},X,T) \arrow[r," \Phi_{(f_\bullet, h_\bullet)}"] & \Pi_1(\widehat{G},X,T) \cong \widehat{\pi_1(M ,\overline{x})}. 
\end{tikzcd}
$$

Now, let us verify that this isomorphism $\Phi$ satisfies the commutative diagram (\ref{diag: congruent drilling construction}). Its left block follows directly from the construction of $\Phi_{(f_\bullet,h_\bullet)}$. Indeed, %$\widehat{\mathrm{incl}'_\ast}: \widehat{ \pi_1(\Sigma ,x )} \to \widehat$ 
the homomorphisms $\widehat{\mathrm{incl}'_\ast}$ and $\widehat{\mathrm{incl}_\ast}$ can be identified with the inclusion maps $$\widehat{G_{v_m}'}\longhookrightarrow    \Pi_1(\widehat{G'},X,T) \quad \text{and} \quad \widehat{G_{v_m}} \longhookrightarrow   \Pi_1(\widehat{G},X,T).$$  Since $v_m$ is taken as the basepoint of $X$, the construction in \autoref{prop: congruent homomorphism induce homomorphism} asserts that $$\Phi_{(f_\bullet,h_\bullet)}\left (\widehat{G'_{v_m}}\right)= \widehat{G_{v_m}} \quad \text{and} \quad \left. \Phi_{(f_\bullet,h_\bullet)}\right |_{\widehat{G'_{v_m}}} = f_{v_m} = \phi,$$ 
which is precisely the left  block of (\ref{diag: congruent drilling construction}). 

Regarding the right block of (\ref{diag: congruent drilling construction}), we consider
a similar splitting of the manifold $\Sigma \times S^1$ via cutting along the subsurface $$\Sigma \times \left\{ \medmath{\frac{1}{2m}},\medmath{\frac{3}{2m}},\cdots, \medmath{\frac{2m-1}{2m}}\right\}.$$ 
% another graph of profinite groups $(\mathcal{H},X)$ over the same finite oriented graph $X$. 
%Indeed, cutting $\Sigma \times S^1$ along the subsurface $\Sigma \times \{\frac{2i-1}{2m}\mid i=1, \cdots, m \}$ also yields a graph of groups $(H,X)$ with $H_{v_i}=H_{e_i}=\pi_1(\Sigma,x)$ and $\varphi_{e_i,\pm}  $ being the identity maps. The fundamental group $\pi_1(H,X,T)$ can be identified with $\pi_1(\Sigma \times S^1, \overline{x})$, 
Let $(H,X)$ be a graph of groups over the same graph $X$  with  $H_{v_i}=H_{e_i}=\pi_1(\Sigma,x)$ and $\varphi_{e_i,\pm}  $ being the identity maps. Similar to the construction of $M$ and $M'$, $\pi_1(H,X,T)\cong \pi_1(\Sigma,x)\times \Z$ can be identified with $\pi_1(\Sigma \times S^1,\overline{x})$. Note that $(H,X)$ is obviously adequate, so we have an identification 
$$
 \Pi_1(\widehat{H},X,T) \cong \widehat{\pi_1(\Sigma,x)} \times \widehat{\Z} \cong \widehat {\pi_1(\Sigma \times S^1,\overline{x}) }.
$$

\iffalse
Consider a congruent homomorphism $(\iota_\bullet, 1_\bullet)$ from $(\widehat{G},X)$ to $(\widehat{H},X)$,  
\iffalse
defined by: 
\begin{enumerate}[label=(\roman*),widest=iii]
\item for every vertex $v_i \in V(X)$, $\iota_{v_i}: \widehat{\pi_1(\Sigma,x)} \to \widehat{\pi_1(\Sigma,x)}$ is the identity map; 
\item for every edge $e_i \in E(X)$, $\iota_{e_i}: \widehat{ \pi _1 (\Sigma-c_i ,x)} \to \widehat{\pi_1(\Sigma,x)}$ is the inclusion map; 
\item every conjugator  $1_{e_i,\pm}$ is the identity element in $\widehat{\pi_1(\Sigma,x)}$. 
\end{enumerate}
\fi
in which $\iota_{v_i}: \widehat{\pi_1(\Sigma,x)} \to \widehat{\pi_1(\Sigma,x)}$ is the identity map for every vertex $v_i \in V(X)$, $\iota_{e_i}: \widehat{ \pi _1 (\Sigma-c_i ,x)} \to \widehat{\pi_1(\Sigma,x)}$ is the inclusion map for every edge $e_i\in E(X)$, 
\fi
We   construct three congruent homomorphisms related to $(\widehat{H},X)$. First, 
consider a congruent homomorphism $(\iota_\bullet, 1_\bullet)$ from $(\widehat{G},X)$ to $(\widehat{H},X)$ 
defined by: 
\begin{enumerate}[label=(\roman*),widest=iii]
\item for every vertex $v_i \in V(X)$, $$\iota_{v_i}: \widehat{\pi_1(\Sigma,x)} \to \widehat{\pi_1(\Sigma,x)}$$ is the identity map; 
\item for every edge $e_i \in E(X)$, $$\iota_{e_i}: \widehat{ \pi _1 (\Sigma \cut c_i ,x)} \to \widehat{\pi_1(\Sigma,x)}$$ is the inclusion map; 
\item every conjugator  %$1_{e_i,\pm}$ is the identity element in $\widehat{\pi_1(\Sigma,x)}$. 
$$1_{e_i,\pm}\in \widehat{\pi_1(\Sigma,x)}$$ is the identity element. 
\end{enumerate}
This also induces a homomorphism $$\Phi_{(\iota_\bullet,1_\bullet)}:  \widehat{\pi_1(M,\overline{x})} \cong \Pi_1(\widehat{G},X,T) \tto \Pi_1(\widehat{H},X,T) \cong \widehat{\pi_1(\Sigma \times S^1,\overline{x})}$$
by  \autoref{prop: congruent homomorphism induce homomorphism}. %, where the maximal subtree and the basepoint are still taken to be $T$ and $v_m$. 
Indeed, $\Phi_{(\iota_\bullet,1_\bullet)}$ is exactly the profinite completion of the group homomorphism induced by the   inclusion map $M\hookrightarrow \Sigma \times S^1$. To see this, note that within our construction, all the elements $g_w$ appearing in (\ref{equ:gw}) %project to the identity element in $\Pi_1(\widehat{H},X,T)$ within this construction. 
are identity elements. %Thus, the restriction of $\Phi_{(\iota_\bullet,1_\bullet)}$ %on  each $\widehat{G_{v_i}}$ is the isomor
Thus, $\Phi_{(\iota_\bullet,1_\bullet)}$ sends each $\widehat{G_{v_i}}$ to  $\widehat{H_{v_i}}$, on which the restriction can be seen as the profinite completion of the identification map $ {\pi_1(N_i, (x,\frac{i}{m}))} \to  {\pi_1(\Sigma,x)}$. Meanwhile,  $\Phi_{(\iota_\bullet,1_\bullet)}$ also sends the extra generator $t_{e_m} \in \Pi_1(\widehat{G},X,T)$ representing the based loop $x\times [0,1]$ in $M$ to the corresponding extra generator in $\Pi_1(\widehat{H},X,T) $ representing the same loop $x\times [0,1]$ in  $\Sigma \times S^1$. 

%matches up the extra generators $t_{e_m}$ representing the based loop $x\times [0,1]$. 

Similarly, let $(\iota_\bullet',1_\bullet)$ be a congruent homomorphism from $(\widehat{G'},X)$ to $(\widehat{H},X)$, in which $\iota_{v_i}'$ is  the identity map, $\iota_{e_i}'$ is the inclusion map, and $1_{e_i,\pm}$ is the identity element. The homomorphism 
$$
\Phi_{(\iota_\bullet',1_\bullet)}:  \widehat{\pi_1(M',\overline{x})} \cong \Pi_1(\widehat{G'},X,T) \tto \Pi_1(\widehat{H},X,T) \cong \widehat{\pi_1(\Sigma \times S^1,\overline{x})}
$$
is also the profinite completion of the group homomorphism induced by $M' \hookrightarrow \Sigma \times S^1$.  

Finally, consider a congruent isomorphism $(\psi_\bullet, h_\bullet)$ from $(\widehat{H},X)$ to itself %, where   $\mathrm{id}_x $ is the identity map on $\widehat{H_x}$ for every $x\in X$,  and   $h_{e_i,\sigma} =h_i \in \widehat{\pi_1(\Sigma,x)}$ for every $x\in 
defined by: 
\begin{enumerate}[label=(\roman*)] 
\item for every vertex   $v_i\in V( X)$, 
$$
\psi_{v_i}= \phi: \widehat{\pi_1(\Sigma,x)} \to \widehat{\pi_1(\Sigma,x)};
$$
\item for every edge $e_i \in E(X)$, 
$$
\psi_{e_i}= \Inn_{h_i}^{-1} \circ  \phi : \widehat{\pi_1(\Sigma,x)} \to \widehat{\pi_1(\Sigma,x)};
$$
\item for every $1\le i \le m$ and $\sigma \in \{ +, -\}$, $$h_{e_i,\sigma} = h_i \in \widehat{\pi_1(\Sigma ,x)}.$$ 
\end{enumerate}
It follows that the isomorphism 
$$
 \Phi_{(\psi_\bullet, h_\bullet)} : \widehat{\pi_1(\Sigma,x)} \times \widehat{\Z} \cong \Pi_1(\widehat{H},X,T) \tto \Pi_1(\widehat{H},X,T) \cong \widehat{\pi_1(\Sigma,x)} \times \widehat{\Z}
$$
constructed from \autoref{prop: congruent homomorphism induce homomorphism} is exactly
$$
\phi \times \mathrm{id}_{\widehat{\Z}}: \widehat{\pi_1(\Sigma,x)} \times \widehat{\Z} \to \widehat{\pi_1(\Sigma,x)} \times \widehat{\Z}.
$$
Indeed, it suffices to note from the construction that all the elements $g_w$ as appearing in (\ref{equ:gw})  project to the identity element in $\Pi_1(\widehat{H},X,T)$. 

It can be easily verified, from \autoref{def: composition}, that the following  diagram of congruent homomorphisms commutes. 
\begin{equation*}
\begin{tikzcd}[column sep=large, row sep=large]
{(\widehat{G'},X)} \arrow[d, "{ {(f_\bullet, h_\bullet)}}"'] \arrow[r, "{(\iota_\bullet', 1_\bullet)}"] & {(\widehat{H},X)} \arrow[d, "{ {(\psi_\bullet, h_\bullet)}}"] \\
{(\widehat{G},X)} \arrow[r, "{ {(\iota_\bullet, 1_\bullet)}}"]                                          & {(\widehat{H},X)}                                            
\end{tikzcd}
\end{equation*} 
Thus, \autoref{prop: composition} implies the following commutative diagram of homomorphisms.
\begin{equation*}
\begin{tikzcd}[column sep=small,row sep = large]
{\widehat{\pi_1(M',\overline{x})}} \arrow[r, symbol=\cong] \arrow[d, "\Phi"'] & {\Pi_1(\widehat{G'},X,T)} \arrow[rrr, "{\Phi_{(\iota'_\bullet,1_\bullet)}}"] \arrow[d, "{\Phi_{(f_\bullet,h_\bullet)}}"'] &  &  & {\Pi_1(\widehat{H},X,T)} \arrow[d, "{\Phi_{(\psi_\bullet,h_\bullet)}}"] \arrow[r, symbol=\cong] & {\widehat{\pi_1(\Sigma,x)} \times \widehat{\Z}} \arrow[d, "\phi\times \mathrm{id}"] \\
{\widehat{\pi_1(M,\overline{x})}} \arrow[r, symbol=\cong]                     & {\Pi_1(\widehat{G},X,T)} \arrow[rrr, "{\Phi_{(\iota_\bullet,1_\bullet)}}"]                                               &  &  & {\Pi_1(\widehat{H},X,T)} \arrow[r, symbol=\cong]                                                 & {\widehat{\pi_1(\Sigma,x)} \times \widehat{\Z}}                                    
\end{tikzcd}
\end{equation*}
Projecting this to the $\widehat{\pi_1(\Sigma,x)}$ factor then yields the right block of (\ref{diag: congruent drilling construction}). 
\end{proof}
\subsection{Construction from a single curve}\label{subsec: construction}

%Throughout this section, let $\Sigma=\Sg$ with $g\ge 2$, and  let $\gamma$ be a homotopically non-trivial and non-power closed curve on $\Sigma$. 
In this subsection, we introduce how a drilled manifold can be constructed from a single curve on $\Sigma$ that possibly self-intersects. 
%Let $\gamma$ be a non-trivial and non-power free homotopy class in $\Sigma$.
Let $\gamma$ be a homotopically non-trivial and non-power closed curve on $\Sigma$.  
Through a homotopy, we can always arrange $\gamma$  in a  minimal position, i.e.\  a general position immersion that realizes the minimal number of self-intersection points among its homotopy class. 
Suppose $\widetilde{\Sigma}$ is a finite cover of $\Sigma$ such that all the elevations of $\gamma$ in $\widetilde{\Sigma}$ are   simple closed curves.  The existence of such a finite cover is guaranteed by \cite{Sco78} (see also \autoref{lem: standard cover} below). In fact, the elevations of $\gamma$ are also minimally positioned in $\widetilde{\Sigma}$, so they are simple closed curves exactly when they are homotopic to simple closed curves. We denote the elevations of $\gamma$ in $\widetilde{\Sigma}$ by 
$c_1,\cdots, c_m$. These are pairwise non-homotopic simple closed curves whose respective isotopy classes are uniquely determined by the free homotopy class of $\gamma$. 
\iffalse
As such, we can find a finite cover $\widetilde{\Sigma}$ of $\Sigma$ such that all  elevations of $\gamma$ in $\widetilde{\Sigma}$ are simple closed curves, see \autoref{lem: standard cover} below. 

Suppose $\widetilde{\Sigma}$ is a finite cover of $\Sigma$ such that all the elevations of $\gamma$ in $\widetilde{\Sigma}$ are homotopic to simple closed curves. Indeed, the existence of such a finite cover is guaranteed by \cite{Sco78} (see also \autoref{lem: standard cover} below). Let $c_1,\cdots, c_m$ be simple closed curves on $\widetilde{\Sigma}$ that represent all the distinct homotopy classes of the elevations of $\gamma$. In this section, we focus on a  drilled manifold
\fi
We then consider a drilled manifold 
$$
M=M_{\widetilde{\Sigma},\gamma}= \widetilde{\Sigma}\times S^1 - \bigcup_{i=1}^{m} \nu\left(c_i \times \left\{ \medmath{\frac{2i-1}{2m}} \right\}\right).   
$$ We remark that the manifold $M$ also relies on an ordering of $c_1,\cdots, c_m$, which is not reflected in the notation. With this ordering fixed, the homeomorphism type of $M$ is then determined  by the free homotopy class of $\gamma$. 
\begin{lemma}\label{lem: irreducible}
$M$ is irreducible and $\partial$-irreducible. 
\end{lemma}
\begin{proof}
To see that $M$ irreducible, it suffices to note that $\widetilde{\Sigma}\times S^1 $ is irreducible  and that each $c_i\times \{\frac{2i-1}{2m}\}$ is  homotopically non-trivial in $\widetilde{\Sigma}\times S^1 $. Indeed, if $M$ contains an essential 2-sphere, then this 2-sphere bounds a 3-ball in $\widetilde{\Sigma}\times S^1 $ which no longer exists in $M$. Thus, at least one component $c_i\times \{\frac{2i-1}{2m}\}$ lies in the interior of this 3-ball. In particular, this component is null-homotopic, yielding a contradiction. 

In addition, a compact, orientable, irreducible 3-manifold with toral boundary is $\partial$-reducible if and only if it is a solid torus. However, $M$ contains an incompressible surface $\widetilde{\Sigma}\times\{0\}$. Hence, $M$ is not a solid torus, and $M$ is   $\partial$-irreducible. 
\end{proof}

We shall consider the JSJ-decomposition of the manifold $M$. 
\begin{lemma}\label{lem: is graph mfd}
If $\gamma$ is homotopic to a simple closed curve, then $M$ is a graph manifold. 
\end{lemma}
\begin{proof}
%In this case, we can realize $\gamma$ as a simple closed curve  and take $c_1,\cdots, c_m$ to be the full preimage of $\gamma$ in $\widetilde{\Sigma}$, while preserving the homeomorphism type of $M$. In particular, $c_1,\cdots,c_m$ as constructed are mutually disjoint. 
In this case, the curves $c_1,\cdots, c_m$ are mutually disjoint. 
Let $C_1,\cdots, C_m$ be disjoint regular neighbourhoods of $c_1,\cdots, c_m$ in $\widetilde{\Sigma}$. Then, the 3-manifold $M$ can be decomposed as 
$$
%\left(\widetilde{\Sigma}-\Int(\cup_{i=1}^{n}C_i)\right)\times S^1
%((\widetilde{\Sigma}-\cup_{i=1}^{n}\Int(C_i)) \times S^1 ) \bigcup_{\cup\partial C_i\times S^1} (C_i\times S^1- c_i\times \{\ast\})
\bigcup_{i=1}^{m} \left( C_i\times S^1- c_i\times \{\ast\}\right) \bigcup_{\partial C_i \times S^1} \left(\widetilde{\Sigma}-\iffalse \mathop\cup\limits_{i=1}^{m} \fi \medmath{\bigcup\limits_{i=1}^{m}}\Int(C_i)\right ) \times S^1. 
$$
Note that each $$ C_i\times S^1- c_i\times \{\ast\}\cong c_i \times [-\epsilon,\epsilon] \times S^1 - c_i \times \{0\} \times \{\ast\}$$ is homeomorphic to the product of $S^1$ with a 3-holed sphere. Thus, $M$ is constructed from a collection of Seifert fibered spaces glued along some of their boundary tori. In other words, $M$ is a graph manifold. 
\end{proof}

In general, the JSJ-decomposition of $M$  relies on the  structure of the standard multicurve associated to $\gamma$. 
%Let us suppose in this case that $\gamma$ is not homotopic to a simple closed curve.   We arrange $\gamma$ in a minimal position, i.e.\  a general position immersion that realizes the minimal number of self-intersection points within its homotopy class. %A concrete example can be taken as the geodesic representative in a hyperbolic structure of $\Sigma$.  
Let us suppose in this case that $\gamma$ is minimally positioned with at least one self-intersection point. 
Let $N(\gamma)$ be a  closed  regular neighbourhood of the immersed curve $\gamma$, whose boundary consists of finitely many simple closed curves on $\Sigma$. 
\begin{definition}
The {\em standard multicurve} associated to $\gamma$, denoted by $\bfa(\gamma)$, is the multicurve on $\Sigma$ obtained from the boundary curves of $N(\gamma)$ by   merging the homotopic components and removing the null-homotopic ones. 
\end{definition}
\begin{remark}
The isotopy class of $\bfa(\gamma)$ is independent with the choice of the minimal position  of $\gamma$, and is uniquely determined by  the free homotopy class of $\gamma$. In fact, according to \cite[Theorem 2.1]{HS94}, any two minimal position immersions of $\gamma$ differ by finitely many steps of  Reidemeister III moves and ambient isotopies, which leave the isotopy class of  the subsurface  $N(\gamma)$ unchanged. 
% according to \cite[Theorem 2.1]{HS94}. Consequently, the   isotopy class of  the subsurface  $N(\gamma)$ is indeed well-defined by the homotopy class of $\gamma$. 
\end{remark}

%By construction, $\gamma$ is disjoint with $\bfa(\gamma)$, and hence belongs to a unique component $\Sigma_{o}$ in $\Sigma- \bfa(\gamma)$ that corresponds to a vertex $o$ in the dual graph $X(\bfa(\gamma))$. We refer to $o$ as the {\em distinguished vertex} of $X(\bfa(\gamma))$. 

\begin{figure}[ht!]
\subfigure[The standard multicurve associated to $\gamma$]{
\includegraphics[width=7.3cm]{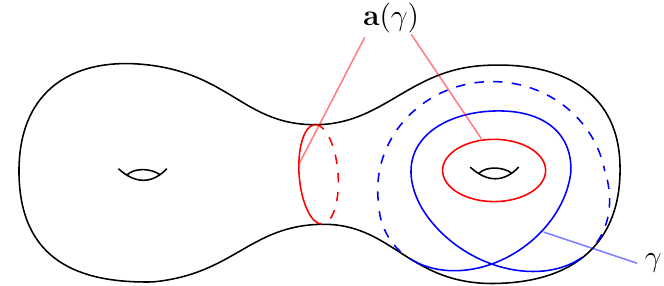}
}
\subfigure[The distinguished vertex   in $X(\bfa(\gamma))$]{
\includegraphics[width=5.4cm]{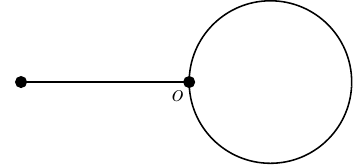}
}
\caption{}
\label{fig: distinguished vertex}
\end{figure}

By construction, $\gamma$ is disjoint with $\bfa(\gamma)$, and hence belongs to a unique component of $\Sigma \cut \bfa(\gamma)$ that corresponds to a vertex $o$ in the dual graph $X(\bfa(\gamma))$.
We refer to the vertex $o$ as the {\em distinguished vertex} of $X(\bfa(\gamma))$, and refer to the component $\Sigma_o$ as the {\em extended  neighbourhood} of $\gamma$. 
\iffalse
We refer to this component as the {\em extended  neighbourhood} of $\gamma$, which  
corresponds to a vertex $o$ in the dual graph $X(\bfa(\gamma))$. We  also refer to the vertex $o$ as the {\em distinguished vertex} of $X(\bfa(\gamma))$. 
\fi
\iffalse
 denoted by $\Sigma_o$. This component corresponds to a vertex $o$ in the dual graph $X(\bfa(\gamma))$, which we refer to as the {\em distinguished vertex} of $X(\bfa(\gamma))$.   %\com{Figure illustrates an example}
\fi
 \autoref{fig: distinguished vertex} shows such an example. 

\begin{lemma}\label{lem: fills}
Suppose $\gamma$ is not homotopic to a simple closed curve. Then, $\gamma$ fills its extended  neighbourhood   $\Sigma_{o}$. 
\end{lemma}
\begin{proof}
Let us describe carefully the construction of the surface $\Sigma_{o}$. Starting with the  subsurface $N(\gamma)$, 
if any boundary component of $N(\gamma)$ 
%we  consider its boundary components. If any of its boundary component 
is null-homotopic in $\Sigma$, then it bounds a disk  in $\Sigma$. Since $\gamma$ is homotopically non-trivial, $N(\gamma)$ is not contained in this disk. 
%Thus, we can obtain  a possibly larger subsurface $F \subseteq \Sigma$ by gluing all such disks to $N(\gamma)$ along the null-homotopic boundary components.
Thus, we can glue all such disks to $N(\gamma)$ to obtain a  possibly larger subsurface $F \subseteq \Sigma$. 
As such, every boundary component of $F $ is homotopically non-trivial in $\Sigma$. 

If any two boundary components of $F $ are homotopic in $\Sigma$, then they cobound an annulus in $\Sigma$. It follows that $F $ is not contained in this annulus. Otherwise, the curve $\gamma$ is contained in an annulus, whereas any non-power curve in an annulus is homotopic to a simple closed curve, yielding a contradiction.  Particularly, $F $ cannot have three distinct but pairwise homotopic boundary components. The  surface $\Sigma_{o}$ is then  constructed from $F $ by gluing every such annulus to exactly one of its boundary components in $F $. The unglued boundary component then remains to be a component in $\bfa(\gamma)$.

%To see that $\gamma$ fills $\Sigma_{u_0}$, 
%It is clear   that the minimally positioned curve $\gamma$ fills   its regular neighbourhood $N(\gamma)$. Consequently, $\gamma$ also fills $F$, since $F$ is obtained from $N(\gamma)$ by capping off some boundary components with disks. Finally, $\gamma$ fills $\Sigma_{o}$ since the attached annuli do not affect the topology of the surface $F$. %Indeed,  $\Sigma_{u_0}$ is, up to ambient isotopy,  the maximal subsurface of $\Sigma$  filled by $\gamma$. 

Since $\gamma$ is minimally positioned in $\Sigma$, it is also minimally positioned in $N(\gamma)$, $F$, and $\Sigma_o$. It is clear that $\gamma$ fills $N(\gamma)$, as every component of $N(\gamma)-\gamma$ is a one-holed disk.  Thus, $\gamma$ also fills $F$, where some of these components are replaced by disks.  Finally, $\gamma$ fills $\Sigma_{o}$ since the attached annuli do not affect the topology of the surface $F$.
\end{proof}

%In fact, $\Sigma_{u_0}$ is, up to ambient isotopy,  the maximal subsurface of $\Sigma$  filled by $\gamma$. 
\iffalse
Now given that $\gamma$ is minimally positioned in $\Sigma$, its full preimage in $\widetilde{\Sigma}$ is also minimally positioned. Indeed, a general position immersed collection of essential non-power closed curves on $\Sg$ ($g\ge 2$) is in minimal position if and only if the following two conditions hold: 
\begin{enumerate}
\item any elevation of a member curve to the universal cover is simple; 
\item any two such elevations intersect at one point if their ends are linked in the Gromov boundary of $\Gg$, and do not intersect otherwise.  
\end{enumerate}
In particular, every elevation of $\gamma$ in $\widetilde{\Sigma}$ is already a simple closed curve, and $c_1,\cdots,c_m$ can be taken, via  respective ambient isotopies,  to be the precise elevations of $\gamma$. Under this assumption, 
\fi
\iffalse
we define the map
\begin{equation*}
\begin{tikzcd}[column sep=large]
q: M \iffalse \arrow[r, hook]  & \widetilde{\Sigma}\times S^1 \fi  \arrow[r,"\text{proj.}"] & \widetilde{\Sigma} \arrow[r,"\text{cov.}"] & \Sigma. 
\end{tikzcd}
\end{equation*}
\fi
\begin{proposition}\label{prop: JSJ of drilled}
Consider the map 
\begin{equation*}
\begin{tikzcd}[column sep=large]
q: M \iffalse \arrow[r, hook]  & \widetilde{\Sigma}\times S^1 \fi  \arrow[r,"\mathrm{proj.}"] & \widetilde{\Sigma} \arrow[r,"\mathrm{cov.}"] & \Sigma. 
\end{tikzcd}
\end{equation*}
Suppose that $\gamma$ is not homotopic to a simple closed curve. 
%Let $\bfa(\gamma)$ and $\Sigma_o$ be respectively the standard multicurve and the extended  neighbourhood associated to $\gamma$. 
Then, $q^{-1}(\bfa(\gamma))$ constitute the JSJ-tori of $M$, and $q^{-1}(\Sigma_{o})$ constitute the hyperbolic JSJ-pieces of $M$. 
\end{proposition}
\autoref{prop: JSJ of drilled} relies on the following lemma, which will be proved separately in the next subsection.

\begin{lemma}\label{lem: hyperbolization}
Let $F$ be a compact, connected, orientable surface with negative Euler characteristic. Suppose $b_1,\cdots, b_n$ are pairwise non-homotopic essential (i.e.\  homotopically non-trivial and non-peripheral) simple closed curves in $\Int(F)$, such that their union fills $F$. Then,  the 3-manifold
$$
N= F\times S^1- \bigcup_{i=1}^{n}\nu\left( b_i \times \left\{ \medmath{\frac{2i-1}{2n}}\right\}\right)
$$
is a hyperbolic manifold, i.e.\  its interior supports a complete hyperbolic structure of finite volume. 
\end{lemma}

With this lemma, we can now present a proof of \autoref{prop: JSJ of drilled}.

\begin{proof}[Proof of \autoref{prop: JSJ of drilled}]
By construction, $q^{-1}(\bfa(\gamma))$ is a collection of embedded tori in $M$, and cutting $M$ apart   yields a decomposition $$M   \cut  q^{-1}(\bfa(\gamma))= q^{-1} (\Sigma_{o}) \cup q^{-1}( \Sigma-{\Sigma_{o}}). \footnote{Strictly speaking, $\Sigma-{\Sigma_{o}}$ is meant to be its compactification.}$$ 

On   one hand, 
$$q^{-1}(\Sigma_{o})= \mathrm{cov}_\cdot^{-1}(\Sigma_{o})\times S^1- \bigcup_{i=1}^{m} \nu\left (c_i \times \left\{ \medmath{\frac{2i-1}{2m}} \right\}\right ).$$
Since $\gamma$ fills $\Sigma_{o}$ by \autoref{lem: fills}, its full preimage $c_1\cups c_m$ fills $\mathrm{cov}_\cdot^{-1}(\Sigma_{o})$. The definition of a multicurve asserts that  $\Sigma_{o}$ has negative Euler characteristic, and so does every component of $\mathrm{cov}_\cdot^{-1}(\Sigma_{o})$. Therefore, \autoref{lem: hyperbolization} implies that every component of $q^{-1}(\Sigma_{o})$ is a hyperbolic manifold. 

On the other hand, 
$$
q^{-1}( \Sigma- {\Sigma_{o}}) = \mathrm{cov}_\cdot^{-1}( \Sigma- {\Sigma_{o}}) \times S^1,
$$
each of whose component is a Seifert fibered space. Indeed, every component of $\Sigma- {\Sigma_{o}} $ has negative Euler characteristic, and so does every  component  of the finite cover $\mathrm{cov}_\cdot^{-1}( \Sigma- {\Sigma_{o}})$. In particular, none of the components of $q^{-1}( \Sigma- {\Sigma_{o}})$ is homeomorphic to $T^2\times I$. 

In addition, our construction of the standard multicurve implies that every component of $\bfa(\gamma)$ is adjoint to   $\Sigma_{o}$ (see the proof of \autoref{lem: fills}). As a consequence, every torus in $q^{-1}(\bfa(\gamma))$ is adjoint to at least one  hyperbolic component   in $M  \cut q^{-1}(\bfa(\gamma))$. According to \cite[Proposition 1.6.2]{AFW15}, these conditions guarantee that $q^{-1}(\bfa(\gamma))$ is exactly the collection of JSJ-tori in $M$, which finishes the proof. 
\end{proof}

\begin{remark}
In particular, when $\gamma$ fills $\Sigma$, the manifold $M$ is itself a hyperbolic manifold. 
\end{remark}

\begin{figure}[ht!]
\centering
\includegraphics[width=13.4cm]{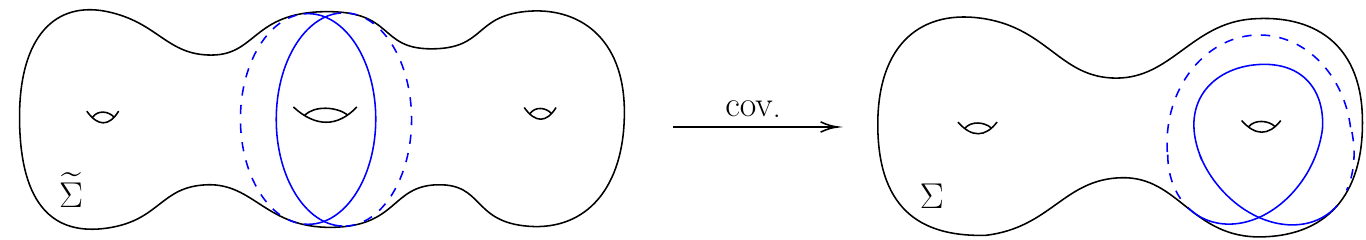}
\caption{The two-fold cover induced by a $\pi$-rotation}
\label{fig: cover}
\end{figure}

\begin{figure}[ht!]
\centering
\includegraphics[width=7.8cm]{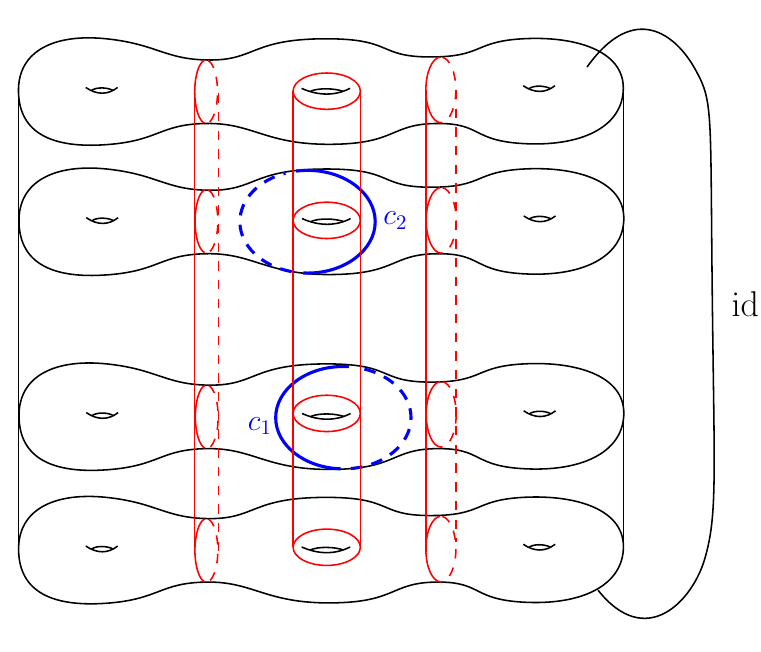}
\caption{The drilled manifold $M_{\widetilde{\Sigma},\gamma}$  and its JSJ-decomposition}
\label{fig: drilled manifold}
\end{figure}

\begin{example}
Consider the curve $\gamma$ in the genus two surface as shown in \autoref{fig: distinguished vertex}. Self-intersections of the curve can be resolved by lifting to a two-fold cover, as illustrated in \autoref{fig: cover}. 
The drilled manifold $M_{\widetilde{\Sigma},\gamma}$ is displayed in \autoref{fig: drilled manifold}, in which the blue curves are  drilled, and the red tori represent its JSJ-tori. 
\end{example}

\subsection{Geometrizing drilled manifold}
We prove \autoref{lem: hyperbolization} in this subsection. {Let us start with an observation}. 

\begin{figure}[ht!]
\centering
\includegraphics[width=7.2cm]{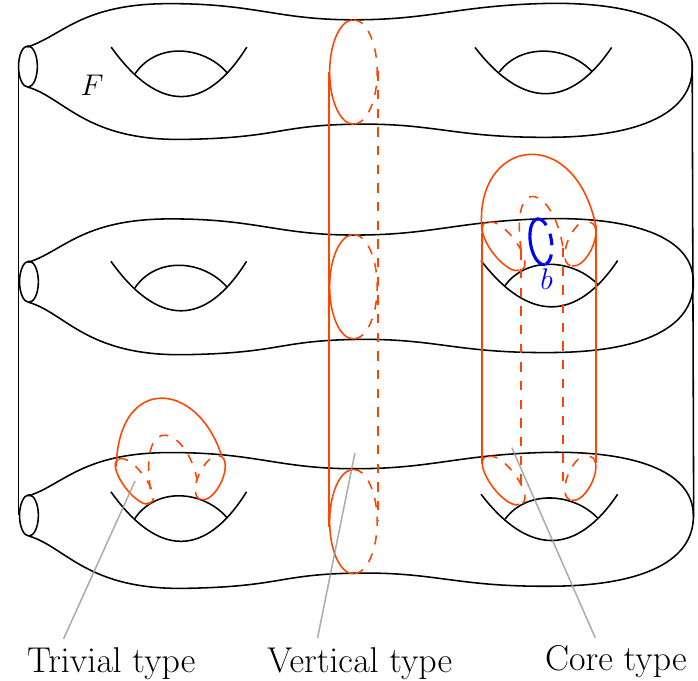}
\caption{Classification of incompressible annuli}
\label{fig: annulus type}
\end{figure}

\begin{lemma}\label{lem: piece lemma}
Let $F$ be a compact, connected, orientable surface with negative Euler characteristic, and let $b\subseteq \Int(F)$ be an essential simple closed curve.  Consider  the 3-manifold $E=F\times [0,2] - \nu(b\times \{1\})$. 
\begin{enumerate}[leftmargin=*, label=(\arabic*)]
\item\label{piece1} Any embedded incompressible torus $T$ in $E$
%$
%F\times [0,2] - \nu(b\times \{1\})
%$ 
is  parallel to the boundary torus $\partial \overline{\nu}(b\times \{1\})$.  
\item\label{piece2} Any properly embedded incompressible annulus
$$
(A, \partial A ) \longhookrightarrow  \left (E , F\times \{0,2\}\right ) 
$$
%can be isotoped 
can be classified into one of the following three types (see also \autoref{fig: annulus type}). 
\begin{enumerate}[label=(\Alph*)] 
\item Trivial type: $A$ is parallel (relative boundary) to a homotopically non-trivial annulus in $F\times \{0,2\}$. %In other words, $\partial A$ bounds a homotopically non-trivial annulus $A'$ in $F\times \{0,2\}$, such that $A\cup A'$ bounds a solid torus in $E$. 
%belongs to a small neighbourhood of $\beta \times \{0\}$ or $\beta\times \{2\}$ in $E$, where $\beta \subseteq \Int(F)$ is a homotopically non-trivial simple closed curve. 
\item\label{2A} Vertical type: 
%$A=\alpha \times [0,2]$, 
$A$ is isotopic to $a \times [0,2]$, where $a \subseteq \Int(F)$ 
%where $\alpha\subseteq \Int(F)$ 
is a homotopically non-trivial (but possibly boundary parallel) simple closed curve disjoint with $b$.  
\item Core type: $A$  bestrides $b\times \{1\}$.  
To be concrete, denote by $b_+$ and $b_-$   two parallel copies of $b$ on $F$ belonging  to the opposite sides of $b$. Then, $A$ is isotopic to the union of $(b_+\cup b_-)\times [0,1]$ with a parallel copy of $\partial \overline{\nu}(b\times \{1\}) \cap F\times [1,2]$, or   the union of $(b_+\cup b_-)\times [1,2]$ with a parallel copy of $\partial \overline{\nu}(b\times \{1\}) \cap F\times [0,1]$. 
\end{enumerate}
\end{enumerate}
\end{lemma}
\begin{proof} 
For brevity, 
we use a unified symbol $S$ to denote the embedded imcompressible torus $T$ or annulus $A$. 
%the embedded imcompressible torus $T$ and annulus $A$ are unifiedly denoted by $S$. 
We may assume, without loss of generality, that $S$ is transversal to the subsurface   $F'=F\times \{1\}-\nu(b\times \{1\})$.   
In addition, we may vary $S$ among its isotopy class so that its intersection with $F'$ has the minimal possible number of components.  

In this case, a standard irreducibility argument implies that every component of $S\cap F'$   is homotopically non-trivial in $E$. Indeed, since $F'$ is incompressible in $E$, every homotopically trivial component  bounds a disk in $F'$. We may take an innermost such  component, denoted by $\eta$, so that the disk $D'\subseteq F'$ bounded by $\eta$ contains no other components of $S\cap F'$. Meanwhile, $S$ is also incompressible in $E$, so   $\eta$ also bounds a disk $D$ in $S$. Consequently, $D\cup_\eta D'$ is an embedded (piecewise smooth) 2-sphere in $E$. The same argument as \autoref{lem: irreducible} implies that $E$ is irreducible, so $D\cup D'$ bounds a 3-ball $B$ in $E$. In particular, $S$ does not intersect $\Int(B)$, and one can push $D$ all the way through $B$ and then slightly off $D'$, yielding a surface isotopic to $S$ that has strictly fewer intersection with $F'$. 

First, assume that $S$ does not intersect $F'$. In this case, $$E\backslash\!\backslash F' \cong F \times [0,1] \sqcup F  \times [1,2]$$ does not contain any essential torus, and any essential annulus under consideration clearly falls into the trivial type. 

Second, assume that $S$ intersects with $F'$. Then $S\cap F'$ is a collection of disjoint  homotopically non-trivial simple closed curves on $S$, which cuts $S$ into a collection of annuli. In this case, each component of $S\cut(S\cap F')$ is a properly embedded incompressible annulus in 
%$ (F\times [0,1], F\times \{0\} \cup F')$  or  $(F\times [1,2], F\times\{2\}\cup F')$
$$ (F\times [0,1] - \nu(b\times \{1\}) , F\times \{0\} \cup F')$$
or 
$$ (F\times [1,2] - \nu(b\times \{1\}) , F\times \{2\} \cup F'),$$ %, 
 with at least one of its boundary components belonging to $F'$.
%For brevity, we only focus on the sub-annuli in $ F\times [0,1] $, where the remaining ones follow from the same discussion. 
Indeed,  any such annulus falls into one of the following  three possibilities: 
\begin{enumerate}[label=(\roman*),widest=iii]
\item\label{case2} parallel (relative boundary) to an embedded annulus in $F'$; 
\item isotopic to a product $a\times[ 0,1]$ or $a\times [1,2]$, where $a$ is a simple closed curve in $F$ disjoint with $b$; 
\item\label{case3}  parallel to $\partial\overline{\nu} (b \times \{1\})$. 
\end{enumerate}
In fact, the minimality assumption on $|S\cap F'|$ excludes possibility \ref{case2}, since otherwise, an innermost component could be pushed towards and slightly off $F'$, reducing $|S\cap F'|$. %Consequently, 
It then follows that 
there are at most two components of $S\cut (S\cap F')$ belonging to possibility \ref{case3},  so as to form a surface with  $\partial S=\varnothing$ or $\partial S \subseteq F\times \{0,2\}$. Gluing  these annuli up, it is direct to see that $S$ is a $\partial \overline{\nu}(b\times \{1\})$-parallel torus if there are two type \ref{case3} components, $S$ is a core type annulus if there is one type \ref{case3} component, and $S$ is a vertical type annulus if there are no type  \ref{case3} components.  
\end{proof}

\begin{proof}[Proof of \autoref{lem: hyperbolization}]
It follows from the same argument as \autoref{lem: irreducible} that $N$ is irreducible and $\partial$-irreducible. %Thus, Thurston's theorem \cite{Thu82,ThuI} implies that $N$ admits a geometric decomposition. 
We point out that $N$ is not a Seifert fibered space. Indeed,  $N$ contains a properly embedded incompressible surface $F\times \{0\}$ that misses some boundary components. However, every properly embedded, orientable, incompressible surface  in a Seifert fibered space is either vertical or horizontal, where a vertical surface has zero Euler characteristic, and a horizontal surface intersects every boundary component. %As a consequence, 
Thus, by Thurston's theorem \cite{Thu82,ThuI}, $N$ is a hyperbolic manifold if and only if every embedded incompressible torus in $N$ is parallel to the boundary. 

Suppose that $T\subseteq \Int(N)$ is an  embedded incompressible torus. We may assume that $T$ is transversal to the subsurface 
$$
Z=F\times \left\{0,\medmath{\frac{1}{n}},\medmath{\frac{2}{n}},\cdots, \medmath{\frac{n-1}{n}}\right\},  
$$
and varying $T$ among its isotopy class, we also assume that $ T\cap Z $ has the minimal number of components. The same argument as in the proof of  \autoref{lem: piece lemma} implies that each component of $T\cap Z$ is homotopically non-trivial in $N$. 

 As a simple case, assume that $T\cap Z=\varnothing$. Note that each component of $N\backslash \!\backslash Z$ is homeomorphic to the manifold described in \autoref{lem: piece lemma}, so \autoref{lem: piece lemma}~\ref{piece1} implies that $T$ is parallel to $\partial\overline{\nu}(b_i \times \{\frac{2i-1}{2n}\})$ for some $i$. 

Now we assume that $T\cap Z\neq \varnothing$.
Then, $T\cap Z$ is a collection of parallel essential  simple closed curves in the torus $T$. In particular, all components of $T\cap Z$ are homotopic to each other in $N$, and projecting them onto the surface $F$ yields a unified homotopy class in $F$ -- denoted by $a$ --  that can be represented by a homotopically non-trivial simple closed curve. 

In addition, cutting $T$ along $T\cap Z$ yields a collection of annuli, each of them being an incompressible annulus in  a component of $N \backslash \! \backslash Z$, specifically speaking,  properly embedded in 
$$
\left (F\times  \left [\medmath{\frac{i-1}{n}},\medmath{\frac{i}{n}}\right] -\nu\left(b_i \times \left\{\medmath{\frac{2i-1}{2n}}\right\}\right), F\times \left\{ \medmath{\frac{i-1}{n}},\medmath{\frac{i}{n}}\right\}\right ). 
$$
Following \autoref{lem: piece lemma}, each annulus falls into exactly one of trivial type, vertical type, and core type. The minimality assumption on $|T\cap Z|$ actually excludes the trivial type, since any trivial type component is parallel relative boundary to $Z$, and an innermost one can be pushed towards $Z$ and slightly off $Z$ by an isotopy, which strictly reduces $|T\cap Z|$. 

Let us now divide into   two cases. 
First, suppose that none of the components of $T\backslash \! \backslash (T\cap Z)$ belong  to core type. In this case, every component belongs to vertical type, and to form a closed surface, $T$ must intersect every component of $N\backslash \! \backslash Z$. Recall that every component of $T\backslash \! \backslash (T\cap Z)$ is isotopic to $a \times [\frac{i-1}{n},\frac{i}{n}]$, so the homotopy class of $a$ has zero geometric intersection with every $b_i$   (see the requirement of \autoref{lem: piece lemma}~\ref{2A}). Since $b_1\cups b_n$ fills $F$, $a$ must be a peripheral homotopy class in $F$. Consequently, there exists a boundary component $\partial_j F$ of $F$ such that $T$ can be isotoped into a collar neighbourhood of $\partial_j F \times S^1$. It is then easy to show that  $T$ is actually  parallel to $\partial_j F \times S^1$. 

Second, suppose that some component of $T\backslash \! \backslash (T\cap Z)$, say belonging to $F\times [\frac{j-1}{n},\frac{j}{n}]$, is of core type. Then, $a$ is exactly the homotopy class of $b_j$ in $F$. 
Recall that $b_1,\cdots, b_n$ are pairwise non-homotopic, so for any $i\neq j$, the components of  $T\backslash \! \backslash (T\cap Z)$ belonging to $F\times [\frac{i-1}{n},\frac{i}{n}]$ cannot be core type. 
In other words, all components of $T\backslash \! \backslash (T\cap Z)$ outside $F\times [\frac{j-1}{n},\frac{j}{n}]$ must be vertical type.
\iffalse
In other words, all components of $T\backslash \! \backslash (T\cap Z)$ outside $F\times [\frac{j-1}{n},\frac{j}{n}]$ must be vertical type. Therefore, to form a closed surface, $T$ must  also intersect every component of  $N\backslash \! \backslash Z$. Consequently, $b_j$ has trivial geometric intersection with every $b_i$ ($i\neq j$). This is impossible since $b_1\cups b_n$ fills $F$, so the second case actually does not occur. 
\fi
Then, to form a closed surface, $T\cut (T\cap Z)$ should at least contain two core type components in $F\times [\frac{j-1}{n},\frac{j}{n}]$, with boundaries belonging  to %$F\times \{\frac{j-1}{n}\}$ and $F\times \{\frac{j}{n}\}$ respectively. 
distinct components of $F\times \{\frac{j-1}{n},\frac{j}{n}\}$. 
This yields a contradiction since these two components necessarily  intersect. Thus, the second case shall not occur. 

To conclude, we have proven that   $T$ is always  parallel to $\partial N$, and $N$ is thus a hyperbolic manifold. 
\end{proof}

\subsection{Relating constructions from two curves}

%Let $\Sigma=\Sigma_g$ with $g\ge 2$. %Suppose $\gamma'$ and $\gamma$ are two homotopically non-trivial and non-power closed curves on $\Sigma$
%For convenience in our construction of the finite cover $\widetilde{\Sigma}$, we will use the standard characteristic covers. 

For  convenience in the drilling construction, we will always adopt  the standard characteristic covers. 

\begin{definition}
For a positive integer $n$, the {\em $n$-th standard characteristic cover} of $\Sigma $, denoted by $\Sigma^{(n)}$, is the (pointed) finite cover corresponding to the characteristic subgroup
$$
\pi_1\Sigma^{(n)} :=  \bigcap_{  \scalebox{0.65}{$[\pi_1\Sigma:H] \le n$}} \hspace{-1mm}H \le \pi_1\Sigma.
$$ 
\end{definition}

The advantage of this definition is that $\overline{\pi_1\Sigma^{(n)}} \iffalse \cong \widehat{\pi_1\Sigma^{(n)}} \fi $ is also a characteristic open subgroup in $\widehat{\pi_1\Sigma}$. 
Thus, for any isomorphism $\phi: \widehat{\pi_1\Sigma} \to \widehat{\pi_1\Sigma}$, the restriction of $\phi$ yields an isomorphism $\phi^{(n)}: \widehat {\pi_1\Sigma^{(n)}} \to \widehat{\pi_1\Sigma^{(n)}}$. 

The following lemma is well known, and a brief proof can be found in \cite[Lemma 9.21]{Xu26}.  
\begin{lemma}%[{\cite[Lemma 9.19]{Xu26}}]
\label{lem: standard cover}
 Let $\gamma$ be a homotopically non-trivial closed curve on $\Sigma$. Then, there exist a positive integer $n_\gamma$ such that for any $n\ge n_\gamma$, every elevation of $\gamma$ in $\Sigma^{(n)}$ is homotopic to a non-separating simple closed curve. 
\end{lemma}

\begin{proposition}\label{prop: drilling apply}
Suppose $\gamma'$ and $\gamma $ are non-trivial and non-power elements in $\pi_1\Sigma$,  %also viewed as %(based) 
%oriented
realized by minimally positioned 
   loops 
in $\Sigma$.  Suppose $\phi: \widehat{\pi_1\Sigma}\to \widehat{\pi_1\Sigma}$ is an isomorphism such that $\phi(\gamma')=\gamma$. Let $n$ be a positive integer such that all elevations of $\gamma'$ and $\gamma$ in $\Sigma^{(n)}$ are     non-separating simple closed curves. Then, up to appropriate orderings of their elevations within the drilling constructions, there exists an isomorphism
$$
\Phi: \widehat{\pi_1M_{\Sigma^{(n)},\gamma'}} \to \widehat{\pi_1M_{\Sigma^{(n)},\gamma}}
$$
that fits into the following commutative diagram.  
\begin{equation}\label{equ: lift commute}
\begin{tikzcd}
{\widehat{\pi_1\Sigma^{(n)}}} \arrow[d, "\phi^{(n)}"] \arrow[r, "\widehat{\mathrm{incl}_\ast'}"] & {\widehat{\pi_1M_{\Sigma^{(n)},\gamma'}}} \arrow[r, "\widehat{\mathrm{proj}'_\ast}"] \arrow[d, "\Phi"] & {\widehat{\pi_1\Sigma^{(n)}}} \arrow[d, "\phi^{(n)}"] \arrow[r, hook] &\widehat{\pi_1\Sigma} \arrow[d,"\phi"]\\
{\widehat{\pi_1\Sigma^{(n)}}}\arrow[r, "\widehat{\mathrm{incl}_\ast}"]                    & {\widehat{\pi_1M_{\Sigma^{(n)},\gamma}}} \arrow[r, "\widehat{\mathrm{proj}_\ast}"]                      & {\widehat{\pi_1\Sigma^{(n)}}}   \arrow[r, hook] &\widehat{\pi_1\Sigma}               
\end{tikzcd}
\end{equation}
%where the basepoints are omitted for brevity.
\end{proposition}

%Before the proof, we remark on the choice of basepoints 

\begin{proof}
The right-most block of (\ref{equ: lift commute}) follows directly from the definition of $\phi^{(n)}$. Thus, by 
%According to 
\autoref{prop: isomorphism drilling}, it suffices to show that the conjugacy classes in $\widehat{\pi_1\Sigma^{(n)}}$ represented by  the elevations of $\gamma'$ and $\gamma$ are bijectively matched up by the isomorphism $\phi^{(n)}$. 

\iffalse
To see this, let $r$ be the order of  the image of  $\gamma'$ in the quotient group $\pi_1\Sigma/\pi_1 \Sigma^{(n)}$.  %In fact, the images of $\gamma'$ and $\gamma$ have equal 
In fact, $r$ is also equal to the order of the image of $\gamma$, since $\phi$ descends to an automorphism of $\pi_1\Sigma/\pi_1 \Sigma^{(n)}$ sending the image of $\gamma'$ to that of  $\gamma$. We can find $g_1,\cdots, g_s\in \pi_1\Sigma$ such that 
$$
 g_i (\gamma')^{j}\quad  \left(  1\le i \le s, 1\le j \le r\right)
$$ 
\fi
\begin{sloppypar}
Let $\bar{\gamma}'$ and $\bar{\gamma}$ be the images of $\gamma'$ and $\gamma$ in the quotient group $\pi_1\Sigma/\pi_1 \Sigma^{(n)}$. %In fact, 
Then, 
$\bar{\gamma}'$ and $\bar{\gamma}$ have equal order, since $\phi$ descends to an automorphism $\bar{\phi}$ of $\pi_1\Sigma/\pi_1 \Sigma^{(n)}$ sending $\bar{\gamma}'$ to  $\bar{\gamma}$. We denote their common order by $r$. 
\end{sloppypar}

\iffalse
Pick $g'_1,\cdots, g'_s \in \pi_1\Sigma$ such that their images $\bar{g}'_1,\cdots, \bar{g}'_s$  in $\pi_1\Sigma/\pi_1 \Sigma^{(n)}$ constitute the left coset representatives for  the subgroup $\langle \bar{\gamma}' \rangle $.  \iffalse Then, 
$$
 g_i (\gamma')^{j}\quad  \left(  1\le i \le s, 1\le j \le r\right)
$$ 
are precisely the coset representatives for the normal subgroup $\pi_1 \Sigma^{(n)}$ in $\pi_1\Sigma$. \fi
Then, the elevations of $\gamma'$ in $\Sigma^{(n)}$ consists of $s$ homotopy classes,  with  conjugacy representatives  
$$
g_1' (\gamma')^{r} g_1'^{-1} ,\cdots, g_s' (\gamma')^{r} g_s'^{-1} \in  \pi_1\Sigma^{(n)}, 
$$
each being an $r$-fold cover of $\gamma'$. 
%\end{sloppypar}

%Similarly, $\bar{\phi}(\bar{g}_1),\cdots, \bar{\phi}
%For every $1\le i \le n$, since $\phi(g_i)$ projects $\bar{\phi}(\bar{g}_i)$ in the quotient group $\pi_1\Sigma/\pi_1 \Sigma^{(n)}$, we can find %$h_i \in \overline \pi_1 \Sigma^{(n)}

Similarly, pick $g_1,\cdots, g_s \in \pi_1\Sigma$ 
\fi

Pick $g _1',\cdots, g _m' \in \pi_1\Sigma$ such that their images $\bar{g}' _1,\cdots, \bar{g}' _m$  in $\pi_1\Sigma/\pi_1 \Sigma^{(n)}$ constitute the left coset representatives for  the subgroup $\langle \bar{\gamma} '  \rangle $.   
Then, the  curve $\gamma '$  has   $m$ pairwise non-homotopic elevations in   $\Sigma^{(n)}$,  with  conjugacy representatives  
$$
g_1'  \gamma'^{r} g_1'^{-1} ,\cdots, g_m'   \gamma'^{r} g_m'^{-1} \in  \pi_1\Sigma^{(n)}, 
$$
each being an $r$-fold cover of $\gamma '$. 

Note that $\bar{\phi}(\bar{g}'_1),\cdots, \bar{\phi}(\bar{g}'_m)$ 
are left coset representatives for the subgroup $\langle \bar{\gamma}   \rangle $  in $\pi_1\Sigma/\pi_1 \Sigma^{(n)}$. We can 
 pick $g _1 ,\cdots, g _m \in \pi_1\Sigma$ whose images in $\pi_1\Sigma/\pi_1 \Sigma^{(n)}$ are exactly $\bar{\phi}(\bar{g}'_1),\cdots, \bar{\phi}(\bar{g}'_m)$.   Similarly, 
$$
g_1  \gamma ^{r} g_1 ^{-1} , \cdots, g_m  \gamma ^{r} g_m ^{-1} \in \pi_1\Sigma^{(n)}
$$
are conjugacy representatives for the distinct elevations of $\gamma $ in $\Sigma^{(n)}$. %In practice, we can always take $g_1$ and $g_1'$ to be the identity elements. 

Note that $\phi(g_i')$ also projects $\bar{\phi}(\bar{g}'_i)$ in $\pi_1\Sigma/\pi_1 \Sigma^{(n)}$. Thus, for each $1\le i \le m$, there exists $h_i \in \overline{ \pi_1 \Sigma^{(n)} } $ such that $\phi(g_i')=h_ig_i $. Then, 
$$
 \phi^{(n)} ( g_i'\gamma'^r g_i'^{-1}) =\phi(g_i') \phi(\gamma')^r \phi(g_i')^{-1} = h_i ( g_i  \gamma ^r g_i ^{-1} ) h_i^{-1} \in \widehat{\pi_1\Sigma^{(n)}}  
$$
for every $1\le i \le m$. In particular, $\phi^{(n)} ( \overline{\langle g_i'\gamma'^r g_i'^{-1} \rangle })$ is a conjugate of  $\overline{\langle  g_i  \gamma ^r g_i ^{-1}  \rangle }$ in $\widehat{\pi_1\Sigma^{(n)}}  $. Thus,  \autoref{prop: isomorphism drilling} applies to this specific ordering. 
\end{proof}

\iffalse
\begin{remark}
\begin{enumerate}[leftmargin=*]
\item From the proof of \autoref{prop: drilling apply}, it actually suffices to assume $\phi(\overline{\langle \gamma'  \rangle } )  = \overline{\langle \gamma \rangle }$. However, when $\gamma'$ and $\gamma$ are not homotopic to simple closed curves, \com{tba} actually forces $\phi(\gamma')$ to be $\gamma^{\pm 1}$ under this assumption.   
\item In practice, we can always take $g_1'$ and $g_1$ to be the identity element. 
\end{enumerate}
\end{remark}
\fi

\begin{remark}
From the proof of \autoref{prop: drilling apply}, it actually suffices to assume $\phi(\overline{\langle \gamma'  \rangle } )  = \overline{\langle \gamma \rangle }$. However, in the case that $\gamma'$ and $\gamma$ are not homotopic to simple closed curves, 
as we apply \autoref{thm: Mostow} in the next section, a homological argument   actually forces $\phi(\gamma')$ to be $\gamma^{\pm 1}$.   
\end{remark}

\section{The homeomorphism type}\label{sec: finish}

We will prove \autoref{mainthm}  in this section based on the drilling construction, particularly \autoref{prop: drilling apply}. In this regard,  we require some useful results concerning the profinite completion of 3-manifold groups. %, which has been a booming topic in recent years. 

\subsection{Profinite detection of JSJ-decomposition}

Consider a compact, orientable, irreducible and $\partial$-irreducible 3-manifold $M$ with  empty or toral boundary, which is not a (closed) $Sol$-manifold. We exclude $Sol$-manifolds here in order to avoid ambiguous conventions between their JSJ-decompositions and geometric decompositions. 
The JSJ-decomposition of $M$   induces a {\em JSJ-graph of groups} $(G_{\JSJ}(M),X_{\JSJ}(M))$,  whose fundamental group can be identified with $\pi_1M$. Specifically, the underlying graph $X_{\JSJ}(M)$ is the JSJ-graph of $M$ (equipped with an arbitrary orientation), the edge groups are isomorphic to $\Z^2$ and are identified with the fundamental groups of the JSJ-tori,   and the vertex groups   are identified with the fundamental groups of the JSJ-pieces.

\iffalse

%Let $M$ be a compact orientable 3-manifold with empty or toral boundary, and suppose that $M$ is irreducible and  $\partial$-irreducible. 
For simplicity, we focus on a class of {\em permissible} 3-manifolds in this subsection. %A 3-manifold $M$ is {\em permissible} if it is compact, orientable, irreducible,
A {\em permissible} 3-manifold is a compact, orientable, irreducible, and $\partial$-irreducible 3-manifold $M$ with empty or toral boundary, which is not a closed $Sol$-manifold. We exclude $Sol$-manifolds in order to avoid ambiguous conventions in their JSJ-decompositions. 

The JSJ-decomposition endows a permissible 3-manifold $M$ with a graph-of-space structure through cutting along the JSJ-tori.  This yields  a {\em JSJ-graph of groups} $(G_{\JSJ}(M),X_{\JSJ}(M))$ whose fundamental group can be identified with $\pi_1M$. 
%The underlying graph $X_{\JSJ}(M)$ is  the {\em JSJ-graph} of $M$ (equipped with an arbitrary orientation); the edge groups $G_{\JSJ}(M)_e$ are identified with the fundamental groups of the {\em JSJ-tori}, which are  isomorphic to $\Z^2$; and the vertex groups $G_{\JSJ}(M)_v$ are identified with the fundamental groups of the {\em JSJ-pieces}, namely the Seifert fibered and hyperbolic submanifolds. 
The underlying graph $X_{\JSJ}(M)$ is the JSJ-graph of $M$ (equipped with an arbitrary orientation), the edge groups $G_{\JSJ}(M)_e$ are isomorphic to $\Z^2$, and the vertex groups $G_{\JSJ}(M)_v$ are identified with the fundamental groups of the {JSJ-pieces}. 

\fi

\begin{proposition}[{\cite[Theorem A]{WZ10}}]
%For every compact, orientable, irreducible and  $\partial$-irreducible 
%For every permissible 
%3-manifold $M$,  
%with empty or toral boundary, 
For any such manifold $M$, the JSJ-graph of groups  $(G_{\JSJ}(M),X_{\JSJ}(M))$ is adequate. 
\end{proposition}

Thus, \autoref{THM: Efficient completion} implies that $(\widehat{G_{\JSJ}(M)}, X_{\JSJ}(M))$ is injective, and that $\Pi_1(\widehat{G_{\JSJ}(M)}, X_{\JSJ}(M))$ can be identified with $\widehat{\pi_1M}$. We denote by $\Y_{\JSJ}(M)$ the profinite Bass--Serre tree associated to $(\widehat{G_{\JSJ}(M)}, X_{\JSJ}(M))$, on which $\widehat{\pi_1M}$ acts. 

\begin{proposition}[{\cite[Theorem 4.3]{WZ19}}]\label{prop: detect JSJ}
 Let $M'$ and $M$ be two compact, orientable, irreducible and  $\partial$-irreducible 3-manifolds %, each of which has empty or toral boundary and is not a $Sol$-manifold. 
   with empty or toral boundaries, which are not $Sol$-manifolds. 
%Let $M'$ and $M$ be two permissible 3-manifolds. 
 Suppose $\Phi: \widehat{\pi_1M'} \to \widehat{\pi_1M}$ is an isomorphism. Then, there exists a $\Phi$-equivariant isomorphism $\Psi: \Y_{\JSJ}(M') \to \Y_{\JSJ}(M)$  as unoriented combinatorial graphs. 
\end{proposition}

%\begin{remark}
The above results of Wilton--Zalesskii \cite{WZ10,WZ19}   were originally stated for closed 3-manifolds. However, their proofs apply, with no alteration, to 3-manifolds with incompressible toral boundaries. %The readers may also refer to Wilkes's papers \com{cite} for more general statements.  
%\end{remark}

\begin{corollary}\label{cor: distinguish graph manifolds}
%Given two permissible 3-manifolds $M$ and $M'$, 
 Let $M'$ and $M$ be two compact, orientable, irreducible and  $\partial$-irreducible 3-manifolds  with empty or toral boundaries. 
Suppose that $\widehat{\pi_1M'} \cong \widehat{\pi_1M}$. Then, $M'$ is a graph manifold if and only if $M $ is a graph manifold. 
\end{corollary}
\begin{proof}
First of all, 
\cite[Theorem 8.4]{WZ17} asserts that 
$M'$ is a $Sol$-manifold if and only if $M$ is a $Sol$-manifold. Thus, it suffices to assume that neither of them is a  $Sol$-manifold,  and we can apply \autoref{prop: detect JSJ}. Combining with \autoref{prop: induce congruent},
%Combining \autoref{prop: detect JSJ} with \autoref{prop: induce congruent}, 
we obtain an isomorphism between the unoriented JSJ-graphs $X_{\JSJ}(M')$ and $X_{\JSJ}(M)$, such that the fundamental groups of the corresponding JSJ-pieces have isomorphic profinite completions. 
It is proven by Wilton--Zalesskii \cite{WZ17,WZ17b} (see also \cite[Theorem 4.18 and 4.20]{Rei18})  that the fundamental groups of a Seifert fibered space and a finite-volume hyperbolic manifold cannot have isomorphic profinite completions. 
Hence, the corresponding JSJ-pieces are either simultaneously Seifert fiberd, or simultaneously hyperbolic. In particular, $M'$ is a graph manifold if and only if $M $ is a graph manifold. 
\end{proof}

\subsection{Simple closed curves}

For a closed orientable surface $\Sg$, the Dehn--Nielsen--Baer theorem \cite[Theorem 8.1]{FM11} asserts that every automorphism of $\pi_1\Sg$ can be realized by a homeomorphism of $\Sg$. Thus, \autoref{mainthm} can be reformulated as follows --- if two elements in $\pi_1\Sg$ are profinitely equivalent, then the oriented free homotopy classes represented by them have  the same topological type. %, i.e.\  there exists a ho
\iffalse

According to the Dehn--Nielsen--Baer theorem \cite[Theorem 8.1]{FM11}, we can reformulate \autoref{mainthm}  by: if two elements $\gamma, \gamma' \in \pi_1\Sigma_g$ are profinitely equivalent, then the oriented free homotopy classes represented by them belong to the same topological type.

We start with the \com{simple case} 

%that elements in  surface group represented by simple closed curves are profinitely rigid.

\com{Somewhere say that:   given two profinitely equivalent elements, to show that the oriented free loops represented by them have the same topological type   
\cite[Theorem 8.1]{FM11}}
\fi
We start with the simple case considering elements represented by simple closed curves. 

\begin{proposition}\label{prop: simple case}
Let $\Sigma=\Sigma_g$ with $g\ge 2$. Suppose $\gamma \in \pi_1\Sigma$ is represented by an essential simple closed curve. Then, $\gamma$ is profinitely rigid in $\pi_1\Sigma$. 
\end{proposition}
 
\begin{proof}
Suppose $\gamma'\in \pi_1\Sigma$ is profinitely equivalent with $\gamma' $. %We prove that $\gamma'$ and $\gamma$ have the same topological type. 
 It is known from \autoref{lem: non-power}  that $\gamma'$ is non-trivial and non-power. %According to \autoref{prop: drilling apply}, for a sufficiently large integer $n$ such that all elevations of $\gamma'$ and $\gamma $ in $\Sigma^{(n)}$ are homotopic to non-separating simple closed curves,  
%T
Arranging them in minimal positions, we can take a sufficiently large integer $n$ such that all elevations of $\gamma'$ and $\gamma $ in $\Sigma^{(n)}$ are  non-separating simple closed curves. According to \autoref{prop: drilling apply}, with   appropriate orderings of these elevations, 
the fundamental groups of the  3-manifolds $ M_{\Sigma^{(n)},\gamma'}$  and $M_{\Sigma^{(n)},\gamma}$ have isomorphic profinite completions. Recall that   $M_{\Sigma^{(n)},\gamma}$ is a graph manifold by \autoref{lem: is graph mfd}. Hence, \autoref{cor: distinguish graph manifolds} implies that  $ M_{\Sigma^{(n)},\gamma'}$ is also a graph manifold. %
Combining \autoref{lem: is graph mfd} and \autoref{prop: JSJ of drilled}, we see that this can only happen when $\gamma'$ is represented by a simple closed curve. 

Note that every oriented simple closed curve on $\Sigma$ is   topologically equivalent to its reversed orientation. Thus, 
it  suffices to verify that 
%the unoriented  simple closed curves (also denoted by $\gamma'$ and $\gamma$) representing the   homotopy classes of  $\gamma'$ and $\gamma$ 
the unoriented simple representatives for $\gamma'$ and $\gamma$  
have the same topological type. 
%which is proven precisely in \autoref{cor: topological type}. 
This turns out to be proven by \autoref{cor: topological type}, where the multicurves are taken to be exactly  the simple representatives of  $\gamma'$ and $\gamma$. 
\iffalse
. Since there exists an isomorphism $\phi: \widehat{\pi_1\Sigma} \to \widehat{\pi_1\Sigma}$ sending $\gamma'$ to $\gamma$,  the combination of \autoref{thm: splitting} and \autoref{prop: induce congruent} implies that the graphs of profinite groups $(\widehat{G(\gamma')},X(\gamma'))$ and $(\widehat{G(\gamma)}, X(\gamma))$ are congruently isomorphic, up to possibly reorienting their underlying graphs. %\com{Modify presentation here}

There is only one non-separating topological type of simple closed curves on $\Sigma$, and a simple closed curve is non-separating if and only if its dual graph consists of one vertex and one loop. Since $X(\gamma')$ and $X(\gamma)$ are isomorphic up to reorientation, we deduce that $\gamma'$ is non-separating if and only if $\gamma$ is. In this case, they are topologically equivalent. 

It remains to deal with the case that both $\gamma'$ and $\gamma$ are separating. In this case, $X(\gamma')\cong X(\gamma)$ consists of two vertices adjoined by an edge. The congruent isomorphism implies a bijection between the two components of $\Sigma\cut \gamma'$ and the two components $\Sigma\cut\gamma$ such that corresponding components have profinitely isomorphic fundamental groups. In particular,  corresponding components have equal first betti numbers, see for example \cite[Proposition 3.2]{ReidNote}. Consequently, the corresponding components have equal genus (equal to half of their first betti number), which implies that $\gamma$ and $\gamma'$ belong to  the same topological type. 
\fi
\end{proof}

\subsection{Self-intersecting curves}
We prove the general case of \autoref{mainthm} regarding self-intersecting curves in this subsection. 
\begin{proposition}\label{prop: self-intersecting rigid}
Let $\Sigma=\Sigma_g$ with $g\ge 2$. Suppose $\gamma \in \pi_1\Sigma$ is a non-trivial and non-power element that cannot be represented by a simple closed curve. Then, $\gamma$ is profinitely rigid in $\pi_1\Sigma$. 
\end{proposition}

The proof for \autoref{prop: self-intersecting rigid} follows the strategy described in \autoref{subsec:strategy}, and it  involves  the  details  regarding the  drilling construction. Let us start by specifying the context that we are working with. 

Suppose $\gamma'\in \pi_1\Sigma$ is profinitely equivalent with $\gamma$. According to \autoref{equivalent definitions}, we can fix, from now on,  an isomorphism $$\phi: \widehat{\pi_1\Sigma} \to  \widehat{  \pi_1\Sigma}$$ such that $\phi(\gamma')=\gamma$. Recall by \autoref{lem: non-power} that $\gamma'$ is also non-trivial and non-power. In addition, \autoref{prop: simple case} implies that $\gamma'$ is not represented by a simple closed curve.

Denote by $x$  the basepoint of $\Sigma$  used to define its fundamental group. We can realize $\gamma'$ and $\gamma$ as  minimally positioned oriented loops based at $x$. According to \autoref{lem: standard cover}, we can fix a sufficiently large integer $n$ such that all  elevations of $\gamma'$ and $\gamma$ in the standard characteristic cover $\Sigma^{(n)}$ are   non-separating simple closed curves.  %In fact, our assumption implies that the precise elevations of $\gamma'$ and $\gamma$ in $\Sigma^{(n)}$ are already simple closed curves, as we have explained in \autoref{subsec: construction}. Thus, when we apply the drilling construction to $\gamma'$ and $\gamma$ with respect to the finite cover $\Sigma^{(n)}$, we will always drill out  their precise elevations. 

\iffalse
We denote by $\widetilde{x}$ the corresponding basepoint of $\Sigma^{(n)}$ that projects to $x$ under the covering map. 
\iffalse

We fix a preimage of $x$ in $\Sigma^{(n)}$, denoted by $\widetilde{x}$, to be the basepoint of $\Sigma^{(n)}$. 

\fi
Recall from the proof of \autoref{prop: drilling apply} that there %exists a unified positive integer $r$ such that all elevations of $\gamma'$ and $\gamma$ in $\Sigma^{(n)}$ are $r$-fold covers of $\gamma'$ and $\gamma$. 
exist unified integers $r$ and $s$  such that both $\gamma'$ and $\gamma$ have $s$ elevations in $\Sigma^{(n)}$, each being an $r$-fold cover of its image.  Specifically, %the pointed elevations of $\gamma'$ and $\gamma$ based at $\widetilde{x}$ 
their pointed elevations based at $\widetilde{x}$  represent the elements $\gamma'^r$ and $\gamma^r$ in $\pi_1(\Sigma^{(n)},\widetilde{x}) $, viewed as a subgroup of $\pi_1(\Sigma,x)$. 
\fi

Recall from the proof of \autoref{prop: drilling apply} that there 
exist unified integers $m$ and $r$  such that both $\gamma'$ and $\gamma$ have $m$ elevations in $\Sigma^{(n)}$, each being an $r$-fold cover of its image.  
Let $\widetilde{x}$ be the corresponding basepoint of $\Sigma^{(n)}$ that identifies $\pi_1(\Sigma^{(n)},\widetilde{x})$ with the characteristic subgroup in $\pi_1(\Sigma,x)$. Then, the pointed elevations of $\gamma' $ and $\gamma$ based at $\widetilde{x}$    represent the elements $\gamma'^r$ and $\gamma^r$ in $\pi_1(\Sigma^{(n)},\widetilde{x})$. By assumption, the restricted isomorphism 
$$ \phi^{(n)}: \widehat{\pi_1\Sigma^{(n)}} \to \widehat{\pi_1\Sigma^{(n)}}$$
sends $\gamma'^r$ to $\gamma^r$. 
Then, following \autoref{prop: drilling apply}, we can appropriately order their elevations, namely by $c_1',\cdots, c_m'$ over $\gamma'$ and $c_1,\cdots, c_m$ over $\gamma$, such that 
\begin{enumerate}[label=(\arabic*),leftmargin=*]
\item $c_1'$ and $c_1$ are the pointed elevations based at $\widetilde{x}$, and 
\item for each $1\le i \le m$, $\phi^{(n)}$ sends the conjugacy class in $\widehat{\pi_1 {\Sigma}^{(n)}}$ represented by   $c_i'$  to the conjugacy class in $\widehat{\pi_1 {\Sigma}^{(n)}}$ represented by $c_i$. 
\end{enumerate}
\iffalse
$\phi^\{(n)\}$ sends 
and that $c_1'$ and $c_1$ are the pointed elevations of $\gamma' $ and $\gamma$ based at $\widetilde{x}$   
\fi
%\com{Maybe try to merge this to the final part of last section}

We will thus focus on the drilled manifolds
$$
M'=M_{\Sigma^{(n)},\gamma'}= \Sigma^{(n)}\times S^1-   \bigcup_{i=1}^{m} \nu\left(c_i' \times \left\{ \medmath{\frac{2i-1}{2m}} \right\}\right) 
$$
and
$$
M =M_{\Sigma^{(n)},\gamma }= \Sigma^{(n)}\times S^1-   \bigcup_{i=1}^{m} \nu\left(c_i  \times \left\{ \medmath{\frac{2i-1}{2m}} \right\}\right) , 
$$ 
to which we assign $\overline{x}=(\widetilde{x},0)$ as their basepoints.  
According to \autoref{prop: drilling apply}, 
there is an isomorphism $$\Phi: \widehat{\pi_1(M',\overline{x})} \to \widehat{\pi_1(M,\overline{x})}$$ satisfying the following commutative diagram  
\begin{equation}\label{equ: final drill}
\begin{tikzcd}
{\widehat{\pi_1\Sigma^{(n)}}} \arrow[d, "\phi^{(n)}"] \arrow[r, "\widehat{\mathrm{incl}_\ast'}"] & {\widehat{\pi_1M'}} \arrow[r, "\widehat{\mathrm{proj}'_\ast}"] \arrow[d, "\Phi"] & {\widehat{\pi_1\Sigma^{(n)}}} \arrow[d, "\phi^{(n)}"] \arrow[r, hook] &\widehat{\pi_1\Sigma} \arrow[d,"\phi"]\\
{\widehat{\pi_1\Sigma^{(n)}}}\arrow[r, "\widehat{\mathrm{incl}_\ast}"]                    & {\widehat{\pi_1M}} \arrow[r, "\widehat{\mathrm{proj}_\ast}"]                      & {\widehat{\pi_1\Sigma^{(n)}}}   \arrow[r, hook] &\widehat{\pi_1\Sigma}               
\end{tikzcd}
\end{equation}
where the inclusion and projection maps are as defined in \autoref{subsec: construct isomorphism}. We remark that in  \autoref{subsec: construct isomorphism}, the basepoint of $\Sigma^{(n)}$ ought to be chosen outside  $c_1'\cups  c_m'\cup c_1  \cups c_m $, which is not the case described here. However, this slight difference  could be overcome by  % a minor isotopy in a small neighbourhood of 
%$x$, and accordingly in small neighbourhoods  of  $\widetilde{x}$ and 
%$\overline{x}$, 
minor isotopies  within   small neighbourhoods  of  $\widetilde{x}$ and $\overline{x}$, 
which do not  affect the validity of diagram (\ref{equ: final drill}).

We would now like to apply \autoref{prop: detect JSJ} to the isomorphism $\Phi$. Before that, let us make a futher clarification about their JSJ-graphs of groups.

%Recall that $\bfa(\gamma')$ and $\bfa(\gamma)$ refer to the standard multicurves on $\Sigma$ associated to the minimally positioned curves $\gamma'$ and $\gamma$. 
%Let  $o'$ and $o $ be the distinguished vertices in the dual graphs $X(\bfa(\gamma'))$ and $X(\bfa(\gamma))$, with  corresponding components $\Sigma_{o'} \subseteq \Sigma \cut \bfa(\gamma')$ and $\Sigma_o \subseteq \Sigma\cut \bfa(\gamma)$ being the extended neighbourhoods of $\gamma'$ and $\gamma$. 

Recall that the standard multicurves on $\Sigma$ associated to the minimally positioned curves $\gamma'$ and $\gamma$ are denoted by $\bfa(\gamma')$ and $\bfa(\gamma)$. %We denote their extended  neighbourhoods by $
We denote by $o'$ and $o $ the distinguished vertices in the dual graphs $X(\bfa(\gamma'))$ and $X(\bfa(\gamma))$, which correspond to the extended neighbourhoods $\Sigma_{o'}\supseteq \gamma'$ and $\Sigma_o\supseteq \gamma$.  
%we denote by $\Sigma_{o'}$ and $\Sigma_o$ the corresponding components in $\Sigma \cut \bfa(\gamma')$ and $\Sigma \cut \bfa(\gamma)$, which respectively  contain the curves $\gamma'$ and $\gamma$. 
Note that the basepoint $x$ belongs to the interiors of  $\Sigma_{o'}$ and $\Sigma_o$. 
%Let $\mathrm{cov}_\cdot: \Sigma^{(n)} \to \Sigma$ be the covering map. 
We denote  by $\widetilde{\Sigma_{o'}} $ and $\widetilde{\Sigma_o}$ the   components  of $\mathrm{cov}_\cdot^{-1}(\Sigma_{o'})$ and $\mathrm{cov}_\cdot^{-1}(\Sigma_{o})$ containing the basepoint $\widetilde{x}$, where $\mathrm{cov}_\cdot: \Sigma^{(n)} \to \Sigma$ refers to  the covering map. According to \autoref{prop: JSJ of drilled},  $N'=\mathrm{proj}'^{-1}_\cdot(\widetilde{\Sigma_{o'}})$ is a hyperbolic JSJ-piece of $M'$, and $N=\mathrm{proj}_\cdot^{-1}(\widetilde{\Sigma_{o}})$  is a hyperbolic JSJ-piece of $M$. In particular,  the basepoint $\overline{x}$ belongs to the interiors of $N'$ and $N$. These correspond to  specific vertices in the JSJ-graphs $X_{\JSJ}(M')$ and $X_{\JSJ}(M)$, and we can choose the  corresponding vertex groups to be precisely the subgroups $\pi_1(N',\overline{x})\le \pi_1(M',\overline{x})$ and $\pi_1(N,\overline{x})\le \pi_1(M,\overline{x})$. 
As we identify $\pi_1(G_{\JSJ}(M'),X_{\JSJ}(M'))$ with $\pi_1(M',\overline{x})$ and identify $\pi_1(G_{\JSJ}(M),X_{\JSJ}(M))$ with $\pi_1(M,\overline{x})$, 
the coset $\widehat{\pi_1(N',\overline{x})} \subseteq \widehat{\pi_1(M',\overline{x})}$ represents a vertex $u'\in \Y_{\JSJ}(M')$, and the coset $\widehat{\pi_1(N ,\overline{x})} \subseteq \widehat{\pi_1(M ,\overline{x})}$ represents a vertex $u \in \Y_{\JSJ}(M )$.

\begin{lemma}
Let $\Psi: \Y_{\JSJ}(M')\to \Y_{\JSJ}(M)$ be the $\Phi$-equivariant isomorphism of unoriented combinatorial graphs given by  \autoref{prop: detect JSJ}. Then, $\Psi(u')=u$. 
\end{lemma}
\begin{proof}
Let $\eta'= \mathrm{incl}'_\ast(\gamma'^r) \in \pi_1(M',\overline{x})$, and let $\eta= \mathrm{incl}_\ast(\gamma^r) \in \pi_1(M,\overline{x})$. %By construction, the pointed elevation $c_1'$ of
Indeed, $\eta'$ is represented by the based loop $c_1'\times \{0\}$ in $M'$, and $\eta$ is represented by the based loop $c_1 \times \{0\}$ in $M$. Note that the pointed elevation $c_1'$ is contained in the interior of $\widetilde{\Sigma_{o'}}$, and that the pointed elevation $c_1$ is contained in the interior of $\widetilde{\Sigma_{o}}$. Hence,   $\eta'$  belongs to the subgroup $\pi_1(N',\overline{x})$, and $\eta$ belongs to the subgroup $\pi_1(N,\overline{x})$. Consequently, the element $\eta'$, when acting on $\Y_{\JSJ}(M')$, fixes the vertex $u'$; and the element $\eta$, when acting on $\Y_{\JSJ}(M)$, fixes the vertex $u$. %In addition, $\phi^{(n)}$ the leftmost block of 

We claim that $u$ is the unique vertex fixed by $\eta$. Suppose by contrary that $\eta$ fixes another vertex in $\Y_{\JSJ}(M)$. Then, \autoref{lem: fix edge} implies that $\eta$ fixes an edge $e$ in $\Y_{\JSJ}(M)$ adjoint to $u$.   By construction  of the profinite Bass--Serre tree,
$$
\Stab(e) \le \Stab(u) =\widehat{\pi_1N}
$$
is conjugate within $\widehat{\pi_1N}$ to the closure of a peripheral subgroup in $\pi_1N$ obtained from a JSJ-torus. On the other hand, it follows from our  construction % of $M$
 that $\eta \in \pi_1N$ 
belongs
 to a 
%conjugate of the 
 peripheral subgroup associated to  the boundary component $\partial \overline{\nu}(c_1\times \{\frac{1}{2m}\})$, which is not obtained from a JSJ-torus. According to \cite[Lemma 4.5]{WZ17}, within the cusped hyperbolic manifold $N$, the closures of the peripheral subgroups associated to distinct cusps form a malnormal family in $\widehat{\pi_1N}$. In particular, the non-trivial element $\eta$ does not belong to $\Stab(e)$, and we have reached a contradiction. 

In addition, since $\phi^{(n)}(\gamma'^r)=\gamma^r$, the leftmost block of (\ref{equ: final drill}) implies that $\Phi(\eta')=\eta$. Since $\eta'$ fixes the vertex $u$, the $\Phi$-equivariance of $\Psi$  implies that $\eta$ fixes the vertex $\Psi(u')$. As a consequence, $\Psi(u')=u$. 
\end{proof}

Recall that $  \widehat{\pi_1(N',\overline{x})}$ is the stabilizer of $u'$, and $\widehat{\pi_1(N ,\overline{x})}$ is the stabilizer   of $u$. Hence, the  $\Phi$-equivariance of $\Psi$ implies the following corollary.  % (see also \autoref{prop: induce congruent}~\ref{induce-congruent-3}).  
This might also be seen as an application of \autoref{prop: induce congruent}. 

\begin{corollary}\label{cor: restriction Phi}
The restriction of $\Phi$ onto $\overline{\pi_1(N',\overline{x})}$ yields an isomorphism
$$
\Phi|: \widehat{\pi_1(N',\overline{x})} \to \widehat{\pi_1(N ,\overline{x})}.  
$$
\end{corollary}
\iffalse
\begin{proof}
Hence, we have the following corollary.  Thus, the $\Phi$-equivariance of $\Psi$ implies that $\Phi$ sends $  \widehat{\pi_1(N',\overline{x})}$ to  $\widehat{\pi_1(N ,\overline{x})}$. 
\end{proof}
\fi

\iffalse

%Recall that $\bfa(\gamma')$ and $\bfa(\gamma)$ refer to the standard multicurves on $\Sigma$ associated 

Recall that $\bfa(\gamma')$ and $\bfa(\gamma)$ refer to the standard multicurves on $\Sigma$ associated to $\gamma'$ and $\gamma$. 
%We denote by $o'$ and $o$ the distinguished vertices in the dual graphs $X(\bfa(\gamma'))$ and $X(\bfa(\gamma))$.
 %Briefly speaking, the strategy towards \autoref{prop: self-intersecting rigid} consists of two steps.  %First, we establish a correspondence between the splittings of $\Sigma$ along $\bfa(\gamma')$ and $\bfa(\gamma)$ that matches up the distinguished vertices $o'$ and $o$. Second, we find a specific homeomorphism between the distinguished subsurfaces $\Sigma_{o'}$ and $\Sigma_o$ that maps the oriented curve $\gamma'$ to $\gamma$. 
%
%Let us start with the following lemma. 
We start with the following lemma. 
\fi

Then, we   consider the projection  onto the surfaces. Focusing on the JSJ-tori, the first observation is the following lemma. 

\begin{lemma}\label{lem: weakly match standard curve}
The isomorphism $\phi$ weakly matches $\bfa(\gamma')$ to $\bfa(\gamma)$. 
\end{lemma}
\begin{proof}
Let $\widetilde{\bfa}(\gamma') $ and $\widetilde{\bfa}(\gamma)$ be  the preimages of $\bfa(\gamma')$ and $\bfa(\gamma)$ in $\Sigma^{(n)}$, both of which are multicurves on $ \Sigma^{(n)}$. We first show  that $\phi^{(n)}$ weakly matches $\widetilde{\bfa}(\gamma') $ to $\widetilde{\bfa}(\gamma)$.

We specify the components of $\widetilde{\bfa}(\gamma)$ by $\tilde{a}_1,\cdots,\tilde{a}_k$. Recall by  \autoref{prop: JSJ of drilled} that the tori
$$
 T_i=\mathrm{proj}_{\cdot}^{-1}(\tilde{a}_i) =\tilde{a}_i \times S^1 \subseteq M,\quad 1\le i \le k
$$
constitue the JSJ-tori of $M$. These represent the edges in $X_{\JSJ}(M)$, and we denote the corresponding edge subgroups by $\Gamma_1,\cdots, \Gamma_k \le \pi_1M$, which are conjugacy representatives for the   subgroups $\pi_1T_i$ in $\pi_1M$. %Indeed, $\Gamma_i\le \pi_1M$ is a conjugacy representative for $\pi_1T_i \cong \Z^2$, 
%Specifically, each $\Gamma_i$ is a conjugacy representative for the 
By construction, $\mathrm{proj}_{\ast} (\Gamma_i )$ is a cyclic subgroup in $\pi_1\Sigma^{(n)}$ generated by a specific conjugacy representative $\tilde{\alpha}_i $ of the curve $\tilde{a}_i $. 

Similarly, we denote the components of $\widetilde{\bfa}(\gamma')$ by $\tilde{a}_1',\cdots,\tilde{a}_l'$. The tori
$$
 T_j={\mathrm{proj}_{\cdot}'}^{-1}(\tilde{a}_j') =\tilde{a}_j' \times S^1 \subseteq M',\quad 1\le j \le l
$$
constitue the JSJ-tori of $M'$. We denote the corresponding edge subgroups in the JSJ-graph of groups of $M'$ by $\Gamma_1',\cdots, \Gamma_l' \le \pi_1M'$. Then, each $\mathrm{proj}_{\ast}'(\Gamma_j')$ is a cyclic subgroup in $\pi_1\Sigma^{(n)}$ generated by a specific conjugacy representative $\tilde{\alpha}_j'$ of the curve $\tilde{a}_j'$. 

We apply \autoref{prop: detect JSJ} to the isomorphism $\Phi: \widehat{\pi_1M'} \to \widehat{\pi_1M}$. From \autoref{prop: induce congruent},  we deduce that $k=l$, and up to re-indexing, the isomorphism $\Phi$ sends $\overline{\Gamma_i'}$ to a conjugate of $\overline{\Gamma_i}$ in $\widehat{\pi_1M}$ for each $1\le i \le k$. It follows from the middle block of (\ref{equ: final drill}), that $\phi^{(n)}$ sends  each $\widehat{\mathrm{proj}_\ast'}(\overline{\Gamma_i'})$ to a conjugate of $\widehat{\mathrm{proj}_\ast }(\overline{\Gamma_i  })$ in $\widehat{\pi_1\Sigma^{(n)}}$. Note that $\widehat{\mathrm{proj}_\ast'}$ is topologically a closed map. Hence, $$\widehat{\mathrm{proj}_\ast'}(\overline{\Gamma_i'}) = \overline{ \mathrm{proj}_\ast'(\Gamma_i')} =\overline{\langle \tilde{\alpha}_i'\rangle }. $$
Similarly, $$\widehat{\mathrm{proj}_\ast }(\overline{\Gamma_i }) = \overline{ \mathrm{proj}_\ast (\Gamma_i )} =\overline{\langle \tilde{\alpha}_i \rangle }. $$
%Thus, by definition, $\phi^{(n)}$ weakly matches $\widetilde{\bfa}(\gamma') $ to $\widetilde{\bfa}(\gamma)$.  
Thus, $\phi^{(n)}$ sends each $\overline{\langle \tilde{\alpha}_i'\rangle }$ to a conjugate of $\overline{\langle \tilde{\alpha}_i \rangle }$. In other words, $\phi^{(n)}$ weakly matches $\widetilde{\bfa}(\gamma') $ to $\widetilde{\bfa}(\gamma)$.  

Next we show that $\phi$ weakly matches $\bfa(\gamma')$ to $\bfa(\gamma)$. We denote their components by $\bfa(\gamma')=a_1'\cups a_s'$ and $\bfa(\gamma)=a_1\cups a_t$, and we fix conjugacy representatives $\alpha_1',\cdots, \alpha_s'\in \pi_1\Sigma$ and $\alpha_1,\cdots, \alpha_t\in \pi_1\Sigma$ for these curves.

\iffalse
Recall that $\widehat{\pi_1\Sigma^{(n)}}$ is identified as an open subgroup in $\widehat{\pi_1\Sigma}$ via the covering map 
$$
\mathrm{cov}_\cdot: \Sigma^{(n)} \to \Sigma. 
$$
\fi

Recall that $\pi_1\Sigma^{(n)}$ is identified as a finite-index subgroup in $\pi_1\Sigma$ via the covering map. 
\iffalse 
$$
\mathrm{cov}_\cdot: \Sigma^{(n)} \to \Sigma. 
$$
\fi
Given any $1\le i \le k$, suppose that the curve $\tilde{a}_i$ projects $a_j$ via the covering map. Then, the element $\tilde{\alpha}_i\in \pi_1\Sigma$ is a power of a conjugate of $\alpha_j$ in $\pi_1\Sigma$, whereas $\alpha_j$ itself is a non-power element.  Hence, the centralizer of $\tilde{\alpha}_i$ in $\pi_1\Sigma$ is conjugate to the cyclic subgroup $\langle \alpha_j \rangle$. According to \autoref{lem: centralizer}, 
$$
C_{\widehat{\pi_1\Sigma}}(\overline{\langle \tilde{\alpha}_i\rangle}) = C_{\widehat{\pi_1\Sigma}}( \tilde{\alpha}_i ) = \overline{C_{\pi_1\Sigma}(\tilde{\alpha}_i )} 
$$
  is a conjugate of $\overline{\langle \alpha_j \rangle }$ in $\widehat{\pi_1\Sigma}$. Similarly, suppose that the curve $\tilde{a}_i'$ projects $a_{j'}'$ via the covering map. Then, $C_{\widehat{\pi_1\Sigma}}(\overline{\langle \tilde{\alpha}_i'\rangle})$ is a conjugate of  $\overline{\langle \alpha'_{j'} \rangle }$ in $\widehat{\pi_1\Sigma}$. 
Note that $\phi(\overline{\langle \tilde{\alpha}_i'\rangle})$ is conjugate to $\overline{\langle \tilde{\alpha}_i \rangle}$ in $\widehat{\pi_1\Sigma}$. Hence, their centralizers are also conjugate. Namely, $\phi(\overline{\langle \alpha'_{j'} \rangle })$ is conjugate to $\overline{\langle \alpha_j \rangle }$ in $\widehat{\pi_1\Sigma}$.  

Consequently, we obtain a possibly multi-to-multi correspondence between $\overline{\langle \alpha'_{1}\rangle } , \cdots, \overline{\langle \alpha'_{s}\rangle } $ and $\overline{\langle \alpha _{1}\rangle } , \cdots, \overline{\langle \alpha _{t}\rangle } $, so that their conjugacy classes in $\widehat{\pi_1\Sigma}$ are matched up by the isomorphism $\phi$. On the other hand, the definition of a multicurve asserts that $ \langle \alpha_1\rangle ,\cdots, \langle \alpha_t \rangle $ forms a malnormal family in $\pi_1\Sigma$. Therefore, \autoref{prop: malnormal} implies that their  closures $ \overline{\langle \alpha _{1}\rangle } , \cdots, \overline{\langle \alpha _{t}\rangle }  $ form  a malnormal family in $\widehat{\pi_1\Sigma}$. In particular, $\overline{\langle \alpha _{j_1}\rangle }$ is conjugate to $\overline{\langle \alpha _{j_2}\rangle }$ if and only if $j_1=j_2$. Similarly, $\overline{\langle \alpha'_{j_1'}\rangle }$ is conjugate to $\overline{\langle \alpha'_{j_2'}\rangle }$ if and only if $j_1'=j_2'$. Therefore, the possibly multi-to-multi correspondence mentioned above is indeed a one-to-one correspondence. In other words, $\phi$ weakly matches $\bfa(\gamma')$ to $\bfa(\gamma)$. 
\end{proof}

\begin{remark}\label{remark: filling case}
It is possible that $M'$ and $M$ have trivial JSJ-decompositions. In this case, both of them are hyperbolic manifolds, both curves $\gamma'$ and $\gamma$ fill the surface $\Sigma$,  and both $\bfa(\gamma')$ and $\bfa(\gamma)$ are empty.  
\end{remark}

%\com{Language revision of this part}

%Now, we can  apply \autoref{thm: splitting}. In this regard, let us also clarify the graph of groups associated to these multicurves. 
\begin{sloppypar}
Now, let us consider the graph  of groups $(G(\bfa(\gamma)),X(\bfa(\gamma)))$  associated to the multicurve $\bfa(\gamma)$. Recall that the basepoint $x$ of the surface $\Sigma$ is contained in the interior of the component   $\Sigma_o$. Thus, as we identify $\pi_1  (G(\bfa(\gamma)),X(\bfa(\gamma)))$ with $\pi_1(\Sigma, x)$, we can take the vertex group 
$G(\bfa(\gamma))_o$ to be precisely the subgroup $\pi_1(\Sigma_o,x) \le \pi_1(\Sigma,x)$.     
Let $\Y(\bfa(\gamma))$ be the profinite Bass--Serre tree associated to $(\widehat{G(\bfa(\gamma))},X(\bfa(\gamma)))$ on which $\widehat{\pi_1(\Sigma,x)}$ acts. 
Then, the coset $\widehat{\pi_1(\Sigma_o,x)}\subseteq \widehat{\pi_1(\Sigma,x)}$ represents a vertex $v \in \Y(\bfa(\gamma))$ that projects to $o\in X(\bfa(\gamma))$ under the quotient map. 
\end{sloppypar}

\iffalse
Now, let us consider the graph of groups associated to these multicurves. 
Recall that the fundamental group of $(G(\bfa(\gamma)),X(\bfa(\gamma)))$ can be identified with $\pi_1(\Sigma, x)$, where the basepoint $ x$ belongs to the interior of the component $\Sigma_o$. Thus, we can choose the corresponding vertex subgroup $G(\bfa(\gamma))_o$ to be precisely the subgroup $\pi_1(\Sigma_o,x) \le \pi_1(\Sigma,x)$. 
Let $\Y(\bfa(\gamma))$ be the profinite Bass--Serre tree associated to $(\widehat{G(\bfa(\gamma))},X(\bfa(\gamma)))$ on which $\widehat{\pi_1(\Sigma,x)}$ acts. 
Then, the coset $\widehat{\pi_1(\Sigma_o,x)}\subseteq \widehat{\pi_1(\Sigma,x)}$ represents a vertex $v \in \Y(\bfa(\gamma))$ that projects $o\in X(\bfa(\gamma))$ under the quotient map. 

Similarly, $\pi_1(G(\bfa(\gamma')),X(\bfa(\gamma')))$ can also be identified with $\pi_1(\Sigma , x)$, and the vertex subgroup corresponding to the distinguished vertex $o'$ can be chosen as its subgroup $ {\pi_1(\Sigma_{o'},x)} $. Then, the coset $\widehat{\pi_1(\Sigma_{o'},x)}\subseteq \widehat{\pi_1(\Sigma,x)}$ represents a vertex $v'$ in the associated profinite Bass--Serre tree $\Y(\bfa(\gamma'))$ that projects to $o'$. 
\fi

We adopt similar conventions   to  the multicurve $\bfa(\gamma')$. Namely,  we can  identify $\pi_1(G(\bfa(\gamma')),X(\bfa(\gamma')))$ with $\pi_1(\Sigma , x)$, and meanwhile,   take the vertex  group corresponding to the distinguished vertex $o'$ to be its subgroup $ {\pi_1(\Sigma_{o'},x)} $.  Then, the coset $\widehat{\pi_1(\Sigma_{o'},x)}\subseteq \widehat{\pi_1(\Sigma,x)}$ represents a vertex $v'$ in the associated profinite Bass--Serre tree $\Y(\bfa(\gamma'))$, which  projects to $o'$ under the quotient map.

%According to \autoref{thm: splitting}, 
From \autoref{lem: weakly match standard curve}, 
\autoref{thm: splitting} implies that 
there exists a $\phi$-equivariant isomorphism $\psi :  \Y(\bfa(\gamma')) \to \Y(\bfa(\gamma))$ as unoriented graphs. We may as well  appropriately orient $X(\bfa(\gamma'))$ and $X(\bfa(\gamma))$ so that $\psi$ is orientation preserving, see the reasonings following \autoref{prop: induce congruent}. 

\begin{lemma}
Let $\psi :  \Y(\bfa(\gamma')) \to \Y(\bfa(\gamma))$ be the $\phi$-equivariant isomorphism given by \autoref{thm: splitting}. Then, $\psi(v')=v$. 
\end{lemma}
%\begin{sloppypar}
\begin{proof}
Following the previous notations, we specify the components of $\bfa(\gamma)$ by $a_1,\cdots, a_t$, and we pick conjugacy representatives $\alpha_1,\cdots, \alpha_t \in \pi_1(\Sigma,x)$ for these curves. 

Note that the curve $\gamma$ is contained in the interior of $\Sigma_o$. Thus, the element $\gamma\in \pi_1(\Sigma,x)$ belongs to the subgroup $\pi_1(\Sigma_o,x)$. In particular,  the element $\gamma$, when acting on $\Y(\bfa(\gamma))$, fixes the vertex $v$. Similarly, $\gamma'$ acting on $\Y(\bfa(\gamma'))$ fixes the vertex $v'$. Since $\phi(\gamma')=\gamma$, the $\phi$-equivariance of $\psi$ implies that $\gamma$ also fixes the vertex $\psi(v')$. 

Suppose by contrary that $\psi(v')\neq v$. Then, \autoref{lem: fix edge} implies that $\gamma$ fixes an edge in $\Y(\bfa(\gamma))$. On the other hand, the unoriented curves $\gamma, a_1,\cdots, a_t$ are non-power and pairwise non-homotopic. Thus, the cyclic subgroups $ \langle \gamma \rangle ,\langle \alpha_1 \rangle ,\cdots , \langle \alpha_t   \rangle $ form  a malnormal family in $\pi_1(\Sigma,x)$. According to \autoref{prop: malnormal}, their   closures $ \overline{\langle \gamma \rangle }, \overline{\langle \alpha_1 \rangle},\cdots, \overline{\langle \alpha_t \rangle} $ form  a malnormal family in $\widehat{\pi_1(\Sigma,x)}$. Note that the edge stabilizers of $\widehat{\pi_1(\Sigma,x)}$ acting on $\Y(\bfa(\gamma))$ are exactly the conjugates of $\overline{\langle \alpha_1 \rangle},\cdots, \overline{\langle \alpha_t \rangle}$. Thus, $\gamma$ %cannot fix any edge in $\Y(\bfa(\gamma))$, 
does not belong to any edge stabilizer in $\Y(\bfa(\gamma))$, 
and we have reached a contradiction. Therefore, we have proven that  $\psi(v')=v$. 
\end{proof}
%\end{sloppypar}

Applying \autoref{prop: induce congruent}, we obtain the following corollary. 
\begin{corollary}\label{cor: congruent}
There is an isomorphism $\psi^\dagger: X(\bfa(\gamma'))\to X(\bfa(\gamma))$ as finite oriented graphs, such that $\psi^\dagger(o')=o$. Under this identification, there is a congruent isomorphism $(f_\bullet, h_\bullet)$ from $(\widehat{G(\bfa(\gamma'))},X(\bfa(\gamma')))$ to $(\widehat{G(\bfa(\gamma))},X(\bfa(\gamma)))$ such that 
\begin{equation*}\begin{tikzcd}
f_{o'}: \widehat{\pi_1(\Sigma_{o'},x)} \arrow[r,"\cong"] & \widehat{\pi_1(\Sigma_o,x)}
\end{tikzcd}\end{equation*}
is precisely the restriction of $\phi$ onto $\overline{\pi_1(\Sigma_{o'},x)}$. 
\end{corollary}

By \autoref{cor: topological type}, an immediate consequence of \autoref{cor: congruent} is that the multicurves $\bfa'$ and $\bfa$ (alongside the subsurfaces $\Sigma_{o'}$ and $\Sigma_o$) are topologically equivalent. %The following lemma is the  particular statement needed to describe this. 
We record this by the following lemma. 

\begin{lemma}\label{lem: piece homeomorphic}
For any vertex $w' \in V(X(\bfa(\gamma')))$, 
%denote by  $\Sigma_{w }$   the    component of $\Sigma \cut \bfa'$ corresponding to $w$, and denote by $\Sigma_{\psi^\dagger(w )} $ be the  component  of $\Sigma \cut \bfa$ corresponding to $\psi^\dagger (w)$. Then, $\Sigma_{w }$ and $\Sigma_{\psi^\dagger(w )} $ are homeomorphic. 
the corresponding components $\Sigma_{w'} \subseteq \Sigma \cut  \bfa(\gamma')$ and $\Sigma_{\psi^\dagger(w')} \subseteq \Sigma \cut \bfa(\gamma)$ are homeomorphic. 
\end{lemma}
\iffalse
\begin{proof}
According to \autoref{cor: congruent}, $\widehat{\pi_1 \Sigma_{w } } \cong \widehat{\pi_1 \Sigma_{\psi^\dagger(w )}}$, which implies that $\Sigma_{w } $ and $\Sigma_{\psi^\dagger(w )}$ have equal first betti numbers. In addition, they have the same number of boundary components, which is equal to the degree of $w$ in $X(\bfa(\gamma'))$ (and to the degree of $\psi^\dagger (w) $ in $X(\bfa(\gamma))$). Thus, $\Sigma_{w }$ and $\Sigma_{\psi^\dagger(w )} $ are  necessarily homeomorphic. 
\end{proof}
\fi

Moreover, $\psi^\dagger$ induces a bijection between the boundary components of $\Sigma_{o'}$ and $\Sigma_o$.  Indeed, every boundary component of $\Sigma_{o'}$ arises from one side of a curve in $\bfa(\gamma')$, and every boundary component of $\Sigma_o$ arises from one side of a curve in $\bfa(\gamma)$. %For any edge $e\in  X(\bfa(\gamma)) $ and $\sigma \in \{+,-\}$ such that $d_\sigma (e)=o'$,  the $d_{\sigma}$-side of $
For any   $e\in  X(\bfa(\gamma')) $ and $\sigma \in \{+,-\}$ such that $d_\sigma (e)=o'$,  
the boundary component of $\Sigma_{o'}$ given by 
the $d_{\sigma}$-side of the curve %in $\bfa(\gamma')$ 
associated to $e$ 
corresponds to the the boundary component of $\Sigma_{o }$ given by 
the $d_{\sigma}$-side of the curve %in $\bfa(\gamma)$
associated to $\psi^\dagger (e)$. 
For brevity, we label the boundary components of $\Sigma_{o'}$ by $b_1',\cdots, b_k'$, and the  boundary components of $\Sigma_o$ by $b_1,\cdots, b_k$, such that $b_i'$ corresponds to $b_i$ under the $\psi^\dagger$-bijection. 
Note that $k=0$ in the case of \autoref{remark: filling case}. 

We fix conjugacy representatives $\beta_1',\cdots, \beta_k'\in \pi_1(\Sigma_{o'},x)$ for the boundary components $b_1',\cdots, b_k'$. Strictly speaking, we  will equip them with boundary orientations inherited from $\Sigma_{o'}$. Similarly, fix  conjugacy representatives $\beta_1 ,\cdots, \beta_k \in \pi_1(\Sigma_{o },x)$ for the boundary components $b_1 ,\cdots, b_k $. The definition of a congruent isomorphism implies the following observation. 

\begin{corollary}\label{cor: boundary elements} 
For every $1\le i \le k$, $f_{o'}$ sends $\overline{\langle \beta_i'\rangle }$ to a conjugate of $ \overline{\langle \beta_i \rangle }$ in $\widehat{\pi_1(\Sigma_o,x)}$. 
\end{corollary}
\begin{proof}
Suppose the boundary component $b_i'$ corresponds to  the $d_{\sigma}$-side of the curve in $\bfa(\gamma')$ represented by $e\in E(X(\bfa(\gamma')))$. Then, $\overline{\langle \beta_i'\rangle }$ is conjugate within $\widehat{\pi_1(\Sigma_{o'},x)}$ to the image of the injective homomorphism $$\widehat{\varphi_{e,\sigma}'} : \widehat{G(\bfa(\gamma'))_e} \to \widehat{G(\bfa(\gamma'))_{o'}}.$$
Similarly, $ \overline{\langle \beta_i \rangle }$ is conjugate within $\widehat{\pi_1(\Sigma_o,x)}$ to the image of the injective homomorphism $$\widehat{\varphi_{\psi^\dagger(e),\sigma} } : \widehat{G(\bfa(\gamma ))_{\psi^\dagger(e)}} \to \widehat{G(\bfa(\gamma ))_{o }}.$$
Diagram (\ref{diag: def conghom}) in the definition of a congruent isomorphism implies that $f_{o'}$ sends $ \mathrm{im}(\widehat{\varphi_{e,\sigma}'} )$ to a conjugate of $\mathrm{im} (\widehat{\varphi_{\psi^\dagger(e),\sigma} })$ in $\widehat{G(\bfa(\gamma ))_{o }}$. Thus, $f_{o'}(\overline{\langle \beta_i'\rangle })$ is conjugate to $ \overline{\langle \beta_i \rangle }$ in $\widehat{\pi_1(\Sigma_o,x)}$. 
\end{proof}

Next, we   relate \autoref{cor: restriction Phi} with \autoref{cor: congruent} through the projection map, so as to 
obtain a homeomorphism between the extended neighbourhoods. 

\begin{lemma}\label{lem: fo genuine}
The isomorphism $f_{o'}: \widehat{\pi_1 (\Sigma_{o'},x) } \to  \widehat{\pi_1  (\Sigma_o ,x) }$ is genuine. In other words, there exists an isomorphism $g: \pi_1 (\Sigma_{o'},x) \to \pi_1  (\Sigma_o ,x) $ such that $f_{o'}$ is conjugacy equivalent with $\widehat{g}$. 
\end{lemma}
\begin{proof}
By construction, the homomorphism $\mathrm{proj}_\ast: \pi_1(M,\overline{x}) \to \pi_1(\Sigma^{(n)},\widetilde{x})$ maps the subgroup $\pi_1(N,\overline{x})\le \pi_1(M,\overline{x})$ onto the subgroup $\pi_1(\widetilde{\Sigma_o},\widetilde{x}) \le \pi_1(\Sigma^{(n)},\widetilde{x})$. Passing on to profinite completions, we have $$\widehat{\mathrm{proj}_\ast}( \overline {\pi_1(N,\overline{x})}) = \overline {\pi_1(\widetilde{\scalebox{0.82}{$\Sigma_o$}},\widetilde{x}) },$$ since $\widehat{\mathrm{proj}_\ast} $ is topologically a closed map. Similarly, $$\widehat{\mathrm{proj}'_\ast}( \overline {\pi_1(N',\overline{x})}) = \overline {\pi_1(\widetilde{\scalebox{0.82}{$\Sigma_{o'}$}},\widetilde{x}) }.$$  
Since $\Phi( \overline {\pi_1(N',\overline{x})} ) = \overline{\pi_1(N,\overline{x}) }  $ (\autoref{cor: restriction Phi}), 
 the middle block of (\ref{equ: final drill}) implies  that $\phi^{(n)}( \overline {\pi_1(\widetilde{\scalebox{0.82}{$\Sigma_{o'}$}},\widetilde{x}) })= \overline {\pi_1(\widetilde{\scalebox{0.82}{$\Sigma_o$}},\widetilde{x}) }$, and that the following diagram commmutes
\begin{equation*}
\begin{tikzcd}[column sep=large, row sep=large]
 \widehat{\pi_1(N',x)} \arrow[r, "\Phi|"] \arrow[d, two heads, "\widehat{\mathrm{proj}'_\ast}"'] & \widehat{\pi_1(N,x)} \arrow[d, two heads, "\widehat{\mathrm{proj}_\ast}" ] \\ 
\widehat{ \pi_1(\widetilde{\scalebox{0.82}{$\Sigma_{o'}$}},\widetilde{x})  } \arrow[r,"\phi^{(n)}|"]  & \widehat{ \pi_1(\widetilde{\scalebox{0.82}{$\Sigma_o$}},\widetilde{x})  }
\end{tikzcd}
\end{equation*}
where $\phi^{(n)}|$ refers to the restriction of $\phi^{(n)}$. Recall that $N'$ and $N$ are hyperbolic JSJ-pieces, so \autoref{thm: Mostow} implies that $\Phi|$ is genuine. Then, according to \autoref{lem: surjection preserve genuine}, $\phi^{(n)}|$ is also genuine. 

%In addition, as we identify $\widehat{\pi_1(\Sigma^{(n)}, \widetilde{x})}$ as an open subgroup in $\widehat{\pi_1(\Sigma, x)}$, 
%In addition, as we identify $\pi_1(\Sigma^{(n)}, \widetilde{x})$ as a finite-index subgroup in $\widehat{\pi_1(\Sigma, x)}$, 
In addition, the covering map $\Sigma^{(n)} \to \Sigma$ identifies $ \pi_1(\widetilde{\Sigma_{o'}}, \widetilde{x})$ and $\pi_1(\widetilde{\Sigma_{o}}, \widetilde{x})$  respectively with finite-index subgroups in $\pi_1(\Sigma_{o'},x)$ and $\pi_1(\Sigma_o , x)$. Recall that $f_{o'}$ is  the restriction of $\phi$  (\autoref{cor: congruent}). Thus, the rightmost block of  (\ref{equ: final drill}) implies that $ \pi_1(\widetilde{\Sigma_{o'}}, \widetilde{x})$ and $\pi_1(\widetilde{\Sigma_{o}}, \widetilde{x})$  form an  {$f_{o'}$-corresponding pair of finite-index subgroups}, and that the genuine isomorphism $\phi^{(n)}|$ is exactly the restriction of $f_{o'}$. Since $\pi_1(\Sigma_{o'},x)$ and $\pi_1(\Sigma_o,  x)$ are non-elementary Fuchsian groups, it follows from  \autoref{lem: virtually genuine} that $f_{o'}$ is also genuine. 
\end{proof}

\begin{lemma}\label{lemma: g}
Let $g: \pi_1 (\Sigma_{o'},x) \to \pi_1  (\Sigma_o ,x) $ be the isomorphism given by \autoref{lem: fo genuine}. Then, $g(\gamma')$ is conjugate to $\gamma$ in $\pi_1  (\Sigma_o ,x) $, and  $g(\beta_i')$ is conjugate to $\beta_i^{\pm1}$ in $\pi_1  (\Sigma_o ,x) $ for every $1\le i \le k$. 
\end{lemma}
\begin{proof}
The assertion that $g(\gamma')$ is conjugate to $\gamma$ follows from the conjugacy separability of $\pi_1  (\Sigma_o ,x) $ (see \cite{Ste72'}). In fact, $f_{o'}(\gamma') =\phi(\gamma') =\gamma$, so $g(\gamma')$ is conjugate to $\gamma$ in $\widehat {\pi_1  (\Sigma_o ,x)} $, and the conjugacy separability implies that $g(\gamma')$ is conjugate to $\gamma$ in $\pi_1  (\Sigma_o ,x) $. 

The assertion for the boundary elements involves slightly more reasoning. 
\iffalse
It suffices to assume that $\Sigma_o$ has non-empty boundary. 
According to \autoref{cor: boundary elements},  $\overline{\langle g(\beta_i')\rangle }= \widehat{g} ( \overline{\langle  \beta_i' \rangle } )$ is conjugate to $\overline{\beta_i}$ in $\widehat{\pi_1(\Sigma_o,x)}$. Suppose by contrary that $g(\beta_i')$ is not conjugate to $\beta_i^{\pm1}$ in $\pi_1  (\Sigma_o ,x) $. Since  $g(\beta_i')$  and $\beta_i$ are  non-power elements  in  $\pi_1  (\Sigma_o ,x) $
 
\fi
%It suffices to assume that $\Sigma_o$ has non-empty boundary. 
%In this case,  
In case that $\Sigma_{o'}$ and $\Sigma_o$ have non-empty boundaries, 
$\beta_i'$  and $\beta_i$ are  non-power elements  in the free groups $\pi_1(\Sigma_{o'},x)$ and  $\pi_1  (\Sigma_o ,x) $, and so is $g(\beta_i')$ in $\pi_1(\Sigma_o,x)$. Suppose by contrary that $g(\beta_i')$ is not conjugate to $\beta_i^{\pm1}$. Then, the cyclic subgroups $\langle g(\beta_i' ) \rangle $ and $\langle \beta_i  \rangle $ form a malnormal family in $\pi_1  (\Sigma_o ,x) $. According to \autoref{prop: malnormal},   $\overline{ \langle g(\beta_i' ) \rangle }$ and $\overline{\langle \beta_i  \rangle }$ form a  malnormal family in  $\widehat{\pi_1  (\Sigma_o ,x) }$. We thus obtain a contradiction with  \autoref{cor: boundary elements}  that $\overline{\langle g(\beta_i')\rangle }= \widehat{g} ( \overline{\langle  \beta_i' \rangle } )$ is conjugate to $\overline{\langle \beta_i \rangle }$ in $\widehat{\pi_1(\Sigma_o,x)}$.
\end{proof}

We can now finish  the proof of \autoref{prop: self-intersecting rigid}.   %By Dehn--Nielsen--Baer theorem, 

\begin{proof}[Proof of \autoref{prop: self-intersecting rigid}]
From \autoref{lemma: g}, the  Dehn--Nielsen--Baer theorem \cite[Theorem 8.8]{FM11} implies that $g$ is induced by a homeomorphism $G: \Sigma_{o'}\to \Sigma_o$ which respects the $\psi^{\dagger}$-bijection between the boundary components, and sends the oriented homotopy class of $\gamma'$ to the oriented homotopy class of $\gamma$. Note that $G$ is either orientation preserving on all boundary components, or orientation reversing on all boundary components. Therefore, by \autoref{lem: piece homeomorphic}, $G$ can be extended to a homeomorphism $F: \Sigma \to \Sigma$. In particular, $F $ sends the oriented homotopy class of $\gamma'$ to the oriented homotopy class of $\gamma$. In other words, $\gamma'$ and $\gamma$ belong to the same $\Aut(\pi_1\Sigma)$-orbit. 
\end{proof}

\begin{remark}
In the case of \autoref{remark: filling case} where both curves   $\gamma'$ and $\gamma$ fill the surface $\Sigma$, the extended  neighbourhoods $\Sigma_{o'}$ and $\Sigma_{o}$ are exactly $\Sigma$ itself, and \autoref{lem: fo genuine} actually implies that $\phi$ itself  is genuine. Indeed, 
the conjugacy separability of $\pi_1\Sigma$ together with 
\autoref{lem: centralizer} implies that one can find  an automorphism $g$ of $\pi_1\Sigma$ sending $\gamma$ to $\gamma'$ and an element $\lambda \in \widehat{\Z}$ such that 
$$
\phi = \Inn_{\gamma^\lambda} \circ \widehat{g}.
$$

This is not true when $\gamma'$ and $\gamma$ do not fill the surface. For instance, let $a$ be a curve in $\bfa(\gamma)$. The Dehn twist along $a$ is a homeomorphism of $\Sigma$ fixing the basepoint $x$, and it induces an automorphism $T_a$ of $\pi_1 \Sigma $ fixing the element $\gamma$. The automorphism group $\Aut(\widehat{\pi_1\Sigma})$ is a profinite group \cite[Corollary 4.4.4]{RZ10}. Thus, for any $\lambda \in \widehat{\Z}$, the power ${\widehat{T_a}}{}^\lambda$ represents an automorphism of $\widehat{\pi_1\Sigma}$ that also fixes the element $\gamma$. However, ${\widehat{T_a}}{}^\lambda$ is not genuine when $\lambda \notin \Z$.  In general, there could also be more uncontrollable automorphisms supporting on the pieces of $\Sigma \cut \bfa(\gamma)$ outside the extended  neighbourhood $\Sigma_o$. 
\end{remark}

%\begin{proof}[Proof of \com{mainthm}]
Finally,   \autoref{mainthm} is a combination of \autoref{lem: reduce to non-power}, \autoref{prop: simple case}, and \autoref{prop: self-intersecting rigid}. 
%\end{proof}

\section{Remark: surfaces with punctures}\label{sec: remark added}

As described in \autoref{remark: with boundary}, the proof of this paper 
does not directly generalize to  the internal profinite rigidity of  free groups. 
%is not directly applicable  to  the internal profinite rigidity of  free groups. 
However, the same proof applies to a variant version for punctured surfaces, taking into account the peripheral data.

Let $\Sigma_{g,n}$ denote a genus $g$ surface with $n$ punctures. We say that an automorphism of $\widehat{\pi_1\Sigma_{g,n}}$ {\em preserves the peripheral strucutre} if it preserves the conjugacy classes of the procyclic subgroups generated by the peripheral representatives, up to a possible reordering. 

\begin{theorem}\label{thm: punctured}
\iffalse
Let $\Sigma_{g,n}$ be a genus $g$ surface with $n$ open disks  removed, where $g\ge 0$ and $n>0$. Suppose two elements $\gamma, \gamma ' \in \pi_1 \Sigma_{g,n}$ differs by an automorphism of $\widehat{\pi_1\Sigma_{g,n}}$ preserving the peripheral structure   (i.e.\  an automorphism preserving the conjugacy classes of the procyclic subgroups generated by the peripheral representatives, up to reordering). 
\fi
Let $g\ge 0$ and $n>0$.  If  two elements $\gamma, \gamma ' \in \pi_1 \Sigma_{g,n}$ differ by an automorphism of $\widehat{\pi_1\Sigma_{g,n}}$ preserving the peripheral structure, then they differ 
by an automorphism of $\pi_1 \Sigma_{g,n}$ preserving the peripheral structure.  In other words,  they  belong to the same topological type. 
\end{theorem}

In fact, the   peripheral condition guarantees the validity  of   \autoref{thm: splitting}  in the punctured case, and all remaining proofs  of   \autoref{mainthm} can be easily generalized to the punctured case with little  alteration. For instance,   the malnormalty criterion  (\autoref{prop: malnormal}) can be used to show that the profinite group isomorphisms $f_\bullet$ constructed in  \autoref{cor: congruent} are all peripheral preserving in the punctured case, generalizing  \autoref{lem: piece homeomorphic}. 
\iffalse

$f_{o'}$ constructed in \autoref{cor: congruent} is peripheral preserving in the punctured case, generalizing \autoref{cor: boundary elements}.   
\fi
We leave the details of \autoref{thm: punctured} to interested readers.

As an analogue of \autoref{cor: closed}, we also deduce the following corollary. 

\begin{corollary}\label{cor: punctured closed profinite}
For any $g\ge 0$ and $n>0$, each peripheral  preserving automorphism orbit in $\pi_1 \Sigma_{g,n}$ is closed in the profinite topology of $\pi_1 \Sigma_{g,n}$. 
\end{corollary}
\begin{proof}
%Let $\gamma \in \pi_1 \Sigma_{g,n}$ be an arbitrary element. 
The   group $\Aut(\widehat{\pi_1 \Sigma_{g,n}})$ equipped with the compact-open topology is a profinite group \cite[Corollary 4.4.4]{RZ10}, and it contains the subgroup of  peripheral preserving automorphisms $\Aut_{\partial}(\widehat{\pi_1\Sigma_{g,n}} )$ as a closed subgroup. In particular, $\Aut_{\partial}(\widehat{\pi_1\Sigma_{g,n}})$ equipped with the compact-open topology is compact. Consequently, every $\Aut_{\partial}(\widehat{\pi_1\Sigma_{g,n}} )$-orbit in $\widehat{\pi_1 \Sigma_{g,n}}$ is compact, and is  hence a closed  subset in $\widehat{\pi_1 \Sigma_{g,n}}$.  

 \autoref{thm: punctured} implies that for any element $\gamma \in \pi_1 \Sigma_{g,n}$, the  
$\Aut_\partial (\pi_1 \Sigma_{g,n})$-orbit of $\gamma$ in $\pi_1 \Sigma_{g,n}$ is exactly the intersection between the  $\Aut_\partial (\widehat{\pi_1 \Sigma_{g,n}})$-orbit of $\gamma$ and the image of $\pi_1 \Sigma_{g,n}$ in the profinite completion $\widehat{\pi_1 \Sigma_{g,n}}$. Therefore, the  
$\Aut_\partial (\pi_1 \Sigma_{g,n})$-orbit of $\gamma$  is closed in the profinite topology of $\pi_1 \Sigma_{g,n}$. 
\end{proof}

Let us now consider the case of a one-holed torus, i.e.\  $(g,n)=(1,1)$. 
It is  known that every homotopy equivalence from $\Sigma_{1,1}$ to itself is homotopic to a homeomorphism. In other words, every automorphism of the group $\pi_1 \Sigma_{1,1}$  perserves the peripheral structure. In fact, 
identifying $\pi_1 \Sigma_{1,1}$ with the rank $2$ free group $F_2$, the peripheral subgroup is generated by a simple commutator, and is preserved up to conjugacy by every automorphism of $F_2$. \iffalse

 which corresponding to  the simple commutator in the rank $2$ free group $F_2 \cong \pi_1 \Sigma_{1,1}$. 
%
%identifying $\pi_1 \Sigma_{1,1}$ with the rank $2$ free group $F_2$, every automorphism of the group $\pi_1 \Sigma_{1,1}$  perserves the peripheral structure corresponding to  the simple commutator in $F_2$.  
\fi
\iffalse

It is well known that $\pi_1 \Sigma_{1,1}$ is a rank $2$ free group,  while every automorphism of the group $\pi_1 \Sigma_{1,1}$  perserves the peripheral structure,   corresponding to  the simple commutator in $F_2$. In other words, every homotopy equivalence of $\Sigma_{1,1}$ to itself is homotopic to a homeomorphism. 
\fi
In particular,  peripheral  preserving automorphism orbits in $\pi_1 \Sigma_{1,1}$ are exactly automorphism orbits in   $F_2$. We thus deduce the following corollary from \autoref{cor: punctured closed profinite}.

\begin{corollary}\label{cor: F2}
Let $ F_2$ be the free group of rank $2$. Then, every automorphism orbit in $F_2$ is closed in its profinite topology. 
\end{corollary}

We remark 
that the proof in this paper only implies \autoref{cor: F2} for $F_2$ rather than  higher rank free groups, since %non-peripheral-preserving
%peripheral non-preserving 
 automorphisms   not preserving  the peripheral structure exist for    the fundamental group  of any   punctured surface with negative Euler characteristic other than $\Sigma_{1,1}$. 

%topological phenomenon described above is particular for the one-holed torus $\Sigma_{1,1}$. 

\bibliographystyle{amsalpha}
\bibliography{main.bib}

\end{document}